\documentclass[11pt]{article}
\usepackage{hyperref}
\usepackage{amsmath, amssymb, amscd, amsthm, mathrsfs, url, textcomp, bbm}
\usepackage{graphicx}
\usepackage{enumitem}
\usepackage{cleveref}
\usepackage{leftidx}
\usepackage{color}
\usepackage{tikz}

\allowdisplaybreaks
\usepackage{ifxetex}
\ifxetex
  \usepackage{fontspec}
\else
  \usepackage[T1]{fontenc}
  \usepackage[utf8]{inputenc}
  \usepackage{lmodern}
\fi

\usepackage{amsfonts}
\usepackage{geometry}
\usepackage{dsfont}

\numberwithin{equation}{section}

\newtheorem{theorem}{Theorem}[section]
\newtheorem{lemma}[theorem]{Lemma}
\newtheorem{proposition}[theorem]{Proposition}
\newtheorem{corollary}[theorem]{Corollary}
\theoremstyle{definition}
\newtheorem{remark}[theorem]{Remark}
\newtheorem{definition}[theorem]{Definition}

\def\1{{\mathbbm 1}}

\newcommand{\bP}{\mathbb{P}}
\newcommand{\fP}{\mathbf{P}}
\newcommand{\bQ}{\mathbb{Q}}
\newcommand{\bE}{\mathbb{E}}
\newcommand{\fE}{\mathbf{E}}

\def\wt{\widetilde}
\def\wh{\widehat}
\DeclareMathAlphabet{\mathpzc}{OT1}{pzc}{m}{it}
\newcommand{\R}{\mathbb{R}}

\newcommand{\kQ}{\mathpzc{Q}}

\newcommand{\sF}{\mathcal{F}}
\newcommand{\sL}{\mathcal{L}}
\newcommand{\sN}{\mathcal{N}}
\newcommand{\sQ}{\mathcal{Q}}
\newcommand{\sB}{\mathcal{B}}
\newcommand{\sU}{\mathcal{U}}

\def\<{\langle}
\def\>{\rangle} 

\def\eps{\varepsilon}

\title{
    \normalfont\rmfamily\bfseries\large
    \MakeUppercase{Harnack inequalities and H\"older regularities for non-local operators with diffusive components}}
    \author{
    \normalfont\rmfamily\mdseries\large
    Zhen-Qing Chen \quad  \quad Xiangqian Meng
}
\date{}

\begin{document}
\maketitle

\begingroup
\renewcommand{\thefootnote}{}
\footnotetext{%
  \textit{Date.} December 8, 2026.\par
}
\endgroup
\begingroup
\begin{abstract}
We study a class of non-symmetric integro-differential operators on $\R^d$.
Each operator consists of a uniformly elliptic second order part with bounded
measurable coefficients, a bounded drift, and a general L\'evy-type jump kernel
that need not be absolutely continuous. Our approach is probabilistic.
We prove a support theorem, a Krylov-type estimate, and
lower bounds for the probability of hitting a set of positive Lebesgue measure.
From these we derive a priori H\"older estimates for bounded harmonic and
caloric functions. Under a comparability condition on the large jumps, we also
derive scale-invariant elliptic and parabolic Harnack inequalities.
\end{abstract}
\endgroup

{\small
\tableofcontents
}

\section{Introduction}

We study scale-invariant elliptic and parabolic Harnack inequalities,
together with a priori H\"older regularity, for harmonic and caloric
functions of non-symmetric integro-differential operators. The operators
act on $C_b^2(\R^d)$ and are given by
\begin{align}\label{e:1.1}
\sL u(x)={}&\frac12\sum_{i,j=1}^{d}a_{ij}(x)
\frac{\partial^2u}{\partial x_i\partial x_j}(x)
+\sum_{i=1}^{d}b_i(x)\frac{\partial u}{\partial x_i}(x) \nonumber\\
&+\int_{\R^d\setminus\{0\}}\Bigl(u(x+z)-u(x)-\nabla u(x)\cdot z\,
\mathds{1}_{\{|z|\leq1\}}\Bigr)\,n(x,dz).
\end{align}
 Here $A=(a_{ij})$ is a Borel measurable function on $\R^d$ with values in
the symmetric $d\times d$ matrices, $b=(b_1,\ldots,b_d)$ is an $\R^d$-valued
Borel measurable function, and $n(x,dz)$ is a kernel from $\R^d$ to $\R^d\setminus\{0\}$.
The last statement means that $n(x,\cdot)$ is a measure on
$\R^d\setminus\{0\}$ for every $x\in\R^d$, and that $x\mapsto n(x,E)$ is
Borel measurable for every Borel set $E\subset\R^d\setminus\{0\}$.
The operator contains a uniformly elliptic diffusion part, a bounded
drift, and a general L\'evy jump kernel. In particular, the jump kernel
need not have a density with respect to Lebesgue measure, and it need not be of
stable type. Our aim is to establish the
classical Harnack  inequality
and H\"older estimates for such operators under mild
conditions, with constants that are uniform in the location and in the admissible spatial scale.

The classical elliptic Harnack inequality asserts the following. If $u$ is a
non-negative harmonic function in a ball $B(x_0,r)\subset\R^d$, that is,
$\Delta u=0$ in $B(x_0,r)$, then the values of $u$ on $B(x_0,r/2)$ are
comparable with a universal constant, that is, a constant that depends only
on $d$. This scale-invariant
property follows from the Poisson representation of classical harmonic
functions. For $d=2$ it was obtained by Harnack in 1887.
Scale-invariant Harnack inequalities have many important consequences in
analysis and in the theory of partial differential equations.
There is also a parabolic version for non-negative caloric functions, that is,
for non-negative solutions of the equation
$\frac{\partial}{\partial t}u(t,x)=\sL u(t,x)$.
This inequality is called the parabolic Harnack inequality. It
compares the values of such a function on suitable earlier
and later subregions of a space-time cylinder.

It is much harder to establish Harnack inequalities for second order
elliptic operators with variable coefficients.
The a priori H\"older estimates of De Giorgi \cite{degiorgi} and
Nash \cite{Nash} in the late 1950s were a powerful stimulus for the theory
of elliptic and parabolic equations in \emph{divergence} form.
In his influential work \cite{mosterellip,moserpara}, Moser established
Harnack inequalities for solutions of second order elliptic and parabolic
equations in divergence form. He used them to give another proof of the
a priori H\"older regularity results of De Giorgi and Nash.

In a breakthrough work around 1980, Krylov and Safonov  established
the Harnack inequality and a priori H\"older estimates for solutions of
second order linear elliptic and parabolic equations in \emph{non-divergence}
form with measurable coefficients. Probabilistic arguments play a major role in
their approach \cite{Krylovseq,cracking,safonov}.
We refer the reader to \cite{Ka} for the history of the classical results on
Harnack inequalities.

The results of Moser, Krylov and Safonov concern second order
differential operators, which correspond to diffusion processes. More recently,
Harnack inequalities have been obtained for classes of non-local operators,
whose associated Markov processes have discontinuous sample paths; see
\cite{basspaper,basslevin,basslevin2,CK03,CK08,CK10,Mohammud} and the
references therein. Several of these works concern symmetric Markov processes
of pure jump type  and symmetric non-local operators.
In \cite{basspaper,basslevin,CK03,CK08}, the jump kernel is comparable to
that of a rotationally symmetric stable process or of a mixture of stable
processes.

Harnack inequalities and H\"older regularity for operators of the
form \eqref{e:1.1} were considered in \cite{Mohammud}, under absolute
continuity and comparability assumptions on the jump kernel.
However, the proof of a key support theorem in that paper contains
a critical error, which we discuss in Section~\ref{S:4.1}. Moreover, the
Harnack inequality stated there is not scale invariant. The present
paper develops the probabilistic estimates that are needed to establish
scale-invariant results in the more general setting described below.

\medskip

Let $\Lambda_1,\Lambda_2,\Lambda_3$ be positive constants. We say that
$\sL$ belongs to the class $\sN(\Lambda_1,\Lambda_2,\Lambda_3)$ if the
following three conditions hold.
\begin{enumerate}
\item[\rm (a)] (Uniform ellipticity.) For all $x,\xi\in\R^d$,
\begin{equation}\label{e:1.2}
\Lambda_1|\xi|^2\leq\sum_{i,j=1}^{d}a_{ij}(x)\xi_i\xi_j
\leq\Lambda_1^{-1}|\xi|^2 .
\end{equation}
\item[\rm (b)] (Bounded drift.)
$\|b\|_\infty:=\sup_{x\in\R^d}|b(x)|\leq\Lambda_2$.
\item[\rm (c)] (Uniform L\'evy kernel condition.)
\begin{equation}\label{Levyjm}
\sup_{x\in\R^d}\int_{\R^d\setminus\{0\}}(|z|^2\wedge1)\,n(x,dz)
\leq\Lambda_3 ,
\end{equation}
and the function
$\psi_{\sL}(\delta):=\sup_{x\in\R^d}\int_{\{0<|z|\leq\delta\}}|z|^2\,n(x,dz)$,
$\delta\in(0,1]$, satisfies
\begin{equation}\label{e:1.3}
\lim_{\delta\downarrow0}\psi_{\sL}(\delta)=0 .
\end{equation}
\end{enumerate}
Condition \eqref{e:1.3} gives uniform control in $x$ of the contribution of
arbitrarily small jumps to the second moment.

\begingroup
Several constants below depend on $\sL$ only through
$(d,\Lambda_1,\Lambda_2,\Lambda_3)$ and an upper bound for the function
$\psi_{\sL}$. To make this precise, we fix throughout the paper a
non-decreasing function $\psi:(0,1]\to[0,\infty)$ with
$\lim_{\delta\downarrow0}\psi(\delta)=0$, and we set
\begin{equation}
\sN_\psi(\Lambda_1,\Lambda_2,\Lambda_3)
:=\bigl\{\sL\in\sN(\Lambda_1,\Lambda_2,\Lambda_3):
\psi_{\sL}(\delta)\leq\psi(\delta)\text{ for every }\delta\in(0,1]\bigr\}.
\end{equation}
Every $\sL\in\sN(\Lambda_1,\Lambda_2,\Lambda_3)$ belongs to
$\sN_{\psi}(\Lambda_1,\Lambda_2,\Lambda_3)$ with $\psi=\psi_{\sL}$.
We say that a constant, or a function, depends only on
$(d,\Lambda_1,\Lambda_2,\Lambda_3,\psi)$ if it can be chosen to be the same
for all operators in $\sN_\psi(\Lambda_1,\Lambda_2,\Lambda_3)$.
\endgroup

Throughout the paper, we assume that there exists a conservative Hunt process
$X=\{X_t,t\geq0;\bP^x,x\in\R^d\}$ on $\R^d$ that solves the martingale problem
for $(\sL,C_b^2(\R^d))$. This means that $\bP^x(X_0=x)=1$ and that, for every
$f\in C_b^2(\R^d)$ and every $x\in\R^d$, the process
\begin{equation}\label{e:mp}
M_t^f:=f(X_t)-f(X_0)-\int_0^t\sL f(X_s)\,ds,\qquad t\geq0,
\end{equation}
is a martingale under $\bP^x$. We then say that $X$ is a Hunt process
associated with $\sL$. The matrix $A(x)$ describes the diffusion,
the vector $b(x)$ describes the drift, and $n(x,dz)$ is the rate
of jumps from $x$ to $x+z$.

We use probabilistic notions of harmonicity and caloricity. Roughly speaking,
a function $u$ is $\sL$-harmonic in an open set $D$ if $u(X_t)$, stopped
at the first exit time from $D$, is a martingale.
Caloricity is defined in the same way through the space-time process
$(t_0-s,X_s)$. The precise definitions are given in
Definitions~\ref{D:harmonic} and~\ref{D:caloric}.
For sufficiently regular functions, these notions correspond formally to
$\sL u=0$ and $\partial_tu=\sL u$, respectively. We work with the
probabilistic definitions. We do not establish their equivalence with analytic
formulations in the generality considered here. For such equivalences in the
symmetric setting, see \cite{C}.

\medskip

We first state our two main elliptic results. Here and below,
$\|u\|_\infty$ denotes the supremum of $|u|$ over the domain of definition
of $u$.

\begin{theorem}[Elliptic H\"older continuity]\label{T:Holder1}
Suppose that $\sL\in\sN_\psi(\Lambda_1,\Lambda_2,\Lambda_3)$, and set
\begin{equation}\label{e:tr0}
\wt r_0:=\Bigl(\frac{2}{\sqrt d}\wedge1\Bigr)\Bigl(\frac{\Lambda_1}{4(\Lambda_2+\Lambda_3)}\wedge\frac12\Bigr) .
\end{equation}
There exist constants $\alpha\in(0,1)$ and $c>0$ that depend only on
$(d,\Lambda_1,\Lambda_2,\Lambda_3,\psi)$ such that the following holds. For every $x_0\in\R^d$, every $r\in(0,\wt r_0]$, and every
bounded Borel function $u$ on $\R^d$ that is $\sL$-harmonic in $B(x_0,2r)$,
\begin{equation}\label{holder}
|u(x)-u(y)|\leq c\,\|u\|_\infty\Bigl(\frac{|x-y|}{r}\Bigr)^{\alpha}
\qquad\text{for all }x,y\in B(x_0,r).
\end{equation}
\end{theorem}

\begin{theorem}[Scale-invariant elliptic Harnack inequality]\label{THM1}
Let $\sL\in\sN_\psi(\Lambda_1,\Lambda_2,\Lambda_3)$. Suppose that there is
a constant $c_0\geq1$ such that, for every $x_0\in\R^d$ and $r\in(0,1]$,
\begin{equation}\label{e:1.5}
n(x_0,A-x_0)\leq c_0\,n(x,A-x)\qquad\text{for all }x\in B(x_0,r)
\text{ and all Borel sets }A\subset B(x_0,2r)^c .
\end{equation}
Here $A-x:=\{y-x:y\in A\}$.
Then there exists a constant $C>0$ that depends only on
$(d,\Lambda_1,\Lambda_2,\Lambda_3,c_0,\psi)$ such that the following holds.
For every $x_0\in\R^d$, every  $r\in(0,\wt r_0/2]$ with
$\wt r_0$ from \eqref{e:tr0}, and every non-negative Borel
function $u$ on $\R^d$ that is $\sL$-harmonic in $B(x_0,2r)$,
\[
u(x)\leq C\,u(y)\qquad\text{for all }x,y\in B(x_0,r).
\]
\end{theorem}

 The H\"older estimate requires $u$ to be bounded
on all of $\R^d$, and the Harnack inequality requires $u$ to be non-negative on
all of $\R^d$. These global conditions account for the influence of the values
of $u$ outside the ball through the jump part of $\sL$.

We now state the corresponding parabolic results, which are proved in
Section~\ref{S:7}. For $x_0\in\R^d$, $r>0$ and $t_0\geq r^2$, we write
\[
Q_r(t_0,x_0):=(t_0-r^2,t_0)\times B(x_0,r).
\]
The parabolic estimates use the diffusive scaling, in which time scales like
the square of space, and the parabolic distance
\[
d_p\bigl((s,x),(t,y)\bigr):=|t-s|^{1/2}+|x-y| .
\]

\begin{theorem}[Parabolic H\"older continuity]\label{holderpara}
Suppose that $\sL\in\sN_\psi(\Lambda_1,\Lambda_2,\Lambda_3)$.
There exist constants $C>0$ and $\beta\in(0,1)$ that depend only on
$(d,\Lambda_1,\Lambda_2,\Lambda_3,\psi)$ such that the following holds.
For every $x_0\in\R^d$, every $r\in(0,\wt r_0]$  with $\wt r_0$ from  \eqref{e:tr0},
 every $t_0\geq r^2$, and every
bounded Borel function $u$ on $(0,\infty)\times\R^d$ that is $\sL$-caloric in
$Q_r(t_0,x_0)$,
\begin{equation}\label{e:pholder}
|u(s,x)-u(t,y)|\leq C\,\|u\|_\infty
\Bigl(\frac{d_p\bigl((s,x),(t,y)\bigr)}{r}\Bigr)^{\beta}
\end{equation}
for all $(s,x),(t,y)\in(t_0-r^2/4,t_0)\times B(x_0,r/2)$.
 \end{theorem}

\begin{theorem}[Scale-invariant parabolic Harnack inequality]\label{THM2}
Suppose that $\sL\in\sN_\psi(\Lambda_1,\Lambda_2,\Lambda_3)$ satisfies
\eqref{e:1.5}. There exists a constant $C>0$ that depends only on
$(d,\Lambda_1,\Lambda_2,\Lambda_3,c_0,\psi)$ such that the following holds.
For every $x_0\in\R^d$, every $r\in(0,\wt r_0]$  with $\wt r_0$ from  \eqref{e:tr0},
 every $t_0\geq r^2$, and every
bounded non-negative Borel function $u$ on $(0,\infty)\times\R^d$ that is
$\sL$-caloric in $Q_r(t_0,x_0)$,
\begin{equation}\label{PHI}
\sup_{(s,x)\in Q_-}u(s,x)\leq C\inf_{(t,y)\in Q_+}u(t,y),
\end{equation}
where
\[
Q_-:=(t_0-3r^2/4,\,t_0-r^2/2)\times B(x_0,r/2),\quad
Q_+:=(t_0-3r^2/8,\,t_0-r^2/8)\times B(x_0,r/2).
\]
\end{theorem}

Both estimates are uniform in the location and in the admissible
scale of the cylinder. The first one yields spatial H\"older
continuity of exponent $\beta$ and temporal H\"older continuity
of exponent $\beta/2$ in the smaller cylinder. The second one
compares the supremum on an earlier subcylinder with the infimum
on a later subcylinder.

\medskip

Our approach is probabilistic and follows the method of Krylov and Safonov.
A central ingredient is the hitting probability estimate of
Theorem~\ref{T:4.9}. It gives a quantitative lower bound for the probability
of hitting a measurable set in terms of its relative size. To obtain this
estimate, we establish a support theorem (Theorem~\ref{T:4.1}) and a Krylov
estimate (Theorem~\ref{T:4.5}) for the process associated with $\sL$.
The hitting estimates lead to oscillation decay and to H\"older
regularity. Combined with the comparability condition \eqref{e:1.5} on the
jump kernel, they also yield the Harnack inequalities. In the
parabolic setting, we apply the corresponding arguments to the
space-time process, and we control the jumps out of a cylinder by
means of the L\'evy system.

An additional ingredient is the correspondence between the
martingale problem and a stochastic differential equation driven by a Brownian
motion and a Poisson random measure. For operators
$\sL\in\sN(\Lambda_1,\Lambda_2,\Lambda_3)$, this correspondence is
formulated in Proposition~\ref{sdemgp}. It allows us to use stochastic
calculus in the proofs of the support theorem and of the Krylov estimate.
The relevant representation results are taken from \cite{Nicole}
and \cite{SDEMGF}.
We also quote Krylov's parabolic Aleksandrov--Bakelman--Pucci estimate for
diffusion operators from \cite{Krylovseq}; see Lemma~\ref{lemma4.3}.
It underlies the Krylov estimate in Theorem~\ref{Krylovineq}.

\medskip

\noindent\textbf{Organization.}
Section~\ref{S:2} contains the scaling property, exit time estimates and the
L\'evy system. Section~\ref{S:3} recalls the representation of $X$ as a
solution of a stochastic differential equation. Section~\ref{S:4} contains
the support theorem, the Krylov estimate and the hitting probability
estimates. The elliptic H\"older estimate and the elliptic Harnack inequality
are proved in Sections~\ref{S:5} and~\ref{S:6}. The parabolic results are
proved in Section~\ref{S:7}.

\medskip

\noindent\textbf{Notation.}
We use $:=$ to denote a definition, and we write $a\wedge b:=\min\{a,b\}$ and
$a\vee b:=\max\{a,b\}$. For $x\in\R^d$, $|x|$ is the Euclidean norm and
$|x|_\infty:=\max_{1\leq i\leq d}|x_i|$. We write $B(x,r)$ for the open
Euclidean ball with center $x$ and radius $r$, and $\kQ(x,r)$ for the open
cube with center $x$ and side length $r$, that is,
$\kQ(x,r)=\{y:|y-x|_\infty<r/2\}$.
The symbols $\kQ$, $\wt{\sQ}$ and $Q$ denote spatial cubes, parabolic boxes
and parabolic cylinders, respectively. For a Lebesgue measurable set
$A\subset\R^k$, we write $|A|$ for its Lebesgue measure,  and
$\omega_d:=|B(0,1)|$.
 For a Borel set $A\subset\R^d$, we set
\[
\tau_A:=\inf\{t\geq0:X_t\notin A\}\qquad\text{and}\qquad
T_A:=\inf\{t\geq0:X_t\in A\},
\]
the first exit time from $A$ and the first hitting time of $A$.
We use the convention $\inf\emptyset:=\infty$.  A Hunt process is
called conservative if it has infinite lifetime.
We denote by $\{\sF_t,t\geq0\}$ the minimal augmented filtration of $X$ and by
$\{\theta_t,t\geq0\}$ its shift operators. We set $\R_+:=[0,\infty)$.
For a random variable $Y$ and an event $G$, we write
$\bE^x[Y;G]:=\bE^x[Y\mathds{1}_G]$, where $\mathds{1}_G$ is the indicator
function of $G$.
We write $C_b^2(\R^d)$ for the space of bounded functions on $\R^d$ with
bounded continuous partial derivatives up to order two, and $C_c(D)$ and
$C_c^\infty(D)$ for the continuous and the smooth functions with compact
support in an open set $D$.  We write
$\partial_{ij}:=\partial^2/\partial x_i\partial x_j$, and $\delta_{ij}$ for the
Kronecker delta. For a set $A$ we write $\overline A$ for its
closure, and $\operatorname{dist}(A,B):=\inf\{|x-y|:x\in A,\,y\in B\}$.
 For functions $g$ and $h$ on $\R^d$, $g\otimes h$ denotes the function
$(x,y)\mapsto g(x)h(y)$ on $\R^d\times\R^d$. For semimartingales $Y$ and
$Y'$, we write $[Y,Y']$ for their quadratic covariation and $\<Y,Y'\>$ for
their predictable quadratic covariation, when it exists; we write
$\<Y\>:=\<Y,Y\>$. We refer to \cite{HWY} for these notions.

\section{Preliminaries}\label{S:2}

\subsection{The comparability condition}

We start with a remark on condition \eqref{e:1.5}.

\begin{remark}
\begin{enumerate}
\item[\rm (i)] Define
\begin{equation}\label{e:2.1a}
J(x,A):=n(x,A-x)\qquad\text{for }x\in\R^d\text{ and Borel sets }
A\subset\R^d\setminus\{x\}.
\end{equation}
Then $J(x,dy)$ is the rate at which the process $X$ jumps from $x$ to $y$.
Condition \eqref{e:1.5} is equivalent to
\begin{equation}\label{e:2.2a}
J(x_0,A)\leq c_0\,J(x,A)\qquad\text{for all }x\in B(x_0,r)
\text{ and all Borel sets }A\subset B(x_0,2r)^c .
\end{equation}
Condition \eqref{e:2.2a} holds if $J(x,dy)=j(x,y)\,\nu(dy)$ for some measure
$\nu$ on $\R^d$ and some kernel $j(x,y)$ such that, for every $x_0\in\R^d$ and
$r\in(0,1]$,
\begin{equation}\label{e:2.1}
j(x_0,y)\leq c_0\,j(x,y)\qquad\text{for all }x\in B(x_0,r)
\text{ and }y\in B(x_0,2r)^c .
\end{equation}
We say that two non-negative functions $f$ and $g$ are comparable, and we
write $f\asymp g$, if $f/g$ is bounded above and below by positive constants
on their common domain of definition.
Suppose that $j(x,y)\asymp\phi(|y-x|)$, where $\phi$ is a positive
non-increasing function on $(0,\infty)$ with $\phi(s)\leq c\,\phi(2s)$ for all
$s>0$. Then $j$ satisfies \eqref{e:2.1} with some constant $c_0$, because
$|y-x|\leq2|y-x_0|$ for $x\in B(x_0,r)$ and $y\in B(x_0,2r)^c$.

\item[\rm (ii)] For every $x\in\R^d$,
\[
\int_{\R^d\setminus\{0\}}(1\wedge|z|^2)\,n(x,dz)
=\int_{\R^d}(1\wedge|x-y|^2)\,J(x,dy).
\]
When $J(x,dy)=j(x,y)\,\nu(dy)$, condition  \eqref{Levyjm}
is equivalent to
\begin{equation}\label{e:2.4a}
\sup_{x\in\R^d}\int_{\R^d}(1\wedge|x-y|^2)\,j(x,y)\,\nu(dy)\leq\Lambda_3 .
\end{equation}
Typical examples of a measure $\nu$ and a kernel $j$ with the properties
\eqref{e:1.3}, \eqref{e:2.1} and \eqref{e:2.4a} are the following.
\begin{enumerate}
\item[\rm (a)] The measure $\nu$ is Lebesgue measure on $\R^d$ and
$j(x,y)\asymp|x-y|^{-(d+\alpha)}$ for some $\alpha\in(0,2)$.
\item[\rm (b)] The measure $\nu$ is the $k$-dimensional Lebesgue measure on a
finite union of $k$-dimensional affine subspaces of $\R^d$, where
$1\leq k\leq d$, and $j(x,y)\asymp|x-y|^{-(k+\alpha)}$ for some
$\alpha\in(0,2)$.
\item[\rm (c)] More generally, $\nu$ is a Borel measure on $\R^d$ for which there
are constants $\kappa\in(0,d]$ and $c>0$ with
\begin{equation}\label{e:2.5a}
\nu(B(x,s))\leq c\,s^{\kappa}\qquad\text{for all }x\in\R^d
\text{ and  all $s>0$,}
\end{equation}
and  $j(x,y)\asymp|x-y|^{-(\kappa+\alpha)}$ for some $\alpha\in(0,2)$.
For example, \eqref{e:2.5a} holds for the Hausdorff measure on an unbounded
Sierpinski gasket or carpet in $\R^d$.  We require \eqref{e:2.5a} for all
$s>0$, and not only for $s\leq1$. The bound for large $s$ ensures that
$j(x,\cdot)$ is $\nu$-integrable on $\{y:|y-x|>1\}$, which is part of
\eqref{e:2.4a}.
\end{enumerate}

\item[\rm (iii)]  Suppose that \eqref{e:1.5} holds. Let $x_0\in\R^d$,
$r\in(0,1]$ and let $A\subset B(x_0,2r)^c$ be a Borel set.
Let $x\in B(x_0,r/2)$. Then $x_0\in B(x,r/2)$ and
$A\subset B(x_0,2r)^c\subset B(x,r)^c$. We apply \eqref{e:1.5} with center $x$
and radius $r/2$, and obtain
\[
n(x,A-x)\leq c_0\,n(x_0,A-x_0)\qquad\text{for every }x\in B(x_0,r/2).
\]
Let now $y\in B(x_0,r)$. There is a point $x\in B(x_0,r/2)$ with $|y-x|<r/2$,
and $A\subset B(y,r)^c$. We apply \eqref{e:1.5} with center $y$ and radius
$r/2$, and then the last display. This gives
\begin{equation}\label{e:2.2}
n(y,A-y)\leq c_0\,n(x,A-x)\leq c_0^2\,n(x_0,A-x_0)
\qquad\text{for every }y\in B(x_0,r).
\end{equation}
Together with \eqref{e:1.5}, this shows that
\begin{equation}
n(x,A-x)\leq c_0^3\,n(y,A-y)\quad\text{for all }x,y\in B(x_0,r)
\text{ and Borel }A\subset B(x_0,2r)^c .
\end{equation}
 
\end{enumerate}
\end{remark}

\subsection{Harmonic functions}

Recall that $X=\{X_t,t\geq0;\bP^x,x\in\R^d\}$ is a conservative Hunt process
associated with $\sL\in\sN(\Lambda_1,\Lambda_2,\Lambda_3)$, in the sense
of \eqref{e:mp}.

\begin{definition}\label{D:harmonic}
A Borel function $u:\R^d\to\R$ is said to be \emph{$\sL$-harmonic} in an open
set $D\subset\R^d$ if, for every ball $B$ whose closure is contained in $D$
and for every $x\in B$,
\[
\bE^x\bigl[|u(X_{\tau_B})|\bigr]<\infty\qquad\text{and}\qquad
u(x)=\bE^x\bigl[u(X_{\tau_B})\bigr].
\]
\end{definition}

 In this definition we use that $\tau_B<\infty$ $\bP^x$-almost surely for
every ball $B$. For balls of radius at most $r_0$ this follows from
Lemma~\ref{lem:1.3} below. For general balls it follows from
Theorem~\ref{T:4.1} and the Markov property. Since $X$ is conservative,
constant functions are $\sL$-harmonic in $\R^d$.

\begingroup
\begin{lemma}\label{L:optional}
Let $u$ be a bounded Borel function on $\R^d$ that is $\sL$-harmonic in an
open set $D$, and let $B$ be a ball whose closure is contained in $D$.
Then, for every $x\in B$ and every stopping time $S$ of $\{\sF_t\}$,
\begin{equation}\label{e:optional}
u\bigl(X_{S\wedge\tau_B}\bigr)
=\bE^x\bigl[u(X_{\tau_B})\,\big|\,\sF_{S\wedge\tau_B}\bigr]
\quad\bP^x\text{-almost surely.}
\end{equation}
In particular, $u(x)=\bE^x\bigl[u(X_{S\wedge\tau_B})\bigr]$.
\end{lemma}

\begin{proof}
Let $u$, $D$, $B$, $x$ and $S$ be as in the statement.
On the event $\{S\geq\tau_B\}$, both sides of \eqref{e:optional} are equal to
$u(X_{\tau_B})$. On the event $\{S<\tau_B\}$ we have $X_S\in B$ and
$X_{\tau_B}=X_{\tau_B}\circ\theta_S$. By the strong Markov property of $X$ and
by Definition~\ref{D:harmonic},
\[
\bE^x\bigl[u(X_{\tau_B})\,\big|\,\sF_{S}\bigr]
=\bE^{X_S}\bigl[u(X_{\tau_B})\bigr]=u(X_S)
\qquad\bP^x\text{-almost surely on }\{S<\tau_B\}.
\]
Since $\{S<\tau_B\}\in\sF_{S\wedge\tau_B}$, this proves \eqref{e:optional}.
The last assertion follows by taking expectations.
\end{proof}
\endgroup

\subsection{Scaling}

The following scaling property is used several times in the paper.

\begin{lemma}\label{L:2.2}
Suppose that $X=\{X_t,t\geq0;\bP^x,x\in\R^d\}$ is a Hunt process associated
with $\sL\in\sN_\psi(\Lambda_1,\Lambda_2,\Lambda_3)$.
For $\lambda\in(0,1]$, define
\[
Y_t:=\lambda^{-1}X_{\lambda^2t}\qquad\text{and}\qquad
\bP_Y^x:=\bP^{\lambda x}.
\]
 We write $\bE_Y^x$ for the expectation under $\bP_Y^x$.
Then $Y=\{Y_t,t\geq0;\bP_Y^x,x\in\R^d\}$ is a Hunt process associated with the
operator
\begin{align}
\sL^{(\lambda)}f(x):={}&\frac12\sum_{i,j=1}^{d}a_{ij}(\lambda x)
\frac{\partial^2f}{\partial x_i\partial x_j}(x)
+b_\lambda(x)\cdot\nabla f(x) \nonumber\\
&+\int_{\R^d\setminus\{0\}}\Bigl(f(x+z)-f(x)-\nabla f(x)\cdot z\,
\mathds{1}_{\{|z|\leq1\}}\Bigr)\,n_\lambda(x,dz),
\end{align}
where
\[
b_\lambda(x):=\lambda\,b(\lambda x)-\lambda\int_{\{\lambda<|w|\leq1\}}
w\,n(\lambda x,dw)
\qquad\text{and}\qquad
n_\lambda(x,A):=\lambda^2\,n(\lambda x,\lambda A).
\]
Moreover, $\sL^{(\lambda)}\in\sN_\psi(\Lambda_1,\Lambda_2+\Lambda_3,
\Lambda_3)$ for every $\lambda\in(0,1]$. If $\sL$ satisfies
\eqref{e:1.5}, then so does $\sL^{(\lambda)}$, with the same constant $c_0$.
\end{lemma}

\begin{proof}
Let $\sL\in\sN_\psi(\Lambda_1,\Lambda_2,\Lambda_3)$, let $X$ be a Hunt process
associated with $\sL$, and let $\lambda\in(0,1]$.
 For $f\in C_b^2(\R^d)$, set $f_\lambda(x):=f(x/\lambda)$.
We first show that
\begin{equation}\label{e:scal1}
\sL^{(\lambda)}f(x)=\lambda^2\,(\sL f_\lambda)(\lambda x)
\qquad\text{for every }x\in\R^d.
\end{equation}
The second order terms and the term $\lambda b(\lambda x)\cdot\nabla f(x)$ are
obtained from the chain rule. For the jump part, the substitution $w=\lambda z$
gives
\begin{align*}
&\lambda^2\int_{\R^d\setminus\{0\}}\Bigl(f_\lambda(\lambda x+w)
-f_\lambda(\lambda x)-\nabla f_\lambda(\lambda x)\cdot w\,
\mathds{1}_{\{|w|\leq1\}}\Bigr)\,n(\lambda x,dw)\\
&\qquad=\int_{\R^d\setminus\{0\}}\Bigl(f(x+z)-f(x)-\nabla f(x)\cdot z\,
\mathds{1}_{\{|z|\leq1/\lambda\}}\Bigr)\,n_\lambda(x,dz).
\end{align*}
Since $1/\lambda\geq1$, we have
$\mathds{1}_{\{|z|\leq1/\lambda\}}=\mathds{1}_{\{|z|\leq1\}}
+\mathds{1}_{\{1<|z|\leq1/\lambda\}}$, and
\[
\int_{\{1<|z|\leq1/\lambda\}}z\,n_\lambda(x,dz)
=\lambda\int_{\{\lambda<|w|\leq1\}}w\,n(\lambda x,dw).
\]
This proves \eqref{e:scal1}. By \eqref{e:scal1} and the change of variable
$v=\lambda^2s$,
\[
f(Y_t)-f(Y_0)-\int_0^t\sL^{(\lambda)}f(Y_s)\,ds
=f_\lambda(X_{\lambda^2t})-f_\lambda(X_0)
-\int_0^{\lambda^2t}\sL f_\lambda(X_v)\,dv .
\]
The right-hand side is a martingale under $\bP^{\lambda x}$ with respect to
the filtration $\{\sF_{\lambda^2t},t\geq0\}$, because $f_\lambda\in C_b^2(\R^d)$.
Hence $Y$ solves the martingale problem for $(\sL^{(\lambda)},C_b^2(\R^d))$.
The process $Y$ is a conservative Hunt process.

It remains to check the conditions on the coefficients. The matrix
$A(\lambda\,\cdot)$ satisfies \eqref{e:1.2}. Since $\lambda|w|\leq|w|^2$ for
$|w|>\lambda$,
\[
\|b_\lambda\|_\infty\leq\lambda\|b\|_\infty+\sup_{x\in\R^d}
\int_{\{\lambda<|w|\leq1\}}|w|^2\,n(x,dw)\leq\Lambda_2+\Lambda_3 .
\]
Moreover,
\[
\sup_{x\in\R^d}\int_{\R^d\setminus\{0\}}(1\wedge|z|^2)\,n_\lambda(x,dz)
=\sup_{x\in\R^d}\int_{\R^d\setminus\{0\}}(\lambda^2\wedge|w|^2)\,n(x,dw)
\leq\Lambda_3 ,
\]
 and, for every $\delta\in(0,1]$,
\[
\psi_{\sL^{(\lambda)}}(\delta)
=\sup_{x\in\R^d}\int_{\{0<|z|\leq\delta\}}|z|^2\,n_\lambda(x,dz)
=\sup_{x\in\R^d}\int_{\{0<|w|\leq\lambda\delta\}}|w|^2\,n(x,dw)
=\psi_{\sL}(\lambda\delta)\leq\psi(\delta).
\]
Hence $\sL^{(\lambda)}\in\sN_\psi(\Lambda_1,\Lambda_2+\Lambda_3,\Lambda_3)$.
Finally, suppose that $\sL$ satisfies \eqref{e:1.5}. Let $x_0\in\R^d$,
$r\in(0,1]$, $x\in B(x_0,r)$ and let $A\subset B(x_0,2r)^c$ be a Borel set.
Then $\lambda x\in B(\lambda x_0,\lambda r)$,
$\lambda A\subset B(\lambda x_0,2\lambda r)^c$ and $\lambda r\leq1$. Therefore
\[
n_\lambda(x_0,A-x_0)=\lambda^2n(\lambda x_0,\lambda A-\lambda x_0)
\leq c_0\lambda^2n(\lambda x,\lambda A-\lambda x)=c_0\,n_\lambda(x,A-x).
\qedhere
\]
\end{proof}

 In the situation of Lemma~\ref{L:2.2}, exit times and hitting times of
$Y$ and $X$ are related as follows. For every Borel set $A\subset\R^d$,
\begin{equation}\label{e:scal2}
\tau^Y_{\lambda^{-1}A}=\lambda^{-2}\,\tau_A
\qquad\text{and}\qquad
T^Y_{\lambda^{-1}A}=\lambda^{-2}\,T_A ,
\end{equation}
where the superscript $Y$ refers to the process $Y$ and
$\lambda^{-1}A:=\{\lambda^{-1}y:y\in A\}$.

\subsection{Exit time estimates}

Throughout the paper we fix a non-decreasing function
$\chi\in C^\infty([0,\infty))$ such that
\begin{equation}
\chi(s)=s\quad\text{for }s\in[0,4]\qquad\text{and}\qquad
\chi(s)=5\quad\text{for }s\geq6 .
\end{equation}
For $y_0\in\R^d$ we set $f_{y_0}(x):=\chi(|x-y_0|^2)$. Then
$f_{y_0}\in C_b^2(\R^d)$, $0\leq f_{y_0}\leq5$, and
$f_{y_0}(x)=|x-y_0|^2$ for $x\in B(y_0,2)$.
We also set
\begin{equation}\label{e:r0}
r_0:=\frac{\Lambda_1}{4(\Lambda_2+\Lambda_3)}\wedge\frac12
\qquad\text{and}\qquad
c_1:=\frac{10}{\Lambda_1\,d\,r_0^2}.
\end{equation}

\begin{lemma}\label{lem:1.3}
Let $r_0$ and $c_1$ be the constants in \eqref{e:r0}.
\begin{enumerate}
\item[\rm (i)] For every Hunt process $X$ associated with an operator
$\sL\in\sN(\Lambda_1,\Lambda_2,\Lambda_3)$, every $x_0\in\R^d$ and every
$r\in(0,r_0]$,
\begin{equation}\label{e:exit-upper}
\bE^x\bigl[\tau_{B(x_0,r)}\bigr]\leq c_1r^2
\qquad\text{for every }x\in B(x_0,r).
\end{equation}
\item[\rm (ii)]  For every Hunt process $X$ associated with an operator
$\sL\in\sN(\Lambda_1,\Lambda_2+\Lambda_3,\Lambda_3)$ and every $x_0\in\R^d$,
the bound \eqref{e:exit-upper} holds with $r=r_0$.
\end{enumerate}
\end{lemma}

\begin{proof}
We first prove (ii).  Let $\sL\in\sN(\Lambda_1,\Lambda_2+\Lambda_3,\Lambda_3)$, so
that $\|b\|_\infty\leq\Lambda_2+\Lambda_3$, and let $X$ be a Hunt process
associated with $\sL$. Fix $x_0\in\R^d$ and write $f:=f_{x_0}$ and
$\tau:=\tau_{B(x_0,r_0)}$. Let $x\in B(x_0,r_0)$.
Then $\partial_{ij}f(x)=2\delta_{ij}$ and  $|\nabla f(x)|=2|x-x_0|<2r_0$.
By \eqref{e:1.2} and the definition of $r_0$,
\begin{equation}\label{e:2.5}
\frac12\sum_{i,j=1}^{d}a_{ij}(x)\,\partial_{ij}f(x)+b(x)\cdot\nabla f(x)
\geq\Lambda_1d-2r_0(\Lambda_2+\Lambda_3)\geq\frac{\Lambda_1d}{2}.
\end{equation}
 Let $|z|\leq1$. Since $r_0\leq1/2$, both $x$ and $x+z$ belong to
$B(x_0,2)$, where $f$ coincides with $|\cdot-x_0|^2$. Hence
\begin{equation}\label{eq2.11lessthan1}
f(x+z)-f(x)-\nabla f(x)\cdot z=|z|^2\geq0 .
\end{equation}
Let $|z|>1$. Then $|x+z-x_0|>1/2$, so that
$f(x+z)\geq\chi(1/4)=1/4>f(x)$. Hence
\begin{equation}\label{eq2.11greaterthan1}
f(x+z)-f(x)\geq0 .
\end{equation}
It follows from \eqref{e:2.5}, \eqref{eq2.11lessthan1} and
\eqref{eq2.11greaterthan1} that $\sL f\geq\Lambda_1d/2$ on $B(x_0,r_0)$.
Since $M^f$ is a martingale and $X_s\in B(x_0,r_0)$ for $s<\tau$, we obtain
for every $t>0$
\[
\frac{\Lambda_1d}{2}\,\bE^x[t\wedge\tau]
\leq\bE^x\Bigl[\int_0^{t\wedge\tau}\sL f(X_s)\,ds\Bigr]
=\bE^x\bigl[f(X_{t\wedge\tau})\bigr]-f(x)\leq5 .
\]
Letting $t\to\infty$, we get
 $\bE^x[\tau]\leq10/(\Lambda_1d)=c_1r_0^2$. This proves (ii).

\smallskip

We next prove (i).  Let $\sL\in\sN(\Lambda_1,\Lambda_2,\Lambda_3)$ and let $X$ be a
Hunt process associated with $\sL$. Let $x_0\in\R^d$, $r\in(0,r_0]$ and
$x\in B(x_0,r)$. Set $\lambda:=r/r_0\in(0,1]$ and
$Y_t:=\lambda^{-1}X_{\lambda^2t}$. By Lemma~\ref{L:2.2}, $Y$ is a Hunt process
associated with an operator in
$\sN(\Lambda_1,\Lambda_2+\Lambda_3,\Lambda_3)$. By \eqref{e:scal2},
$\tau_{B(x_0,r)}=\lambda^2\,\tau^Y_{B(x_0/\lambda,r_0)}$. By (ii) applied to
$Y$,
\[
\bE^x\bigl[\tau_{B(x_0,r)}\bigr]
=\lambda^2\,\bE_Y^{x/\lambda}\bigl[\tau^Y_{B(x_0/\lambda,r_0)}\bigr]
\leq\lambda^2c_1r_0^2=c_1r^2 . \qedhere
\]
\end{proof}

\begin{corollary}\label{momentsoftau}
In the situation of Lemma~\ref{lem:1.3}(i), for every $x_0\in\R^d$ and
$r\in(0,r_0]$,
\begin{equation}\label{e:exit-second}
\bE^x\bigl[\tau_{B(x_0,r)}^2\bigr]\leq2c_1^2r^4
\qquad\text{for every }x\in B(x_0,r).
\end{equation}
 In the situation of Lemma~\ref{lem:1.3}(ii), the bound
\eqref{e:exit-second} holds with $r=r_0$.
\end{corollary}

\begin{proof}
Let $x_0\in\R^d$ and $r\in(0,r_0]$. Suppose that \eqref{e:exit-upper}
holds for these $x_0$ and $r$.  By Lemma~\ref{lem:1.3}, this is the
case in both situations of the corollary. Let $x\in B(x_0,r)$ and write
$\tau:=\tau_{B(x_0,r)}$.
   On $\{s<\tau\}$ we have $\tau-s=\tau\circ\theta_s$ and
$X_s\in B(x_0,r)$. By the Tonelli theorem and the Markov property,
\[
\bE^x[\tau^2]=2\,\bE^x\Bigl[\int_0^{\infty}\mathds{1}_{\{s<\tau\}}(\tau-s)\,ds
\Bigr]
=2\int_0^\infty\bE^x\Bigl[\mathds{1}_{\{s<\tau\}}\,\bE^{X_s}[\tau]\Bigr]ds
\leq2c_1r^2\,\bE^x[\tau]\leq2c_1^2r^4 . \qedhere
\]
\end{proof}

\begin{remark}
Sometimes it is more convenient to use cubes instead of balls.
Note that for $x_0\in\R^d$ and $r>0$,
\begin{equation}\label{e:2.13}
\kQ(x_0,2r/\sqrt d\,)\subset B(x_0,r)\subset\kQ(x_0,2r).
\end{equation}
\end{remark}

\begingroup
The next lemma gives lower bounds for exit times. Its first part will also be used
in the proof of Theorem~\ref{T:4.5}. We set
\begin{equation}\label{a1}
a_1:=\frac{d}{\Lambda_1}+2\Lambda_2+5\Lambda_3 .
\end{equation}

\begin{lemma}\label{lem:1.4}
Suppose that $X$ is a Hunt process associated with
$\sL\in\sN(\Lambda_1,\Lambda_2,\Lambda_3)$. Let $x_0\in\R^d$ and $r\in(0,1]$.
\begin{enumerate}
\item[\rm (i)] For every $x\in B(x_0,r)$ and every $t>0$,
\begin{equation}\label{e:exit-prob}
\bP^x\bigl(\tau_{B(x_0,r)}\leq t\bigr)\leq\frac{|x-x_0|^2+a_1t}{r^2}.
\end{equation}
\item[\rm (ii)] Let $\gamma>0$ and
$c_2=c_2(\gamma):=\frac12\bigl(\gamma\wedge(4a_1)^{-1}\bigr)$. Then, for
every $x\in B(x_0,r/2)$,
\begin{equation}
\bE^x\bigl[\tau_{B(x_0,r)}\bigr]\geq
\bE^x\bigl[\tau_{B(x_0,r)}\wedge(\gamma r^2)\bigr]\geq c_2r^2 .
\end{equation}
\end{enumerate}
\end{lemma}

\begin{proof}
Let $\sL\in\sN(\Lambda_1,\Lambda_2,\Lambda_3)$, $x_0\in\R^d$ and $r\in(0,1]$.
Write $f:=f_{x_0}$ and $\tau:=\tau_{B(x_0,r)}$.

(i) We first show that $|\sL f|\leq a_1$ on $B(x_0,1)$. Let $y\in B(x_0,1)$.
Then $\partial_{ij}f(y)=2\delta_{ij}$ and $|\nabla f(y)|\leq2$. By
\eqref{e:1.2} and condition (b), the absolute value of the local part of
$\sL f(y)$ is at most $d/\Lambda_1+2\Lambda_2$. If $|z|\leq1$, then
$y+z\in B(x_0,2)$ and $f(y+z)-f(y)-\nabla f(y)\cdot z=|z|^2$.
If $|z|>1$, then $|f(y+z)-f(y)|\leq5$. By \eqref{Levyjm},
\[
\Bigl|\int_{\R^d\setminus\{0\}}\Bigl(f(y+z)-f(y)-\nabla f(y)\cdot z\,
\mathds{1}_{\{|z|\leq1\}}\Bigr)\,n(y,dz)\Bigr|
\leq5\int_{\R^d\setminus\{0\}}(|z|^2\wedge1)\,n(y,dz)\leq5\Lambda_3 .
\]
Hence $|\sL f(y)|\leq a_1$.

Let $x\in B(x_0,r)$ and $t>0$. Since $M^f$ is a martingale and
$X_s\in B(x_0,1)$ for $s<\tau$,
\[
\bE^x\bigl[f(X_{t\wedge\tau})\bigr]
=f(x)+\bE^x\Bigl[\int_0^{t\wedge\tau}\sL f(X_s)\,ds\Bigr]
\leq|x-x_0|^2+a_1t .
\]
On $\{\tau\leq t\}$ we have $|X_\tau-x_0|\geq r$, and therefore
$f(X_{t\wedge\tau})=f(X_\tau)\geq\chi(r^2)=r^2$. Thus
$r^2\,\bP^x(\tau\leq t)\leq|x-x_0|^2+a_1t$, which is \eqref{e:exit-prob}.

(ii) Let $\gamma>0$ and $x\in B(x_0,r/2)$. Since
$2c_2=\gamma\wedge(4a_1)^{-1}$, the bound \eqref{e:exit-prob} gives
$\bP^x(\tau\leq2c_2r^2)\leq1/4+2a_1c_2\leq1/2$. Since $2c_2\leq\gamma$,
\[
\bE^x\bigl[\tau\wedge(\gamma r^2)\bigr]\geq2c_2r^2\,
\bP^x\bigl(\tau>2c_2r^2\bigr)\geq c_2r^2 . \qedhere
\]
\end{proof}

\begin{remark}\label{R:tildeconst}
The class $\sN(\Lambda_1,\Lambda_2+\Lambda_3,\Lambda_3)$ is of the same form as
$\sN(\Lambda_1,\Lambda_2,\Lambda_3)$. Hence Lemma~\ref{lem:1.4} applies to it,
with $a_1$ replaced by
\begin{equation}
\wt a_1:=\frac{d}{\Lambda_1}+2(\Lambda_2+\Lambda_3)+5\Lambda_3
\end{equation}
and $c_2(\gamma)$ replaced by
$\wt c_2(\gamma):=\frac12\bigl(\gamma\wedge(4\wt a_1)^{-1}\bigr)$.
\end{remark}
\endgroup

\subsection{The L\'evy system}

Next we recall the L\'evy system formula of $X$.
It describes the jumps of $X$ in terms of the kernel
$J(x,dy)=n(x,dy-x)$ of \eqref{e:2.1a}.  In the usual terminology, the
pair $(J(x,dy),dt)$ is a \emph{L\'evy system} of $X$.

\begin{proposition}\label{levysysfoondum}
Suppose that $X$ is a Hunt process associated with
$\sL\in\sN(\Lambda_1,\Lambda_2,\Lambda_3)$.
Let $A$ and $B$ be Borel subsets of $\R^d$ with
$\operatorname{dist}(A,B)>0$. Then, for every $x\in\R^d$, the process
\begin{equation}\label{levysystem}
\sum_{s\leq t}\mathds{1}_{\{X_{s-}\in A,\,X_s\in B\}}
-\int_0^t\mathds{1}_A(X_s)\,J(X_s,B)\,ds,\qquad t\geq0,
\end{equation}
is a $\bP^x$-martingale.
\end{proposition}

\begingroup
\begin{proof}
Let $x\in\R^d$. By \cite[Theorem~10]{SDEMGF}, which is derived from the
martingale problem, for every non-negative Borel function $h$ on
$\R^d\times\R^d$ and every stopping time $T$,
\begin{equation}\label{e:levyLM}
\bE^x\Bigl[\sum_{s\leq T}h(X_{s-},X_s)\,\mathds{1}_{\{X_{s-}\neq X_s\}}\Bigr]
=\bE^x\Bigl[\int_0^T\!\!\int_{\R^d\setminus\{0\}}h(X_s,X_s+z)\,n(X_s,dz)\,ds
\Bigr].
\end{equation}
Now let $A$ and $B$ be Borel sets with $\operatorname{dist}(A,B)>0$.
For $y\in A$ we have $B-y\subset\{z:|z|\geq\operatorname{dist}(A,B)\}$. Hence,
by \eqref{Levyjm}, $J(y,B)$ is bounded in $y\in A$, and the integral in
\eqref{levysystem} is at most a constant multiple of $t$. By
\eqref{e:levyLM} with $h=\mathds{1}_A\otimes\mathds{1}_B$, the sum and the
integral in \eqref{levysystem} have the same finite expectation at every
bounded stopping time. Hence the process \eqref{levysystem} is adapted and
integrable, and its expectation vanishes at every bounded stopping time.
Therefore it is a $\bP^x$-martingale.
\end{proof}
\endgroup

\begingroup
We will  use the L\'evy system in the following form.

\begin{corollary}\label{C:levyexit}
Suppose that $X$ is a Hunt process associated with
$\sL\in\sN(\Lambda_1,\Lambda_2,\Lambda_3)$. Let $D\subset\R^d$ be an open set
and let $F\subset\R^d$ be a Borel set with $\operatorname{dist}(D,F)>0$.
Then, for every $x\in D$, every $t\in(0,\infty]$ and every non-negative Borel
function $g$ on $\R_+\times\R^d$,
\begin{equation}\label{e:levyexit}
\bE^x\bigl[g(\tau_D,X_{\tau_D});\,\tau_D\leq t,\ \tau_D<\infty,\
X_{\tau_D}\in F\bigr]
=\bE^x\Bigl[\int_0^{\tau_D\wedge t}\int_Fg(s,w)\,J(X_s,dw)\,ds\Bigr].
\end{equation}
\end{corollary}

\begin{proof}
Let $D$, $F$, $x$ and $g$ be as in the statement. It suffices to consider
$t<\infty$, because the case $t=\infty$ then follows by monotone convergence.
Let $F'\subset F$ be a Borel set and let $0\leq a<b$. Since
$\operatorname{dist}(\overline D,F')>0$, Proposition~\ref{levysysfoondum}
applies to the pair $(\overline D,F')$. If $s<\tau_D$, then $X_s\in D$, so that
$X_s\notin F'$. If $0<\tau_D<\infty$, then $X_{\tau_D-}\in\overline D$.
Hence, by optional stopping at the bounded stopping times
$a\wedge\tau_D\wedge t$ and $b\wedge\tau_D\wedge t$,
\[
\bP^x\bigl(a<\tau_D\leq b\wedge t,\ X_{\tau_D}\in F'\bigr)
=\bE^x\Bigl[\int_0^{\tau_D\wedge t}\mathds{1}_{(a,b]}(s)\,J(X_s,F')\,ds\Bigr].
\]
This is \eqref{e:levyexit} for $g=\mathds{1}_{(a,b]\times F'}$. Both sides of
\eqref{e:levyexit} are finite measures as functions of the set
$\{g=1\}\subset\R_+\times F$ when $g$ is an indicator. They agree on the sets
$(a,b]\times F'$, which form a class closed under intersection that generates
the Borel $\sigma$-field of $(0,\infty)\times F$. Since $\tau_D>0$, they agree
for all indicators, and then for all non-negative Borel functions $g$.
\end{proof}
\endgroup

The next proposition will be used to prove the Harnack inequality.
It is the only place in the elliptic theory where condition \eqref{e:1.5} is
used.

\begin{proposition}\label{L:1.7}
Suppose that $X$ is a Hunt process associated with
$\sL\in\sN(\Lambda_1,\Lambda_2,\Lambda_3)$, and that \eqref{e:1.5} holds.
There is a constant $c_3\geq1$ that depends only on
$(d,\Lambda_1,\Lambda_2,\Lambda_3,c_0)$ such that, for every $x_0\in\R^d$,
every $r\in(0,r_0]$ and every bounded non-negative Borel function $f$
that vanishes on $B(x_0,2r)$,
\[
\bE^x\bigl[f(X_{\tau_{B(x_0,r)}})\bigr]\leq
c_3\,\bE^y\bigl[f(X_{\tau_{B(x_0,r)}})\bigr]
\qquad\text{for all }x,y\in B(x_0,r/2).
\]
Here $r_0$ is the constant in \eqref{e:r0}.
\end{proposition}

\begin{proof}
Let \eqref{e:1.5} hold, and let $x_0\in\R^d$, $r\in(0,r_0]$ and
$x,y\in B(x_0,r/2)$. Write $\tau:=\tau_{B(x_0,r)}$, and recall that
$\tau<\infty$ almost surely by Lemma~\ref{lem:1.3}.
Let $F\subset B(x_0,2r)^c$ be a Borel set. By
Corollary~\ref{C:levyexit} with $D=B(x_0,r)$, $g=1$ and $t=\infty$,
\[
\bP^y(X_\tau\in F)=\bE^y\Bigl[\int_0^\tau n(X_s,F-X_s)\,ds\Bigr]
\geq\frac{n(x_0,F-x_0)}{c_0}\,\bE^y[\tau]
\geq\frac{c_2(1)\,r^2}{c_0}\,n(x_0,F-x_0).
\]
Here we used \eqref{e:1.5} and Lemma~\ref{lem:1.4}(ii) with $\gamma=1$.
Similarly, by \eqref{e:2.2} and Lemma~\ref{lem:1.3}(i),
\[
\bP^x(X_\tau\in F)=\bE^x\Bigl[\int_0^\tau n(X_s,F-X_s)\,ds\Bigr]
\leq c_0^2\,n(x_0,F-x_0)\,\bE^x[\tau]\leq c_0^2c_1r^2\,n(x_0,F-x_0).
\]
Hence $\bP^x(X_\tau\in F)\leq c_3\,\bP^y(X_\tau\in F)$ with
$c_3:=1\vee\bigl(c_0^3c_1/c_2(1)\bigr)$. Since this holds for every Borel set
$F\subset B(x_0,2r)^c$, the same inequality holds for the integrals of
$f$ with respect to the laws of $X_\tau$ under $\bP^x$ and $\bP^y$.
\end{proof}

\section{Martingale problems and stochastic differential equations}\label{S:3}

To study hitting probabilities we need a representation of $X$ as a solution of
a stochastic differential equation.

 Let $\sL\in\sN(\Lambda_1,\Lambda_2,\Lambda_3)$. We fix the measure
\[
\Pi(dv):=|v|^{-(d+3/2)}\,dv\qquad\text{on }\R^d\setminus\{0\}.
\]
It is a $\sigma$-finite measure with infinite total mass and no atoms, and
$\int_{\R^d\setminus\{0\}}(|v|^2\wedge|v|)\,\Pi(dv)<\infty$.
By  \eqref{Levyjm}, $n(x,\cdot)$ is a $\sigma$-finite measure on
$\R^d\setminus\{0\}$ for every $x$. It follows from  \cite[Theorem~6]{Nicole} that  there exists a
Borel measurable map $F:\R^d\times(\R^d\setminus\{0\})\to\R^d$ such that
\begin{equation}\label{poissonization}
n(x,A)=\Pi\bigl(\{v:F(x,v)\in A\}\bigr)\qquad\text{for all }x\in\R^d
\text{ and all Borel sets }A\subset\R^d\setminus\{0\}.
\end{equation}
The value $F(x,v)=0$ is used to encode the absence of a jump from $x$;
see the last assertion of Proposition~\ref{sdemgp}.
By \eqref{poissonization},
\begin{equation}\label{poissonization2}
\int_{\R^d\setminus\{0\}}g(z)\,n(x,dz)
=\int_{\{v:\,F(x,v)\neq0\}}g(F(x,v))\,\Pi(dv)
\end{equation}
for every non-negative Borel function $g$ on $\R^d\setminus\{0\}$.
Taking $g(z)=|z|^2\wedge1$ in \eqref{poissonization2} and using
\eqref{Levyjm}, we obtain
\[
\sup_{x\in\R^d}\int_{\{v:\,F(x,v)\neq0\}}\bigl(|F(x,v)|^2\wedge1\bigr)
\,\Pi(dv)
=\sup_{x\in\R^d}\int_{\R^d\setminus\{0\}}\bigl(|z|^2\wedge1\bigr)\,n(x,dz)
\leq\Lambda_3 .
\]
We denote by $\sigma(x)$ the symmetric positive definite square root of
$A(x)$. Then $\sigma$ is Borel measurable and, by \eqref{e:1.2},
\begin{equation}\label{e:sigma}
\Lambda_1|\xi|^2\leq|\sigma(x)\xi|^2\leq\Lambda_1^{-1}|\xi|^2
\qquad\text{for all }x,\xi\in\R^d.
\end{equation}

The following result is contained in \cite[Theorem~II10]{SDEMGF} and its
proof. It relates the solution of the martingale problem for $\sL$ to a
stochastic differential equation. It is essential in the proofs of the support
theorem and of the Krylov estimate in Section~\ref{S:4}.

\begin{proposition}\label{sdemgp}
Suppose that $X$ is a Hunt process associated with
$\sL\in\sN(\Lambda_1,\Lambda_2,\Lambda_3)$, and let $x\in\R^d$.
 Then there exists a filtered probability space
$(\wh\Omega,\wh{\sF},\{\wh{\sF}_t\}_{t\geq0},\wh{\bP})$ that carries the
following objects:
\begin{enumerate}
\item[\rm (i)] an adapted process with right-continuous paths with left limits,
again denoted by $X$, whose law is the law of $X$ under $\bP^x$;
\item[\rm (ii)] a $d$-dimensional $\{\wh{\sF}_t\}$-Brownian motion $W$;
\item[\rm (iii)] an $\{\wh{\sF}_t\}$-Poisson random measure $\mu$ on
$\R_+\times(\R^d\setminus\{0\})$, independent of $W$, with compensator
$\wh\mu(ds,dv):=ds\,\Pi(dv)$.
\end{enumerate}
Moreover, $\wh{\bP}$-almost surely, for every $t\geq0$,
\begin{align}\label{refSDE}
X_t={}&x+\int_0^t\sigma(X_s)\,dW_s+\int_0^tb(X_s)\,ds
+\int_0^t\!\!\int_{\{|F(X_{s-},v)|\leq1\}}F(X_{s-},v)\,(\mu-\wh\mu)(ds,dv)
\nonumber\\
&+\int_0^t\!\!\int_{\{|F(X_{s-},v)|>1\}}F(X_{s-},v)\,\mu(ds,dv).
\end{align}
In particular, the jump of $X$ at time $s$ is $F(X_{s-},v)$ if $\mu$ has an
atom at $(s,v)$, and $X$ has no jump at time $s$ otherwise.
\end{proposition}

 We state the equation with the truncation $\{|F(X_{s-},v)|\leq1\}$ in
terms of the jump size, as in the proof of \cite[Theorem~II10]{SDEMGF}.
A truncation in terms of the mark, $\{|v|\leq1\}$, would require integrability
properties of $F$ that do not follow from \eqref{Levyjm}.

\section{Lower bounds for hitting probabilities}\label{S:4}

In this section we establish the support theorem, the Krylov estimate and the
hitting probability estimates for a Hunt process $X$ associated with
$\sL\in\sN_\psi(\Lambda_1,\Lambda_2,\Lambda_3)$.

\subsection{The support theorem}\label{S:4.1}

\begingroup
We first rewrite \eqref{refSDE} in a form that separates the jumps of size
larger than a level $\delta\in(0,1)$. We use the notation of
Proposition~\ref{sdemgp} for a fixed starting point $x$. For $\delta\in(0,1)$
and $y\in\R^d$, define
\begin{equation}
b^\delta(y):=b(y)-\int_{\{\delta<|z|\leq1\}}z\,n(y,dz)
\qquad\text{and}\qquad
\overline n_\delta(y):=n\bigl(y,\{z:|z|>\delta\}\bigr).
\end{equation}
 Thus $\overline n_\delta(y)$ is the total rate of jumps of size larger
than $\delta$ from $y$. Since $|z|\leq|z|^2/\delta$ and $1\leq(|z|^2\wedge1)/\delta^2$ for
$|z|>\delta$, condition \eqref{Levyjm} gives
\begin{equation}\label{e:3.3}
\|b^\delta\|_\infty\leq\Lambda_2+\frac{\Lambda_3}{\delta}
\qquad\text{and}\qquad
\|\overline n_\delta\|_\infty \leq \frac{\Lambda_3}{\delta^2}.
\end{equation}
We split the compensated integral in \eqref{refSDE} according to whether
$|F(X_{s-},v)|\leq\delta$ or $\delta<|F(X_{s-},v)|\leq1$. By
\eqref{poissonization2}, the compensator of the second part is
$\int_0^t\int_{\{\delta<|z|\leq1\}}z\,n(X_s,dz)\,ds$. Hence, almost surely,
for every $t\geq0$,
\begin{equation}\label{e:3.1}
X_t=x+\int_0^t\sigma(X_s)\,dW_s+\int_0^tb^\delta(X_s)\,ds+\mathcal K^\delta_t
+\int_0^t\!\!\int_{\{|F(X_{s-},v)|>\delta\}}F(X_{s-},v)\,\mu(ds,dv),
\end{equation}
where
\[
\mathcal K^\delta_t:=\int_0^t\!\!\int_{\{0<|F(X_{s-},v)|\leq\delta\}}
F(X_{s-},v)\,(\mu-\wh\mu)(ds,dv).
\]
Thus $\mathcal K^\delta$ is the compensated sum of the jumps of $X$ of
size at most $\delta$. By \eqref{poissonization2} and \eqref{e:1.3},
$\mathcal K^\delta$ is a square-integrable, purely discontinuous martingale.
Its predictable quadratic variation is
\begin{equation}\label{e:Kdelta}
\langle\mathcal K^\delta\rangle_t=\sum_{i=1}^d\<(\mathcal K^\delta)^i\>_t=\int_0^t\!\!\int_{\{0<|z|\leq\delta\}}
|z|^2\,n(X_s,dz)\,ds\leq t\,\psi_{\sL}(\delta).
\end{equation}
Hence $|\mathcal K^\delta_t|^2-\langle\mathcal K^\delta\rangle_t$ is a martingale.
The last term in \eqref{e:3.1} is the sum of the jumps of $X$ of size larger
than $\delta$. Let
\[
N^\delta_t:=\mu\bigl(\{(s,v):s\leq t,\ |F(X_{s-},v)|>\delta\}\bigr)
.
\]
Thus $N^\delta_t$ is the number of jumps of $X$ of size larger than $\delta$
up to time $t$.
By \eqref{poissonization}, the process
$N^\delta_t-\int_0^t\overline n_\delta(X_s)\,ds$ is a martingale.

\begin{remark}
The decomposition \eqref{e:3.1} plays the role of Meyer's construction
\cite{merge}, in which the jumps of size larger than $\delta$ are removed
from $X$; see also \cite[Lemma~2.6]{BBCK}. Two points deserve attention.
First, removing the jumps of size in $(\delta,1]$ changes the drift from $b$
to $b^\delta$, because these jumps are compensated in \eqref{e:1.1}.
Second, we do not assume uniqueness for the martingale problem for $\sL$.
For this reason we do not construct the truncated process as a separate
Markov process. Instead we remove the large jumps of the given process $X$
by a change of measure.
\end{remark}
\endgroup

The following support theorem was claimed in \cite[Theorem~4.2]{Mohammud}.
However, the proof there contains a critical error in the lower bound for the
probability $\bQ(\sup_{t\leq t_0}|D_t|\geq\eps)$ in the last line of
page~33. We present a different approach.

We need the following fact about continuous martingales. There is a
positive non-decreasing function $\Upsilon$ on $(0,\infty)$ that depends only
on $(d,\Lambda_1)$ with the following property. Let $B$ be a $d$-dimensional
Brownian motion on some filtered probability space, and let $\{\sigma_s\}$ be
a progressively measurable process with values in the $d\times d$ matrices
that satisfies \eqref{e:sigma} in place of $\sigma(x)$. Then
\begin{equation}\label{bdsforcontmart}
\bP\Bigl(\sup_{t\in[0,\gamma]}\Bigl|\int_0^t\sigma_s\,dB_s\Bigr|<\eta\Bigr)
\geq\Upsilon\bigl(\eta/\sqrt\gamma\,\bigr)
\qquad\text{for all }\gamma>0\text{ and }\eta>0 .
\end{equation}
For $\gamma=1$ this follows from the argument in the proof of the support
theorem for diffusions in \cite[Section~I.8]{Bass}. The general case follows
by Brownian scaling.

\begin{theorem}[Support theorem]\label{T:4.1}
For all $\gamma>0$ and $\varsigma>0$ there exists a positive non-decreasing
function $\Phi^{(\gamma,\varsigma)}$ on $(0,\infty)$ that depends only on
$(d,\Lambda_1,\Lambda_2,\Lambda_3,\psi,\gamma,\varsigma)$ such that the
following holds. Let $X$ be a Hunt process associated with
$\sL\in\sN_\psi(\Lambda_1,\Lambda_2,\Lambda_3)$. Let $x_0\in\R^d$, and let
$\ell:[0,\gamma]\to\R^d$ be a Lipschitz continuous function with
$\ell(0)=x_0$ and $|\ell'(t)|\leq\varsigma$ for almost every
$t\in[0,\gamma]$. Then, for every $\eps>0$,
\begin{equation}\label{support}
\bP^{x_0}\Bigl(\sup_{t\in[0,\gamma]}|X_t-\ell(t)|<\eps\Bigr)
\geq\Phi^{(\gamma,\varsigma)}(\eps).
\end{equation}
Moreover, for every $\eps>0$, the number $\Phi^{(\gamma,\varsigma)}(\eps)$ is
non-increasing in $\gamma$ and in $\varsigma$.
\end{theorem}

\begingroup
\begin{proof}
Let $\sL\in\sN_\psi(\Lambda_1,\Lambda_2,\Lambda_3)$, and let $X$, $x_0$,
$\gamma$, $\varsigma$, $\ell$ and $\eps$ be as in the statement.
We divide the proof into four steps.

\smallskip

(i) (Definition of $\Phi^{(\gamma,\varsigma)}$.)
Set
\[
\delta=\delta(\gamma,\eps):=\frac12\sup\Bigl\{\delta'\in(0,1]:
\psi(\delta')\leq\frac{\eps^2}{8\gamma}\,
\Upsilon\Bigl(\frac{\eps}{2\sqrt\gamma}\Bigr)\Bigr\}.
\]
The set on the right-hand side is non-empty because
$\lim_{\delta'\downarrow0}\psi(\delta')=0$. Hence $\delta\in(0,1/2]$. Since
$\psi$ is non-decreasing,
\begin{equation}\label{e:delta}
\psi(\delta)\leq\frac{\eps^2}{8\gamma}\,
\Upsilon\Bigl(\frac{\eps}{2\sqrt\gamma}\Bigr).
\end{equation}
The right-hand side of \eqref{e:delta} is non-decreasing in $\eps$ and
non-increasing in $\gamma$. Hence the same is true for $\delta(\gamma,\eps)$. We define
\begin{equation}\label{e:Phi}
\Phi^{(\gamma,\varsigma)}(\eps):=\frac14\,
\Upsilon\Bigl(\frac{\eps}{2\sqrt\gamma}\Bigr)^2
\exp\Bigl(-\frac{2\gamma\Lambda_3}{\delta^2}
-\frac{\gamma}{\Lambda_1}\Bigl(\varsigma+\Lambda_2+\frac{\Lambda_3}{\delta}
\Bigr)^2\Bigr),\qquad\delta=\delta(\gamma,\eps).
\end{equation}
This function is positive, non-decreasing in $\eps$, and non-increasing in
$\gamma$ and in $\varsigma$. It depends only on
$(d,\Lambda_1,\Lambda_2,\Lambda_3,\psi,\gamma,\varsigma)$.

\smallskip

(ii) (Measure $\bQ$.) We work on the filtered probability space
$(\wh\Omega,\wh{\sF},\{\wh{\sF}_t\}_{t\geq0},\wh{\bP})$ of
Proposition~\ref{sdemgp} with $x=x_0$, and we use the decomposition
\eqref{e:3.1} with $\delta=\delta(\gamma,\eps)$. For $s\in[0,\gamma]$, set
\[
H_s:=\sigma(X_s)^{-1}\bigl(\ell'(s)-b^\delta(X_s)\bigr).
\]
By \eqref{e:sigma} and \eqref{e:3.3},
\begin{equation}\label{e:Hbound}
|H_s|^2\leq h_*^2:=\frac{1}{\Lambda_1}
\Bigl(\varsigma+\Lambda_2+\frac{\Lambda_3}{\delta}\Bigr)^2 .
\end{equation}
 By the Dol\'eans-Dade exponential formula \cite[Theorem~9.39]{HWY},
the unique solution $Z$ of the equation
\[
dZ_t=Z_{t-}\bigl(H_t\cdot dW_t-dN^\delta_t+\overline n_\delta(X_t)\,dt\bigr),
\qquad Z_0=1,
\]
is given by
\begin{equation}\label{e:Zdef}
Z_t=\mathds{1}_{\{N^\delta_t=0\}}\exp\Bigl(\int_0^t\overline n_\delta(X_s)\,ds\Bigr)M_t,
\qquad\text{where}\quad
M_t:=\exp\Bigl(\int_0^tH_s\cdot dW_s-\frac12\int_0^t|H_s|^2\,ds\Bigr).
\end{equation}
Here we used that $N^\delta$ has jumps of size $1$ only, because, almost
surely, the Poisson random measure $\mu$ has no two atoms with the same time
coordinate. By \eqref{e:Hbound}, $M$ is a continuous martingale. Moreover,
\[
M_t^2=\exp\Bigl(\int_0^t2H_s\cdot dW_s-\frac12\int_0^t|2H_s|^2\,ds\Bigr)
\exp\Bigl(\int_0^t|H_s|^2\,ds\Bigr),
\]
and the first factor has expectation $1$. Hence, by \eqref{e:Hbound},
\begin{equation}\label{e:3.7}
\sup_{t\in[0,\gamma]}\wh{\bE}\bigl[M_t^2\bigr]\leq e^{h_*^2\gamma}.
\end{equation}
By \eqref{e:Zdef} and \eqref{e:3.3}, $0\leq Z_t\leq e^{\gamma\Lambda_3/\delta^2}M_t$
for $t\in[0,\gamma]$. Together with \eqref{e:3.7}, this gives
\begin{equation}\label{e:4.11}
\sup_{t\in[0,\gamma]}\wh{\bE}\bigl[Z_t^2\bigr]
\leq e^{(2\Lambda_3\delta^{-2}+h_*^2)\gamma}.
\end{equation}
The process $Z$ is the stochastic exponential of a local martingale, and
hence a local martingale. On $[0,\gamma]$ it is dominated by
$e^{\gamma\Lambda_3/\delta^2}\sup_{t\leq\gamma}M_t$, which is square
integrable by Doob's inequality and \eqref{e:3.7}. Hence $Z$ is a
non-negative martingale on $[0,\gamma]$ with $Z_0=1$. We define a probability
measure $\bQ$ on $\wh{\sF}_\gamma$ by $d\bQ:=Z_\gamma\,d\wh{\bP}$.

\smallskip

(iii) (Girsanov transform.) First,
$\bQ(N^\delta_\gamma\geq1)=\wh{\bE}[Z_\gamma;N^\delta_\gamma\geq1]=0$. Hence,
$\bQ$-almost surely, the last term in \eqref{e:3.1} vanishes for
$t\in[0,\gamma]$. By Girsanov's theorem for semimartingales (see, for
example, \cite[Corollaries~12.16 and~12.17]{HWY}), the process
\[
\wt W_t:=W_t-\int_0^t\frac{1}{Z_{s-}}\,d\<W,Z\>_s=W_t-\int_0^tH_s\,ds,
\qquad t\in[0,\gamma],
\]
is a $d$-dimensional Brownian motion under $\bQ$. Since
$\sigma(X_s)H_s=\ell'(s)-b^\delta(X_s)$ and $\ell(0)=x_0$, the decomposition
\eqref{e:3.1} gives, $\bQ$-almost surely,
\begin{equation}\label{e:3.9}
X_t-\ell(t)=\int_0^t\sigma(X_s)\,d\wt W_s+\mathcal K^\delta_t
\qquad\text{for every }t\in[0,\gamma].
\end{equation}
 The process $Z$ jumps only at the first jump time of $N^\delta$. Since
$\mu$ has no two atoms with the same time coordinate, $\mathcal K^\delta$ does
not jump at that time. The process
$|\mathcal K^\delta|^2-\langle\mathcal K^\delta\rangle$ is a purely
discontinuous $\wh{\bP}$-martingale, and it jumps only when $\mathcal K^\delta$
jumps. Hence its quadratic covariation with $Z$ vanishes. By the product rule,
its product with $Z$ is a $\wh{\bP}$-local martingale. Therefore
$|\mathcal K^\delta|^2-\langle\mathcal K^\delta\rangle$ is a $\bQ$-local
martingale.
By Doob's inequality, applied along a localizing sequence, and by
\eqref{e:Kdelta},
\begin{equation}\label{e:Kdelta2}
\bQ\Bigl(\sup_{t\in[0,\gamma]}|\mathcal K^\delta_t|\geq\frac\eps2\Bigr)
\leq\frac{4}{\eps^2}\,\bE^{\bQ}\bigl[\langle\mathcal K^\delta\rangle_\gamma\bigr]
\leq\frac{4\gamma\,\psi(\delta)}{\eps^2}.
\end{equation}

\smallskip

(iv) (Support property.) Let $E:=\{\sup_{t\in[0,\gamma]}|X_t-\ell(t)|<\eps\}$.
By \eqref{e:3.9}, \eqref{bdsforcontmart} with $\eta=\eps/2$,
\eqref{e:Kdelta2} and \eqref{e:delta},
\[
\bQ(E)\geq\bQ\Bigl(\sup_{t\in[0,\gamma]}\Bigl|\int_0^t\sigma(X_s)\,
d\wt W_s\Bigr|<\frac\eps2\Bigr)
-\bQ\Bigl(\sup_{t\in[0,\gamma]}|\mathcal K^\delta_t|\geq\frac\eps2\Bigr)
\geq\frac12\,\Upsilon\Bigl(\frac{\eps}{2\sqrt\gamma}\Bigr).
\]
On the other hand, by the Cauchy--Schwarz inequality and \eqref{e:4.11},
\[
\bQ(E)= \wh{\bE}\bigl[Z_\gamma;E\bigr]
\leq\wh{\bE}\bigl[Z_\gamma^2\bigr]^{1/2}\,\wh{\bP}(E)^{1/2}
\leq e^{(\Lambda_3\delta^{-2}+h_*^2/2)\gamma}\,\wh{\bP}(E)^{1/2}.
\]
Combining the last two displays with \eqref{e:Hbound} and \eqref{e:Phi}, we
obtain $\wh{\bP}(E)\geq\Phi^{(\gamma,\varsigma)}(\eps)$. Since
$\wh{\bP}(E)=\bP^{x_0}(E)$, this proves \eqref{support}.
\end{proof}
\endgroup

 We shall use the support theorem in the following scaled form, which
covers balls and cubes at the same time. Let
$\wt\Phi^{(\gamma,\varsigma)}$ denote the function of Theorem~\ref{T:4.1}
for the class $\sN_\psi(\Lambda_1,\Lambda_2+\Lambda_3,\Lambda_3)$, that is,
with $\Lambda_2+\Lambda_3$ in place of $\Lambda_2$. For $0<\delta\leq\Theta$ and
$\eps>0$ we set
\begin{equation}\label{e:PhidT}
\Phi_{\delta,\Theta}(\eps):=\wt\Phi^{(\Theta,\,(2\vee\sqrt d)/\delta)}(\eps)
\qquad\text{and}\qquad\Phi_1:=\Phi_{1,1}.
\end{equation}
By Theorem~\ref{T:4.1}, $\Phi_{\delta,\Theta}(\eps)$ is positive, non-decreasing in
$\eps$ and in $\delta$, and non-increasing in $\Theta$. It depends only on
$(d,\Lambda_1,\Lambda_2,\Lambda_3,\psi,\delta,\Theta)$.

\begin{proposition}\label{C:4.2}
Suppose that $X$ is a Hunt process associated with
$\sL\in\sN_\psi(\Lambda_1,\Lambda_2,\Lambda_3)$.
 Let $0<\delta\leq\Theta$, $x_0\in\R^d$ and $r\in(0,1]$, and let $D$ be either
the ball $B(x_0,r)$ or the cube $\kQ(x_0,r)$. Let $y,z\in D$ and $h>0$ be such
that $B(y,h)\cup B(z,h)\subset D$. Then, for every
$s\in[\delta r^2,\Theta r^2]$,
\begin{equation}\label{e:hit-time}
\bP^y\bigl(\tau_D>s\ \text{ and }\ X_s\in B(z,h)\bigr)
\geq\Phi_{\delta,\Theta}(h/r).
\end{equation}
In particular,
\begin{equation}\label{e:hit-ell}
\bP^y\bigl(T_{B(z,h)}<\tau_D\bigr)\geq\Phi_1(h/r).
\end{equation}
\end{proposition}

\begingroup
\begin{proof}
Let $\sL\in\sN_\psi(\Lambda_1,\Lambda_2,\Lambda_3)$, and let $\delta$,  $\Theta$,
$x_0$, $r$, $D$, $y$, $z$, $h$ and $s$ be as in the statement.
Set $Y_t:=r^{-1}X_{r^2t}$. By Lemma~\ref{L:2.2} with $\lambda=r$, the process
$Y$ is a Hunt process associated with an operator in
$\sN_\psi(\Lambda_1,\Lambda_2+\Lambda_3,\Lambda_3)$. Set
$\gamma:=s/r^2\in[\delta,\Theta]$ and
\[
\ell(t):=\frac1r\Bigl(y+\frac t\gamma(z-y)\Bigr),\qquad t\in[0,\gamma].
\]
The diameter of $D$ is at most $(2\vee\sqrt d)\,r$. Hence
$|\ell'(t)|=|z-y|/(r\gamma)\leq(2\vee\sqrt d)/\delta$. By
Theorem~\ref{T:4.1}, applied to $Y$ started from $y/r$, and by the
monotonicity of $\wt\Phi^{(\gamma,\varsigma)}$ in $\gamma$,
\[
\bP^y\Bigl(\sup_{t\in[0,\gamma]}\bigl|X_{r^2t}-r\ell(t)\bigr|<h\Bigr)
\geq\wt\Phi^{(\gamma,\,(2\vee\sqrt d)/\delta)}(h/r)\geq\Phi_{\delta,\Theta}(h/r).
\]
For every $t\in[0,\gamma]$, the point $r\ell(t)$ lies on the segment from $y$
to $z$. Since $D$ is convex and contains $B(y,h)\cup B(z,h)$, it contains
$B(r\ell(t),h)$. Hence, on the event in the last display, $X_v\in D$ for all
$v\in[0,s]$, and $X_s\in B(r\ell(\gamma),h)=B(z,h)$. This proves
\eqref{e:hit-time}. The bound \eqref{e:hit-ell} follows from
\eqref{e:hit-time} with $\delta=\Theta=1$ and $s=r^2$.
\end{proof}
\endgroup

\subsection{Krylov's estimate for non-local operators}

We quote the parabolic version of the Aleksandrov--Bakelman--Pucci estimate
from \cite[Theorem~2]{Krylovseq}. We use it to prove the Krylov estimate in
Theorem~\ref{Krylovineq}.

Let $\zeta\in C_c^\infty(\R^{d+1})$ be the standard mollifier defined by
\begin{equation}
\zeta(t,x):=
\begin{cases}
c_\zeta\exp\Bigl(\dfrac{1}{t^2-1}\Bigr)\exp\Bigl(\dfrac{1}{|x|^2-1}\Bigr),
&|t|<1,\ |x|<1,\\[6pt]
0,&\text{otherwise},
\end{cases}
\end{equation}
where $c_\zeta>0$ is chosen so that
$\int_{\R}\int_{\R^d}\zeta(t,x)\,dx\,dt=1$.
For $\eps>0$, set
$\zeta^\eps(t,x):=\eps^{-(d+1)}\zeta(t/\eps,x/\eps)$.
For a locally integrable function $h$ on $\R\times\R^d$, we define its
space-time mollification by
\begin{equation}
h^\eps(t,x):=\int_{\R}\int_{\R^d}\zeta^\eps(t-s,x-y)\,h(s,y)\,dy\,ds .
\end{equation}

\begin{lemma}\label{lemma4.3}
Let $r>0$ and $x_0\in\R^d$. Let $f\geq0$ be a function in
$L^{d+1}(\R\times\R^d)$ that vanishes outside $(0,\infty)\times B(x_0,r)$.
Then there exists a bounded non-positive function $G$ on $\R\times\R^d$ that
vanishes on $(-\infty,0)\times\R^d$ and has the following properties.
\begin{enumerate}
\item[\rm (i)] For every $t>0$, the function $x\mapsto G(t,x)$ is convex in
$B(x_0,2r)$. For every $x\in\R^d$, the function $t\mapsto G(t,x)$ is
non-increasing.
\item[\rm (ii)] There is a constant $C_1>0$ that depends only on $d$ such that,
for every symmetric non-negative definite matrix $A=(a^{ij})$,  every
$\eps\in(0,r/2)$ and every $(t,x)\in(0,\infty)\times B(x_0,r)$,
\[
\sum_{i,j=1}^{d}a^{ij}\frac{\partial^2G^\eps}{\partial x_i\partial x_j}(t,x)
-\frac{\partial G^\eps}{\partial t}(t,x)
\geq C_1(\det A)^{1/(d+1)}f^\eps(t,x).
\]
\item[\rm (iii)]  For every $\eps\in(0,r/2)$ and every
$(t,x)\in(0,\infty)\times B(x_0,r)$,
\[
|\nabla_xG^\eps(t,x)|\leq-\frac2r\,G^\eps(t,x).
\]
\item[\rm (iv)] There is a constant $C_2>0$ that depends only on $(d,r)$ such that
$\|G\|_\infty\leq C_2\,\|f\|_{L^{d+1}((0,\infty)\times B(x_0,r))}$.
\end{enumerate}
\end{lemma}

Property (iii) is a consequence of (i). Indeed, let $\eps\in(0,r/2)$,
$t>0$ and $x\in B(x_0,r)$. The function $G^\eps(t,\cdot)$ is non-positive, and
it is convex in $B(x_0,3r/2)$ as an average of functions that are convex in
$B(x_0,2r)$. For every unit vector $e$, convexity gives
$0\geq G^\eps(t,x+\tfrac r2e)\geq G^\eps(t,x)+\tfrac r2\,e\cdot
\nabla_xG^\eps(t,x)$. This is (iii).

\begin{theorem}\label{Krylovineq}
Suppose that $X$ is a Hunt process associated with
$\sL\in\sN(\Lambda_1,\Lambda_2,\Lambda_3)$. For every $\vartheta>0$ there is a
constant $C_3>0$ that depends only on
$(d,\Lambda_1,\Lambda_2,\Lambda_3,\vartheta)$ such that, for every
$x_0\in\R^d$, every Borel function
$f\in L^{d+1}(\R_+\times B(x_0,1/4))$ and every $x\in B(x_0,1/4)$,
\begin{equation}\label{e:Krylov-loc}
\bE^x\Bigl[\int_0^{\tau_{B(x_0,1/4)}}e^{-\vartheta s}\,|f(s,X_s)|\,ds\Bigr]
\leq C_3\,\|f\|_{L^{d+1}(\R_+\times B(x_0,1/4))}.
\end{equation}
\end{theorem}

\begin{proof}
The proof follows the idea of \cite[Theorem~1.1]{kroloyinequjump}.
Let $\sL\in\sN(\Lambda_1,\Lambda_2,\Lambda_3)$, $\vartheta>0$, $x_0\in\R^d$
and $x\in B(x_0,1/4)$. Write $\tau:=\tau_{B(x_0,1/4)}$, and for an integer
$n\geq1$ set $D_n:=(0,n)\times B(x_0,1/4)$.

\smallskip

(i)  We first assume that $f$ is a non-negative continuous function
with compact support in $D_n$. Define
\begin{equation}
g_n(t,y):=
\begin{cases}
f(n-t,y),&(t,y)\in D_n,\\
0,&\text{elsewhere}.
\end{cases}
\end{equation}
 Then $g_n$ is a non-negative continuous function on $\R\times\R^d$
with compact support in $D_n$. Let $G_n$ be the function of
Lemma~\ref{lemma4.3} for $g_n$ and $r=1$, and let $\eps\in(0,1/4)$.
The function $G_n^\eps$ is smooth and bounded together with all its
derivatives. By Proposition~\ref{sdemgp}, It\^o's formula and
\eqref{poissonization2},
\begin{align}\label{3.4eq1}
&\bE^x\Bigl[e^{-\vartheta(\tau\wedge n)}G_n^\eps\bigl(n-\tau\wedge n,
X_{\tau\wedge n}\bigr)\Bigr]-G_n^\eps(n,x)\nonumber\\
&\qquad=\bE^x\Bigl[\int_0^{\tau\wedge n}e^{-\vartheta s}\,
\bigl(\sL G_n^\eps-\partial_tG_n^\eps-\vartheta G_n^\eps\bigr)(n-s,X_s)\,ds
\Bigr].
\end{align}
Here $\sL$ acts on the space variable and $\partial_t$ is the derivative with
respect to the first variable.
We estimate the integrand at a point $(t,y)\in(0,n]\times B(x_0,1/4)$.
By Lemma~\ref{lemma4.3}(ii), applied to the matrix $A(y)/2$, and by \eqref{e:1.2},
\[
\frac12\sum_{i,j=1}^{d}a_{ij}(y)\,\partial_{ij}G_n^\eps(t,y)
-\partial_tG_n^\eps(t,y)
\geq C_1\Bigl(\frac{\Lambda_1}{2}\Bigr)^{d/(d+1)}g_n^\eps(t,y).
\]
By Lemma~\ref{lemma4.3}(iii) and condition (b),
\begin{equation}
b(y)\cdot\nabla_xG_n^\eps(t,y)\geq2\Lambda_2\,G_n^\eps(t,y)
\geq-2\Lambda_2\,\|G_n\|_\infty .
\end{equation}
The function $G_n^\eps(t,\cdot)$ is convex in $B(x_0,3/2)$, and
$y+z\in B(x_0,3/2)$ for $|z|\leq1$. Hence
\begin{equation}
G_n^\eps(t,y+z)-G_n^\eps(t,y)-\nabla_xG_n^\eps(t,y)\cdot z\geq0
\qquad\text{for }|z|\leq1 .
\end{equation}
By \eqref{Levyjm}, $n(y,\{|z|>1\})\leq\Lambda_3$, and therefore
\begin{equation}
\int_{\{|z|>1\}}\bigl(G_n^\eps(t,y+z)-G_n^\eps(t,y)\bigr)\,n(y,dz)
\geq-2\Lambda_3\,\|G_n\|_\infty .
\end{equation}
Finally, $-\vartheta G_n^\eps\geq0$. Since $G_n^\eps\leq0$, the left-hand
side of \eqref{3.4eq1} is at most $-G_n^\eps(n,x)\leq\|G_n\|_\infty$.
Combining these estimates with \eqref{3.4eq1}, we obtain
\[
\|G_n\|_\infty\geq C_1\Bigl(\frac{\Lambda_1}{2}\Bigr)^{d/(d+1)}
\bE^x\Bigl[\int_0^{\tau\wedge n}e^{-\vartheta s}g_n^\eps(n-s,X_s)\,ds\Bigr]
-\frac{2(\Lambda_2+\Lambda_3)}{\vartheta}\,\|G_n\|_\infty .
\]
By Lemma~\ref{lemma4.3}(iv),
$\|G_n\|_\infty\leq C_2\|g_n\|_{L^{d+1}}=C_2\|f\|_{L^{d+1}(D_n)}$, where
$C_2=C_2(d,1)$. Hence
\begin{equation}\label{eq:krylov-smooth-eps}
\bE^x\Bigl[\int_0^{\tau\wedge n}e^{-\vartheta s}g_n^\eps(n-s,X_s)\,ds\Bigr]
\leq C_3\,\|f\|_{L^{d+1}(D_n)},
\qquad
C_3:=\frac{C_2\bigl(1+2(\Lambda_2+\Lambda_3)/\vartheta\bigr)}
{C_1(\Lambda_1/2)^{d/(d+1)}} .
\end{equation}
Since $g_n$ is continuous with compact support,
$\lim_{\eps\downarrow0}g_n^\eps=g_n$ uniformly on $\R\times\R^d$. Moreover,
$g_n(n-s,X_s)=f(s,X_s)$ for $s<\tau\wedge n$. Letting $\eps\downarrow0$ in
\eqref{eq:krylov-smooth-eps}, we obtain
\begin{equation}\label{eq:smooth-krylov}
\bE^x\Bigl[\int_0^{\tau\wedge n}e^{-\vartheta s}f(s,X_s)\,ds\Bigr]
\leq C_3\,\|f\|_{L^{d+1}(D_n)}
\end{equation}
for every non-negative continuous function $f$ with compact support in $D_n$.

\smallskip

(ii) We now consider a general Borel function
$f\in L^{d+1}(\R_+\times B(x_0,1/4))$. Define a finite measure $\nu_n$ on $D_n$ by
\[
\nu_n(A):=\bE^x\Bigl[\int_0^{\tau\wedge n}e^{-\vartheta s}\,
\mathds{1}_A(s,X_s)\,ds\Bigr],\qquad A\subset D_n\text{ Borel}.
\]
 By \eqref{eq:smooth-krylov}, applied to $|\varphi|$,
\[
\Bigl|\int_{D_n}\varphi\,d\nu_n\Bigr|\leq C_3\,\|\varphi\|_{L^{d+1}(D_n)}
\qquad\text{for every }\varphi\in C_c(D_n).
\]
Since $C_c(D_n)$ is dense in $L^{d+1}(D_n)$, the functional
$\varphi\mapsto\int_{D_n}\varphi\,d\nu_n$ extends to a bounded linear
functional on $L^{d+1}(D_n)$ with norm at most $C_3$. By the Riesz
representation theorem, there exists $\rho_n\in L^{(d+1)/d}(D_n)$ with
$\|\rho_n\|_{L^{(d+1)/d}(D_n)}\leq C_3$ such that
$\int\varphi\,d\nu_n=\int\varphi\rho_n\,ds\,dy$ for all $\varphi\in C_c(D_n)$.
Hence $\nu_n(ds,dy)=\rho_n(s,y)\,ds\,dy$. Consequently, by H\"older's
inequality,
\[
\bE^x\Bigl[\int_0^{\tau\wedge n}e^{-\vartheta s}|f(s,X_s)|\,ds\Bigr]
=\int_{D_n}|f|\,\rho_n\,ds\,dy
\leq C_3\,\|f\|_{L^{d+1}(\R_+\times B(x_0,1/4))}.
\]
Letting $n\to\infty$ and using the monotone convergence theorem, we obtain
\eqref{e:Krylov-loc}.
\end{proof}

\begin{theorem}\label{T:4.5}
Suppose that $X$ is a Hunt process associated with
$\sL\in\sN(\Lambda_1,\Lambda_2,\Lambda_3)$. For every $\vartheta>0$ there is a
constant $C_4>0$ that depends only on
$(d,\Lambda_1,\Lambda_2,\Lambda_3,\vartheta)$ such that, for every Borel
function $f\in L^{d+1}(\R_+\times\R^d)$ and every $x\in\R^d$,
\begin{equation}\label{e:Krylov-glob}
\bE^x\Bigl[\int_0^\infty e^{-\vartheta s}\,|f(s,X_s)|\,ds\Bigr]
\leq C_4\,\|f\|_{L^{d+1}(\R_+\times\R^d)}.
\end{equation}
\end{theorem}

\begin{proof}
The proof is similar to that of \cite[Theorem~V.5.3]{Bass}.
Let $\sL\in\sN(\Lambda_1,\Lambda_2,\Lambda_3)$, $\vartheta>0$ and
$f\in L^{d+1}(\R_+\times\R^d)$. Define $S_0:=0$,
$S_1:=\inf\{t\geq0:|X_t-X_0|\geq1/4\}$, and
\[
S_{i+1}:=S_i+S_1\circ\theta_{S_i}\qquad\text{for }i\geq1 .
\]
Each $S_i$ is a stopping time.  Under $\bP^x$ we have
$S_1=\tau_{B(x,1/4)}$. Set $t_0:=1/(32a_1)$, where $a_1$ is the constant in
\eqref{a1}. By Lemma~\ref{lem:1.4}(i) with $r=1/4$ and $x_0=x$,
$\bP^x(S_1\leq t_0)\leq16a_1t_0=1/2$ for every $x\in\R^d$. Hence
\begin{equation}\label{eq4.21}
\bE^x\bigl[e^{-\vartheta S_1}\bigr]
\leq\bP^x(S_1\leq t_0)+e^{-\vartheta t_0}\,\bP^x(S_1>t_0)
\leq\frac{1+e^{-\vartheta t_0}}{2}=:\rho<1
\qquad\text{for every }x\in\R^d.
\end{equation}
By \eqref{eq4.21} and the strong Markov property, for $i\geq1$,
\[
\bE^x\bigl[e^{-\vartheta S_{i+1}}\bigr]
=\bE^x\Bigl[e^{-\vartheta S_i}\,\bE^{X_{S_i}}\bigl[e^{-\vartheta S_1}\bigr]
\Bigr]\leq\rho\,\bE^x\bigl[e^{-\vartheta S_i}\bigr].
\]
By induction, $\bE^x[e^{-\vartheta S_i}]\leq\rho^i$ for every $i\geq0$.
By the monotone convergence theorem,
$\bE^x[e^{-\vartheta\lim_{i\to\infty}S_i}]=0$. Hence
$\lim_{i\to\infty}S_i=\infty$ almost surely.

 For $v\geq0$ and $y\in\R^d$, set
$H(v,y):=\bE^y\bigl[\int_0^{S_1}e^{-\vartheta t}|f(v+t,X_t)|\,dt\bigr]$.
By Theorem~\ref{Krylovineq}, applied with $x_0=y$ to the function
$(t,w)\mapsto f(v+t,w)\,\mathds{1}_{B(y,1/4)}(w)$, we have
$H(v,y)\leq C_3\|f\|_{L^{d+1}(\R_+\times\R^d)}$. By the strong Markov
property,
\[
\bE^x\Bigl[\int_{S_i}^{S_{i+1}}e^{-\vartheta s}|f(s,X_s)|\,ds\Bigr]
=\bE^x\bigl[e^{-\vartheta S_i}\,H(S_i,X_{S_i})\bigr]
\leq C_3\,\rho^i\,\|f\|_{L^{d+1}(\R_+\times\R^d)}.
\]
Summing over $i\geq0$, we obtain \eqref{e:Krylov-glob} with
$C_4:=C_3/(1-\rho)$.
\end{proof}

\subsection{Hitting probability estimates}

We now establish the hitting probability estimate of Theorem~\ref{T:4.9}.
First, in Proposition~\ref{hittingprob1}, we obtain a lower bound for the
probability of hitting a subset of a cube before leaving the cube, provided
that the subset fills a sufficiently large proportion of the cube. Next we
use a version of the ``crawling of ink spots'' lemma for cubes
(Lemma~\ref{hittingprob3}), as presented in \cite{Bass}, together with
Proposition~\ref{C:4.2}, in an argument by contradiction. This extends the
estimate to arbitrary sets of positive Lebesgue measure. Finally, we transfer
the estimate from cubes to balls in Corollary~\ref{T:4.10}.

\begin{proposition}\label{hittingprob1}
Let $r_0$ be the constant in \eqref{e:r0} and set
\begin{equation}\label{e:tilder0}
\wt r_0:=\Bigl(\frac{2}{\sqrt d}\wedge1\Bigr)r_0 ,
\end{equation}
 which is the constant $\wt r_0$ of \eqref{e:tr0}.
There exist constants $C_5>0$ and $\eps_0\in(0,1)$ that depend only on
$(d,\Lambda_1,\Lambda_2,\Lambda_3)$ such that the following holds. Let $X$ be
a Hunt process associated with $\sL\in\sN(\Lambda_1,\Lambda_2,\Lambda_3)$.
For every $x_0\in\R^d$, every $r\in(0,\wt r_0]$ and every Borel set
$A\subset\kQ(x_0,r)$ with $|\kQ(x_0,r)\setminus A|\leq\eps_0r^d$,
\[
\bP^x\bigl(T_A<\tau_{\kQ(x_0,r)}\bigr)\geq C_5
\qquad\text{for every }x\in\overline{\kQ(x_0,r/2)}.
\]
\end{proposition}

\begingroup
\begin{proof}
Let $\sL\in\sN(\Lambda_1,\Lambda_2,\Lambda_3)$, and let $X$, $x_0$, $r$ and
$A$ be as in the statement.

\smallskip

(i) (Reduction to the scale $\wt r_0$.) Set $\lambda:=r/\wt r_0\in(0,1]$ and
$Y_t:=\lambda^{-1}X_{\lambda^2t}$. By Lemma~\ref{L:2.2}, $Y$ is a Hunt
process associated with an operator in
$\sN(\Lambda_1,\Lambda_2+\Lambda_3,\Lambda_3)$. By \eqref{e:scal2},
\[
\bP^x\bigl(T_A<\tau_{\kQ(x_0,r)}\bigr)
=\bP_Y^{x/\lambda}\bigl(T^Y_{\lambda^{-1}A}<
\tau^Y_{\kQ(x_0/\lambda,\wt r_0)}\bigr),
\]
and $|\kQ(x_0/\lambda,\wt r_0)\setminus\lambda^{-1}A|
=\lambda^{-d}|\kQ(x_0,r)\setminus A|\leq\eps_0\wt r_0^{\,d}$.
Hence it suffices to prove the proposition for $r=\wt r_0$ and for every Hunt
process $X$ associated with an operator
$\sL\in\sN(\Lambda_1,\Lambda_2+\Lambda_3,\Lambda_3)$. We assume this from now
on. We write $\kQ:=\kQ(x_0,\wt r_0)$ and $\tau:=\tau_{\kQ}$.

\smallskip
(ii) (Moments of $\tau$.) By \eqref{e:2.13} and \eqref{e:tilder0},
$\kQ\subset B(x_0,r_0)$. By Corollary~\ref{momentsoftau},
\begin{equation}\label{e:m2}
\bE^x[\tau^2]\leq\bE^x\bigl[\tau_{B(x_0,r_0)}^2\bigr]\leq m_2:=2c_1^2r_0^4
\qquad\text{for every }x\in\kQ .
\end{equation}
Let $x\in\overline{\kQ(x_0,\wt r_0/2)}$. Then $B(x,\wt r_0/4)\subset\kQ$.
By Lemma~\ref{lem:1.4}(ii) and Remark~\ref{R:tildeconst} with $\gamma=1$,
\begin{equation}\label{e:m1}
\bE^x[\tau]\geq\bE^x\bigl[\tau_{B(x,\wt r_0/4)}\bigr]\geq
m_1:=\wt c_2(1)\,\frac{\wt r_0^{\,2}}{16}.
\end{equation}

\smallskip

(iii) (Occupation time of $\kQ\setminus A$.) Let $\wt C_4$ be the constant of
Theorem~\ref{T:4.5} for the class
$\sN(\Lambda_1,\Lambda_2+\Lambda_3,\Lambda_3)$ and $\vartheta=1$. Set
$t_0:=4m_2/m_1$. By \eqref{e:m2} and Theorem~\ref{T:4.5}, applied to the
function $\mathds{1}_{[0,t_0]\times(\kQ\setminus A)}$,
\begin{align*}
\bE^x\Bigl[\int_0^\tau\mathds{1}_{\kQ\setminus A}(X_s)\,ds\Bigr]
&\leq e^{t_0}\,\bE^x\Bigl[\int_0^{\infty}e^{-s}\,
\mathds{1}_{[0,t_0]\times(\kQ\setminus A)}(s,X_s)\,ds\Bigr]
+\bE^x\bigl[\tau;\tau\geq t_0\bigr]\\
&\leq e^{t_0}\,\wt C_4\,\bigl(t_0\,|\kQ\setminus A|\bigr)^{1/(d+1)}
+\frac{m_2}{t_0}.
\end{align*}
The last term is equal to $m_1/4$. We choose $\eps_0\in(0,1)$ so small that
$e^{t_0}\wt C_4(t_0\eps_0\wt r_0^{\,d})^{1/(d+1)}\leq m_1/4$. Then, for every
Borel set $A\subset\kQ$ with $|\kQ\setminus A|\leq\eps_0\wt r_0^{\,d}$,
\begin{equation}\label{e:occ}
\bE^x\Bigl[\int_0^\tau\mathds{1}_{\kQ\setminus A}(X_s)\,ds\Bigr]
\leq\frac{m_1}{2}\qquad\text{for every }x\in\kQ .
\end{equation}

\smallskip

(iv) (Conclusion.) Let $x\in\overline{\kQ(x_0,\wt r_0/2)}$. On the event
$\{T_A\geq\tau\}$ we have $\int_0^\tau\mathds{1}_A(X_s)\,ds=0$. Hence, by
\eqref{e:m1}, \eqref{e:occ}, the Cauchy--Schwarz inequality and \eqref{e:m2},
\[
m_1\leq\bE^x[\tau]\leq\bE^x\bigl[\tau;T_A<\tau\bigr]
+\bE^x\Bigl[\int_0^\tau\mathds{1}_{\kQ\setminus A}(X_s)\,ds\Bigr]
\leq\bigl(m_2\,\bP^x(T_A<\tau)\bigr)^{1/2}+\frac{m_1}{2}.
\]
Therefore $\bP^x(T_A<\tau)\geq C_5:=m_1^2/(4m_2)$.
\end{proof}
\endgroup

Given an open cube $\kQ=\kQ(w,l)$, we denote by $\overline{\kQ}$ its closure
and by  $\wh{\kQ}:=\overline{\kQ(w,3l)}$ the closed cube with the same
center and three times the side length. The following is
\cite[Proposition~V.7.2]{Bass}, with the slight modification that our cubes
are open instead of closed.

\begin{lemma}\label{hittingprob3}
Let $q\in(0,1)$, $x_0\in\R^d$ and $r\in(0,1]$.
For every Lebesgue measurable set $A\subset\kQ(x_0,r)$ with
$|A|\leq q\,|\kQ(x_0,r)|$, there exists a countable family $\mathcal R$ of
pairwise disjoint open cubes contained in $\kQ(x_0,r)$ such that
\begin{enumerate}
\item[\rm (i)] $|A\cap\kQ|\geq q\,|\kQ|$ for every $\kQ\in\mathcal R$;
\item[\rm (ii)] $|A|\leq q\,|D\cap\kQ(x_0,r)|$, where
$D:=\bigcup_{\kQ\in\mathcal R}\wh{\kQ}$.
\end{enumerate}
\end{lemma}

\begin{theorem}\label{T:4.9}
There exists a non-decreasing function $\phi:(0,1]\to(0,1]$ that depends only
on $(d,\Lambda_1,\Lambda_2,\Lambda_3,\psi)$ such that the following holds.
Let $X$ be a Hunt process associated with
$\sL\in\sN_\psi(\Lambda_1,\Lambda_2,\Lambda_3)$. For every $x_0\in\R^d$, every
$r\in(0,\wt r_0]$ and every Borel set $A\subset\kQ(x_0,r)$ with $|A|>0$,
\[
\bP^x\bigl(T_A<\tau_{\kQ(x_0,r)}\bigr)\geq\phi\bigl(|A|/r^d\bigr)
\qquad\text{for every }x\in\overline{\kQ(x_0,r/2)}.
\]
Here $\wt r_0$ is the constant in \eqref{e:tilder0}.
\end{theorem}

\begin{proof}
The proof follows the idea of \cite[Theorem~V.7.4]{Bass}.
For $\eps\in(0,1]$ define
\begin{equation}
\phi(\eps):=\inf\bP^y\bigl(T_A<\tau_{\kQ(x_0,r)}\bigr),
\end{equation}
where the infimum is taken over all Hunt processes $X$ associated with an
operator $\sL\in\sN_\psi(\Lambda_1,\Lambda_2,\Lambda_3)$, all
$x_0\in\R^d$, all $r\in(0,\wt r_0]$, all $y\in\overline{\kQ(x_0,r/2)}$ and all
Borel sets $A\subset\kQ(x_0,r)$ with $|A|\geq\eps\,r^d$.
The function $\phi$ is non-decreasing and takes values in $[0,1]$.
By Proposition~\ref{hittingprob1}, $\phi(\eps)\geq C_5>0$ for
$\eps\geq1-\eps_0$. Define
\[
q_0:=\inf\{\eps\in(0,1]:\phi(\eps)>0\}.
\]
Then $q_0\leq1-\eps_0<1$. We claim that $q_0=0$, which proves the theorem.
We argue by contradiction and suppose that $q_0>0$.

\smallskip

(i) (Choice of parameters.) Since $0<q_0<1$, we have
$q_0<\tfrac12(\sqrt{1+8q_0}-1)<1$. We fix
$q\in\bigl(q_0,\tfrac12(\sqrt{1+8q_0}-1)\bigr)$ and set $\eta:=(q+q^2)/2$.
Then $\eta<q_0<q$, so that $\phi(q)>0$ and $\phi((q_0+\eta)/2)=0$. Let
\begin{equation}
\beta:=1-\Bigl(\frac{3+q}{4}\Bigr)^{1/d}\in\bigl(0,\tfrac14\bigr)
\qquad\text{and}\qquad
\rho:=\Phi_1\bigl(\beta/36\bigr),
\end{equation}
where $\Phi_1$ is the function in \eqref{e:PhidT}. By the definition of
$\phi$, there exist a Hunt process $X$ associated with an operator in
$\sN_\psi(\Lambda_1,\Lambda_2,\Lambda_3)$, a point $x_*\in\R^d$, a radius
$r_*\in(0,\wt r_0]$, a Borel set $A\subset\kQ_*:=\kQ(x_*,r_*)$ with
$|A|\geq\frac12(q_0+\eta)\,|\kQ_*|$, and a point
$x_1\in\overline{\kQ(x_*,r_*/2)}$ such that
\begin{equation}\label{e:3.12}
\bP^{x_1}\bigl(T_A<\tau_{\kQ_*}\bigr)<\rho\,\phi(q)^2 .
\end{equation}
We have $|A|<q\,|\kQ_*|$. Indeed, otherwise the definition of $\phi$ would
give $\bP^{x_1}(T_A<\tau_{\kQ_*})\geq\phi(q)\geq\rho\,\phi(q)^2$, which
contradicts \eqref{e:3.12}.

\smallskip

(ii) (The set $D_1$.) By Lemma~\ref{hittingprob3}, there is a countable family
$\mathcal R=\{\kQ_k:k\geq1\}$ of pairwise disjoint open cubes in $\kQ_*$ such
that $|A\cap\kQ_k|\geq q\,|\kQ_k|$ for every $k$, and
$|A|\leq q\,|D\cap\kQ_*|$ with $D:=\bigcup_{k\geq1}\wh{\kQ}_k$. Since
$(q_0+\eta)/2>\eta$,
\[
\lim_{N\to\infty}\Bigl|\bigcup_{k=1}^N\wh{\kQ}_k\cap\kQ_*\Bigr|
=|D\cap\kQ_*|\geq\frac{|A|}{q}\geq\frac{q_0+\eta}{2q}\,|\kQ_*|
>\frac{1+q}{2}\,|\kQ_*| .
\]
Hence there is some $N\geq1$ such that
$\bigl|\bigcup_{k=1}^N\wh{\kQ}_k\cap\kQ_*\bigr|>\frac14(1+3q)\,|\kQ_*|$.
Let
\[
D_1:=\bigcup_{k=1}^N\wh{\kQ}_k\cap\kQ\bigl(x_*,(1-\beta)r_*\bigr).
\]
By the definition of $\beta$,
$|\kQ_*\setminus\kQ(x_*,(1-\beta)r_*)|=\frac14(1-q)\,|\kQ_*|$. Hence
\[
|D_1|\geq\Bigl(\frac{1+3q}{4}-\frac{1-q}{4}\Bigr)|\kQ_*|=q\,|\kQ_*| .
\]
By the definition of $\phi$,
\begin{equation}\label{e:4.22}
\bP^x\bigl(T_{D_1}<\tau_{\kQ_*}\bigr)\geq\phi(q)
\qquad\text{for every }x\in\overline{\kQ(x_*,r_*/2)}.
\end{equation}

\smallskip
(iii) (From $D_1$ to $A$.) We claim that
\begin{equation}\label{e:4.23}
\bP^y\bigl(T_A<\tau_{\kQ_*}\bigr)\geq\rho\,\phi(q)
\qquad\text{for every }y\in\overline{D_1}.
\end{equation}
Let $y\in\overline{D_1}$. There is some $k\leq N$ with $y\in\wh{\kQ}_k$, and
$\kQ(y,\beta r_*)\subset\kQ_*$. Write $\kQ_k=\kQ(w,l)$. Then
$|y-w|_\infty\leq3l/2$.
We show that there is some $h\in(0,l/4]$ with
\begin{equation}\label{e:4.23a}
\bP^y\bigl(T_{B(w,h)}<\tau_{\kQ_*}\bigr)\geq\rho .
\end{equation}
Suppose first that $l\geq\beta r_*/9$. Let $h:=\beta r_*/36\leq l/4$. Then
$B(y,h)\subset\kQ(y,\beta r_*)\subset\kQ_*$ and
$B(w,h)\subset\kQ_k\subset\kQ_*$. By \eqref{e:hit-ell} with $D=\kQ_*$,
the left-hand side of \eqref{e:4.23a} is at least $\Phi_1(\beta/36)=\rho$.
Suppose next that $l<\beta r_*/9$. Let $h:=l/4$ and $D:=\kQ(y,4l)$. Then
$D\subset\kQ(y,\beta r_*)\subset\kQ_*$. Moreover $B(y,h)\subset D$, and
$B(w,h)\subset D$ because $|y-w|_\infty+h<2l$. By \eqref{e:hit-ell} for the
cube $D$, whose side length is $4l\leq1$,
\[
\bP^y\bigl(T_{B(w,h)}<\tau_{\kQ_*}\bigr)\geq
\bP^y\bigl(T_{B(w,h)}<\tau_{D}\bigr)\geq\Phi_1(1/16)\geq\Phi_1(\beta/36)
=\rho .
\]
This proves \eqref{e:4.23a}. Since $X$ is right-continuous,
$X_{T_{B(w,h)}}\in\overline{B(w,h)}\subset\overline{\kQ(w,l/2)}$ on
$\{T_{B(w,h)}<\infty\}$. Since $|A\cap\kQ_k|\geq q\,|\kQ_k|$ and
$l\leq r_*\leq\wt r_0$, the definition of $\phi$ gives
$\bP^v(T_{A\cap\kQ_k}<\tau_{\kQ_k})\geq\phi(q)$ for every
$v\in\overline{\kQ(w,l/2)}$. By the strong Markov property and
\eqref{e:4.23a},
\[
\bP^y\bigl(T_A<\tau_{\kQ_*}\bigr)
\geq\bE^y\Bigl[\bP^{X_{T_{B(w,h)}}}\bigl(T_{A\cap\kQ_k}<\tau_{\kQ_k}\bigr);
\,T_{B(w,h)}<\tau_{\kQ_*}\Bigr]\geq\rho\,\phi(q).
\]
This proves the claim \eqref{e:4.23}.

\smallskip

(iv) (Conclusion.) Since $X_{T_{D_1}}\in\overline{D_1}$ on $\{T_{D_1}<\infty\}$,
the strong Markov property, \eqref{e:4.23} and \eqref{e:4.22} give
\[
\bP^{x_1}\bigl(T_A<\tau_{\kQ_*}\bigr)
\geq\bE^{x_1}\Bigl[\bP^{X_{T_{D_1}}}\bigl(T_A<\tau_{\kQ_*}\bigr);
\,T_{D_1}<\tau_{\kQ_*}\Bigr]\geq\rho\,\phi(q)^2 .
\]
This contradicts \eqref{e:3.12}. Hence $q_0=0$.
\end{proof}

\begin{remark}
Our proof follows that of the corresponding result
\cite[Theorem~V.7.4]{Bass} for diffusion processes. However, the proof in
\cite{Bass} contains a gap at line~15 on page~118, since the size of the cube
$R_i^*$ relative to $\kQ(0,1)$ is not controlled there. This is remedied by
the argument above, in which the two cases $l\geq\beta r_*/9$ and
$l<\beta r_*/9$ for the side length $l$ are treated separately.
\end{remark}

\begin{corollary}\label{T:4.10}
There exists a non-decreasing function $\varphi:(0,1]\to(0,1]$ that depends
only on $(d,\Lambda_1,\Lambda_2,\Lambda_3,\psi)$ such that the following
holds. Let $X$ be a Hunt process associated with
$\sL\in\sN_\psi(\Lambda_1,\Lambda_2,\Lambda_3)$. For every $x_0\in\R^d$, every
 $r\in(0,\wt r_0]$ and every Borel set $A\subset B(x_0,r)$ with $|A|>0$,
\begin{equation}\label{e:hitball}
\bP^x\bigl(T_A<\tau_{B(x_0,r)}\bigr)\geq
\varphi\bigl(|A|/|B(x_0,r)|\bigr)
\qquad\text{for every }x\in B(x_0,r/2).
\end{equation}
Here $\wt r_0$ is the constant in \eqref{e:tilder0}.
\end{corollary}

\begingroup
\begin{proof}
The proof is motivated by that of \cite[Corollary~4.9]{Mohammud}; it
clarifies two ambiguous claims in \cite[lines~$-10$ and~$-6$ on
p.~36]{Mohammud}. Let $\sL\in\sN_\psi(\Lambda_1,\Lambda_2,\Lambda_3)$, and
let $X$, $x_0$, $r$ and $A$ be as in the statement. Without loss of
generality $x_0=0$. Set
\[
\eta:=\frac{|A|}{|B(0,r)|}\in(0,1],\qquad\eps:=\frac{\eta}{4d},\qquad
k=k(\eta):=\bigl\lceil\sqrt d/\eps\bigr\rceil .
\]

\smallskip

(i) (A cube that contains a large part of $A$.) Since
$1-(1-2\eps)^d\leq2d\eps=\eta/2$,
\begin{equation}\label{e:4.25}
\bigl|A\cap B(0,(1-2\eps)r)\bigr|\geq|A|-\frac\eta2\,|B(0,r)|=\frac{|A|}{2}.
\end{equation}
Consider the closed cubes of side length $r/k$ with vertices in
$(r/k)\mathbb Z^d$. Their diameter is $\sqrt d\,r/k\leq\eps r$. Let
$\mathcal C$ be the family of those cubes that intersect
$B(0,(1-2\eps)r)$. Each cube in $\mathcal C$ is contained in
$B(0,(1-\eps)r)$, and hence in $[-r,r]^d$. Therefore $\mathcal C$ has at most
$(2k)^d$ elements. By \eqref{e:4.25}, there is a cube $R\in\mathcal C$ with
\begin{equation}\label{e:4.26}
|R\cap A|\geq\frac{|A|}{2(2k)^d}.
\end{equation}
Let $y_0$ be the center of $R$, so that the interior of $R$ is
$\kQ(y_0,r/k)$. Set $A':=A\cap\kQ(y_0,r/k)$. Since $|R|=(r/k)^d$ and
$|A|=\eta\,\omega_dr^d$, \eqref{e:4.26} gives
\[
\frac{|A'|}{(r/k)^d}\geq c_d\,\eta,\qquad\text{where}\quad
c_d:=\frac{\omega_d}{2^{d+1}}\in\bigl(0,\tfrac12\bigr].
\]

\smallskip

(ii) (The probability of hitting $A'$.) Let $\phi$ be the function of Theorem~\ref{T:4.9}. Since
$r/k\leq\wt r_0$, Theorem~\ref{T:4.9} gives
\begin{equation}\label{e:4.27}
\bP^v\bigl(T_{A'}<\tau_{\kQ(y_0,r/k)}\bigr)\geq\phi(c_d\,\eta)
\qquad\text{for every }v\in\overline{\kQ(y_0,r/(2k))}.
\end{equation}
Let $x\in B(0,r/2)$ and $h:=r/(4k)$. Then $B(x,h)\subset B(0,r)$ and
$\overline{B(y_0,h)}\subset\overline{\kQ(y_0,r/(2k))}\subset B(0,r)$. By
\eqref{e:hit-ell} with $D=B(0,r)$,
$\bP^x(T_{B(y_0,h)}<\tau_{B(0,r)})\geq\Phi_1(1/(4k))$. By the strong Markov
property at the time $T_{B(y_0,h)}$ and by \eqref{e:4.27},
\[
\begin{aligned}
\bP^x\bigl(T_A<\tau_{B(0,r)}\bigr)
&\geq\bE^x\Bigl[\bP^{X_{T_{B(y_0,h)}}}\bigl(T_{A'}<\tau_{\kQ(y_0,r/k)}\bigr);
\,T_{B(y_0,h)}<\tau_{B(0,r)}\Bigr]\\
&\geq\phi(c_d\,\eta)\,\Phi_1\Bigl(\frac{1}{4k(\eta)}\Bigr).
\end{aligned}
\]
Thus \eqref{e:hitball} holds with
\[
\varphi(\eta):=\phi(c_d\,\eta)\,\Phi_1\bigl(1/(4k(\eta))\bigr).
\]
The
function $\varphi$ is positive. It is non-decreasing, because $\phi$ and
$\Phi_1$ are non-decreasing and $k(\eta)$ is non-increasing in $\eta$.
\end{proof}
\endgroup

\section{H\"older regularity}\label{S:5}

\begin{proof}[Proof of Theorem~\ref{T:Holder1}]
In view of the lower bound for hitting probabilities in
Corollary~\ref{T:4.10}, the proof follows the standard oscillation-reduction
argument; see, for example, \cite[Theorem~5.1]{Mohammud} and
\cite[Theorem~4.14]{CK03}. Since the jump kernel $n(x,dz)$ considered here is
more general, we include the details. We divide the proof into three steps.

Let $\sL\in\sN_\psi(\Lambda_1,\Lambda_2,\Lambda_3)$, $x_0\in\R^d$ and
$r\in(0,\wt r_0]$, where $\wt r_0$ is the constant in \eqref{e:tilder0}.
Let $u$ be a bounded Borel function on $\R^d$ that is $\sL$-harmonic in
$B(x_0,2r)$. If $u$ vanishes identically, there is nothing to prove.
Otherwise we multiply $u$ by a constant and assume that $\|u\|_\infty=1/2$.

\smallskip

(i) (Parameters.) Let $\varphi$ be the function in Corollary~\ref{T:4.10} and let
$c_1$ be the constant in \eqref{e:r0}. Set $p_0:=\varphi(1/3)\in(0,1]$ and
\begin{equation}\label{e:5.2}
\lambda_0:=\sqrt{1-\frac{p_0}{4}}\vee\frac{1}{\sqrt2}
\qquad\text{and}\qquad
\rho:=\Bigl(\frac{p_0}{80c_1\Lambda_3}\wedge\frac14\Bigr)^{1/2}\sqrt\lambda_0 .
\end{equation}
Then $1/\sqrt2\leq\lambda_0<1$, $0<\rho<1/2$ and $\rho^2/\lambda_0\leq1/4$.
Fix $z_1\in B(x_0,r)$. For $n\geq1$ set
\[
r_n:=\rho^{\,n-1}\,\frac r2,\qquad B_n:=B(z_1,r_n),\qquad
\tau_n:=\tau_{B_n},\qquad M_n:=\sup_{B_n}u,\qquad m_n:=\inf_{B_n}u .
\]
The closure of $B_1$ is contained in $B(x_0,2r)$. We claim that
\begin{equation}\label{e:5.3}
M_n-m_n\leq\lambda_0^{\,n-2}\qquad\text{for every }n\geq1 .
\end{equation}

\smallskip

(ii) (Induction.) Since $\|u\|_\infty=1/2$, we have $M_n-m_n\leq1$ for all $n$.
Hence \eqref{e:5.3} holds for $n=1$ and $n=2$. Let $n\geq2$ and suppose that
\eqref{e:5.3} holds for $1,\ldots,n$. We prove it for $n+1$. Set
\[
A_n:=\Bigl\{x\in B_n:u(x)\leq\frac{M_n+m_n}{2}\Bigr\}.
\]
We may assume that $|A_n|\geq|B_n|/2$. Otherwise we replace $u$ by $-u$,
which is again $\sL$-harmonic in $B(x_0,2r)$ and has the same oscillation on
every ball. Let $A$ be a compact subset of $A_n$ with $|A|\geq|B_n|/3$. Since
$B_{n+1}\subset B(z_1,r_n/2)$ and $r_n\leq\wt r_0$, Corollary~\ref{T:4.10}
gives
\begin{equation}\label{holderhittingtime}
\bP^x(T_A<\tau_n)\geq p_0\qquad\text{for every }x\in B_{n+1}.
\end{equation}
Next, let $1\leq i\leq n-1$ and $x\in B_n$. The sets $B_n$ and $B_{n-i}^c$
are at distance $r_{n-i}-r_n\in(0,1]$. By Corollary~\ref{C:levyexit},
\eqref{Levyjm} and Lemma~\ref{lem:1.3},
\begin{align}\label{ineqrho}
\bP^x\bigl(X_{\tau_n}\notin B_{n-i}\bigr)
&=\bE^x\Bigl[\int_0^{\tau_n}n\bigl(X_s,B_{n-i}^c-X_s\bigr)\,ds\Bigr]
\leq\bE^x\Bigl[\int_0^{\tau_n}n\bigl(X_s,\{|z|\geq r_{n-i}-r_n\}\bigr)\,ds
\Bigr]\nonumber\\
&\leq\frac{\Lambda_3\,\bE^x[\tau_n]}{(r_{n-i}-r_n)^2}
\leq\frac{c_1\Lambda_3\,r_n^2}{(r_{n-i}-r_n)^2}
=\frac{c_1\Lambda_3\,\rho^{2i}}{(1-\rho^i)^2}.
\end{align}

Let $\eps>0$. There are points $y,z\in B_{n+1}$ with $u(y)<m_{n+1}+\eps$
and $u(z)>M_{n+1}-\eps$. Write $p:=\bP^z(T_A<\tau_n)$. By
Lemma~\ref{L:optional},
\begin{align*}
M_{n+1}-m_{n+1}-2\eps
<{}&u(z)-u(y)=\bE^z\bigl[u(X_{T_A\wedge\tau_n})-u(y)\bigr]\\
={}&\bE^z\bigl[u(X_{T_A})-u(y);\,T_A<\tau_n\bigr]\\
&+\bE^z\bigl[u(X_{\tau_n})-u(y);\,T_A\geq\tau_n,\ X_{\tau_n}\in B_{n-1}\bigr]\\
&+\sum_{i=2}^{n-1}\bE^z\bigl[u(X_{\tau_n})-u(y);\,T_A\geq\tau_n,\
X_{\tau_n}\in B_{n-i}\setminus B_{n+1-i}\bigr]\\
&+\bE^z\bigl[u(X_{\tau_n})-u(y);\,T_A\geq\tau_n,\ X_{\tau_n}\notin B_1\bigr].
\end{align*}
On $\{T_A<\tau_n\}$ we have $X_{T_A}\in A$, because $X$ is right-continuous and $A$ is closed. Hence
$u(X_{T_A})-u(y)\leq\frac12(M_n+m_n)-m_n=\frac12(M_n-m_n)$. On
$\{X_{\tau_n}\in B_{j}\}$ with $j\leq n-1$ we have
$u(X_{\tau_n})-u(y)\leq M_j-m_j$. In all cases
$u(X_{\tau_n})-u(y)\leq1$. By the induction hypothesis,
\eqref{holderhittingtime} and \eqref{ineqrho},
\begin{align*}
M_{n+1}&-m_{n+1}-2\eps\\
&\leq\frac{\lambda_0^{\,n-2}p}{2}+\lambda_0^{\,n-3}(1-p)
+\sum_{i=2}^{n-1}\lambda_0^{\,n-i-2}\,
\bP^z(X_{\tau_n}\notin B_{n+1-i})
+\bP^z(X_{\tau_n}\notin B_1)\\
&\leq\lambda_0^{\,n-3}\Bigl(1-\Bigl(1-\frac{\lambda_0}{2}\Bigr)p\Bigr)
+\frac{c_1\Lambda_3\,\lambda_0^{\,n-3}}{(1-\rho)^2}
\sum_{i=2}^{n-1}\Bigl(\frac{\rho^2}{\lambda_0}\Bigr)^{i-1}
+\frac{c_1\Lambda_3\,\rho^{2(n-1)}}{(1-\rho)^2}\\
&\leq\lambda_0^{\,n-3}\Bigl(1-\frac{p_0}{2}\Bigr)
+8c_1\Lambda_3\,\lambda_0^{\,n-3}\,\frac{\rho^2}{\lambda_0}
+4c_1\Lambda_3\,\rho^{2(n-1)}\\
&\leq\lambda_0^{\,n-1}\Bigl(\frac{1-p_0/2}{\lambda_0^2}
+20c_1\Lambda_3\,\frac{\rho^2}{\lambda_0}\Bigr).
\end{align*}
In the third inequality we used $1-\lambda_0/2\geq1/2$, $p\geq p_0$,
$(1-\rho)^{-2}\leq4$ and $\sum_{j\geq1}(\rho^2/\lambda_0)^j\leq2\rho^2/\lambda_0$.
In the last inequality we used $\lambda_0^{-2}\leq2$ and
$\rho^{2(n-1)}\leq\lambda_0^{\,n-1}\rho^2/\lambda_0$. By \eqref{e:5.2},
$\lambda_0^2\geq1-p_0/4$ and $20c_1\Lambda_3\rho^2/\lambda_0\leq p_0/4$. Hence
\[
\frac{1-p_0/2}{\lambda_0^2}+20c_1\Lambda_3\,\frac{\rho^2}{\lambda_0}
\leq\frac{1-p_0/2}{1-p_0/4}+\frac{p_0}{4}\leq1 .
\]
Since $\eps>0$ is arbitrary, $M_{n+1}-m_{n+1}\leq\lambda_0^{\,n-1}$. This
proves \eqref{e:5.3} by induction.

\smallskip

(iii) (H\"older estimate.) Set $\alpha:=\log\lambda_0/\log\rho$. Since
$1/\sqrt2\leq\lambda_0<1$ and $0<\rho<1/2$, we have $\alpha\in(0,1/2)$.
 Let $z_2\in B(x_0,r)$ with $z_2\neq z_1$. Suppose first that
$|z_2-z_1|<r/2$. Let $k\geq0$ be the integer with
$\rho^{k+1}r/2\leq|z_2-z_1|<\rho^kr/2$. Then $z_2\in B_{k+1}$ and
$\rho^{k+1}\leq2|z_2-z_1|/r$. By \eqref{e:5.3},
\[
|u(z_2)-u(z_1)|\leq\lambda_0^{\,k-1}=\lambda_0^{-2}\bigl(\rho^{k+1}\bigr)^{\alpha}
\leq\lambda_0^{-2}\Bigl(\frac{2|z_2-z_1|}{r}\Bigr)^{\alpha}.
\]
If $|z_2-z_1|\geq r/2$, then
$|u(z_2)-u(z_1)|\leq1\leq(2|z_2-z_1|/r)^\alpha$. Since $\|u\|_\infty=1/2$ and
$z_1\in B(x_0,r)$ is arbitrary, \eqref{holder} holds with
$c:=2^{1+\alpha}\lambda_0^{-2}$. The constants $\alpha$ and $c$ depend only on
$(d,\Lambda_1,\Lambda_2,\Lambda_3,\psi)$.
\end{proof}

\section{Elliptic Harnack inequality}\label{S:6}

\begin{proof}[Proof of Theorem~\ref{THM1}]
Given the hitting probability estimate in Corollary~\ref{T:4.10}, the proof
follows a standard chaining argument; see, for example,
\cite[Proposition~4.3]{CK03} for the corresponding argument in the parabolic
setting. We include the details, since the elliptic case takes a somewhat
simpler form. We divide the proof into four steps.

Let $\sL\in\sN_\psi(\Lambda_1,\Lambda_2,\Lambda_3)$ satisfy \eqref{e:1.5},
and let $X$ be a Hunt process associated with $\sL$. Let $\wt r_0$ be the
constant in \eqref{e:tilder0}.

\smallskip

(i) (Reduction.)  We shall prove the following assertion. There is a
constant $K>0$ that depends only on
$(d,\Lambda_1,\Lambda_2,\Lambda_3,c_0,\psi)$ such that
\begin{equation}\label{e:EHI*}
\sup_{B(x_0,r)}u\leq2K\inf_{B(x_0,r)}u
\end{equation}
for every $x_0\in\R^d$, every $r\in(0,\wt r_0/2]$ and every bounded Borel function
$u$ on $\R^d$ with $\inf_{\R^d}u>0$ and
\begin{equation}\label{e:rep}
u(x)=\bE^x\bigl[u(X_{\tau_{B(x_0,2r)}})\bigr]
\qquad\text{for every }x\in B(x_0,2r).
\end{equation}
We first show that this assertion implies the theorem with $C:=2K$.
Let $r\in(0,\wt r_0/2]$ and let $u$ be a non-negative Borel function on $\R^d$
that is $\sL$-harmonic in $B(x_0,2r)$. Let $r'\in(0,r)$, $n\geq1$ and
$\eps>0$. Define $u_n(x):=\bE^x[(u\wedge n)(X_{\tau_{B(x_0,2r')}})]$ for
$x\in B(x_0,2r')$ and $u_n(x):=(u\wedge n)(x)$ for $x\notin B(x_0,2r')$.
Since $X$ is conservative and $\tau_{B(x_0,2r')}<\infty$ almost surely, the
function $u_n+\eps$ is bounded, it is bounded below by $\eps$, and it
satisfies \eqref{e:rep} with $r'$ in place of $r$. Hence
$\sup_{B(x_0,r')}(u_n+\eps)\leq2K\inf_{B(x_0,r')}(u_n+\eps)$.
The closure of $B(x_0,2r')$ is contained in $B(x_0,2r)$. By
Definition~\ref{D:harmonic} and the monotone convergence theorem,
$\lim_{n\to\infty}u_n(x)=u(x)$ for every $x\in\R^d$, and the convergence is
monotone. Letting first $n\to\infty$, then $\eps\downarrow0$ and finally
$r'\uparrow r$, we obtain $u(x)\leq2Ku(y)$ for all $x,y\in B(x_0,r)$.

From now on we fix $x_0$, $r\in(0,\wt r_0/2]$ and $u$ as in the assertion.
We claim that
\begin{equation}\label{e:rep2}
u(x)=\bE^x\bigl[u(X_{S\wedge\tau_B})\bigr]
\end{equation}
for every ball $B\subset B(x_0,2r)$, every $x\in B$ and every stopping time
$S$. Write $\tau':=\tau_{B(x_0,2r)}$, and let $R$ be a stopping time with
$R\leq\tau'$. On $\{R<\tau'\}$ we have $\tau'=R+\tau'\circ\theta_R$ and
$X_R\in B(x_0,2r)$. By the strong Markov property and \eqref{e:rep},
$\bE^x[u(X_{\tau'})\,|\,\sF_R]=u(X_R)$ almost surely. Taking expectations
and using \eqref{e:rep} once more, we obtain $u(x)=\bE^x[u(X_R)]$. With
$R=S\wedge\tau_B$ this gives \eqref{e:rep2}. Multiplying $u$ by a positive constant, we may assume that
$\inf_{B(x_0,r)}u=1/2$. Thus there is a point $y_0\in B(x_0,r)$ with
$u(y_0)<1$. We have to show that $u\leq K$ on $B(x_0,r)$.

\smallskip

(ii) (Parameters.) Let $\varphi$ be the function in Corollary~\ref{T:4.10}.
Replacing $\varphi(s)$ by $\varphi(s)\wedge s$, we may assume that
$\varphi(s)\leq s$ for $s\in(0,1]$. Let $c_3\geq1$ be the constant in
Proposition~\ref{L:1.7}.
Set $p_1:=\varphi(2^{-(d+1)})\in(0,1/2]$ and
\begin{equation}\label{e:xeElliptic}
\eta:=\frac{p_1}{4},\qquad\xi:=\frac{\eta}{c_3},\qquad
\gamma_0:=\frac{p_1}{4(1-p_1)},\qquad
\delta_0:=\Phi_1\left(\frac{1} {16}\right)\wedge\frac{1}{2+\gamma_0}.
\end{equation}
Then $0<\xi\leq\eta<1/4$ and $0<\delta_0<(1+\gamma_0/2)^{-1}<1$.
 Let $\nu:=\log(1+\gamma_0/2)/\log(1/\delta_0)\in(0,1)$, so that
$\delta_0^{\,\nu}=(1+\gamma_0/2)^{-1}$. Let $m$ be the smallest
non-negative integer with
\begin{equation}\label{valueofm}
\frac{2}{4^{\nu}-1}\leq4^{m\nu}.
\end{equation}
For $k\geq1$ set
\begin{equation}\label{e:nk1}
\rho_k:=r\,4^{-(k+m)\nu}\qquad\text{and}\qquad
n_k:=\lfloor(k+m)\nu\rfloor,\qquad\text{so that}\quad
4^{-n_k-1}r<\rho_k\leq4^{-n_k}r .
\end{equation}
By \eqref{valueofm},
\begin{equation}\label{e:sumrho}
\sum_{k=1}^{\infty}\rho_k=\frac{r\,4^{-m\nu}}{4^{\nu}-1}
\leq\frac r2 .
\end{equation}
Since $n_k\leq(k+m)\nu$, we have
$\delta_0^{\,n_k}\geq(1+\gamma_0/2)^{-(k+m)}$. Hence
\begin{equation}\label{e:a0}
(1+\gamma_0)^k\,\delta_0^{\,n_k}\geq a_0:=(1+\gamma_0/2)^{-m}
\qquad\text{for every }k\geq1 .
\end{equation}
Finally, let
\begin{equation}\label{boundofKElliptic}
K:=\frac{2(1+\gamma_0)}{a_0\,\xi\,\delta_0^{\,2}\,
\varphi\bigl(\tfrac14\,8^{-d}\bigr)}.
\end{equation}
The constant $K$ depends only on
$(d,\Lambda_1,\Lambda_2,\Lambda_3,c_0,\psi)$.

\smallskip

(iii) (Chaining estimates.) We first prove that, for every $R\in(0,1]$, every $k\geq1$ and all
$y,z\in B(x_0,3R/4)$,
\begin{equation}\label{e:C1}
\bP^y\bigl(T_{B(z,4^{-k}R)}<\tau_{B(x_0,R)}\bigr)\geq\delta_0^{\,k}.
\end{equation}
Recall from \eqref{e:xeElliptic} that $\delta_0\leq\Phi_1(1/16)$.
For $k\in\{1,2\}$ we have
$B(y,4^{-k}R)\cup B(z,4^{-k}R)\subset B(x_0,R)$. By \eqref{e:hit-ell}, the
left-hand side of \eqref{e:C1} is at least
$\Phi_1(4^{-k})\geq\Phi_1(1/16)\geq\delta_0\geq\delta_0^{\,k}$.
Let $k\geq3$ and suppose that \eqref{e:C1} holds for $k-1$. Write
$T':=T_{B(z,4^{-k+1}R)}$. On $\{T'<\infty\}$ the point $v:=X_{T'}$ satisfies
$|v-z|\leq4^{-k+1}R$. Hence
$B(v,4^{-k}R)\cup B(z,4^{-k}R)\subset B(z,4^{-k+2}R)\subset B(x_0,R)$. By
\eqref{e:hit-ell} for the ball $B(z,4^{-k+2}R)$,
\[
\bP^{v}\bigl(T_{B(z,4^{-k}R)}<\tau_{B(z,4^{-k+2}R)}\bigr)
\geq\Phi_1(1/16)\geq\delta_0 .
\]
By the strong Markov property at the time $T'$ and the induction hypothesis,
\[
\bP^y\bigl(T_{B(z,4^{-k}R)}<\tau_{B(x_0,R)}\bigr)
\geq\delta_0\,\bP^y\bigl(T'<\tau_{B(x_0,R)}\bigr)\geq\delta_0^{\,k}.
\]
This proves \eqref{e:C1}.

Next we claim that, for every $R\in(0,\wt r_0]$, every $k\geq1$,
all $y,z\in B(x_0,3R/4)$ and every Borel set $A\subset B(y,4^{-k}R)$ with
$|A|>0$,
\begin{equation}\label{e:C2}
\bP^z\bigl(T_A<\tau_{B(x_0,R)}\bigr)\geq
\varphi\Bigl(\frac{|A|}{|B(y,4^{-k}R)|}\Bigr)\,\delta_0^{\,k+1}.
\end{equation}
Indeed, write $T'':=T_{B(y,4^{-(k+1)}R)}$. On $\{T''<\infty\}$ we have
$X_{T''}\in B(y,4^{-k}R/2)$. Since $B(y,4^{-k}R)\subset B(x_0,R)$, the strong
Markov property, Corollary~\ref{T:4.10} for the ball $B(y,4^{-k}R)$ and
\eqref{e:C1} give
\[
\bP^z\bigl(T_A<\tau_{B(x_0,R)}\bigr)\geq
\bE^z\Bigl[\bP^{X_{T''}}\bigl(T_A<\tau_{B(y,4^{-k}R)}\bigr);\,
T''<\tau_{B(x_0,R)}\Bigr]
\geq\varphi\Bigl(\frac{|A|}{|B(y,4^{-k}R)|}\Bigr)\,\delta_0^{\,k+1}.
\]

\smallskip

(iv)  (A contradiction argument.) We show by contradiction that
$u\leq K$ on $B(x_0,r)$. Suppose otherwise. Then there is a point $z_1\in B(x_0,r)$
with $u(z_1)>K$. We claim that there is a sequence of points
$\{z_k:k\geq1\}$ such that
\begin{equation}\label{e:6.5}
z_{k+1}\in B(z_k,\rho_k)\qquad\text{and}\qquad
u(z_k)\geq K(1+\gamma_0)^{k-1}\qquad\text{for every }k\geq1 .
\end{equation}
 By \eqref{e:sumrho}, every such sequence satisfies
\begin{equation}\label{e:zk}
z_k\in B(x_0,3r/2)\qquad\text{and}\qquad
\overline{B(z_k,\rho_k)}\subset B(x_0,2r)\qquad\text{for every }k\geq1 .
\end{equation}
Since $u$ is bounded, \eqref{e:6.5} is impossible. This contradiction proves
that $u\leq K$ on $B(x_0,r)$, and \eqref{e:EHI*} follows because
$\inf_{B(x_0,r)}u=1/2$.

It remains to construct the sequence. We proceed by induction. Suppose that
$z_1,\ldots,z_k$ have been constructed for some $k\geq1$. We write
$K_k:=K(1+\gamma_0)^{k-1}$, $B_k:=B(z_k,\rho_k/4)$ and
$\tau_k:=\tau_{B(z_k,\rho_k/2)}$.

\smallskip
Let
$A:=\{y\in B_k:u(y)\geq\xi K_k\}$. We claim that
\begin{equation}\label{e:6.6}
|A|<\frac{|B_k|}{2}.
\end{equation}
Suppose that $|A|\geq|B_k|/2$. Let $A'$ be a compact subset of $A$ with
$|A'|>|B_k|/4$. By \eqref{e:nk1},
$\rho_k/4\leq4^{-(n_k+1)}(2r)$ and $\rho_k/4>\frac18\,4^{-(n_k+1)}(2r)$. Hence
$A'\subset B(z_k,4^{-(n_k+1)}(2r))$ and
\[
\frac{|A'|}{|B(z_k,4^{-(n_k+1)}(2r))|}
=\frac{|A'|}{|B_k|}\cdot\frac{|B_k|}{|B(z_k,4^{-(n_k+1)}(2r))|}
\geq\frac14\,8^{-d}.
\]
We apply \eqref{e:C2} with $R=2r\leq\wt r_0$, with $n_k+1$ in place of $k$,
and with the points $z_k,y_0\in B(x_0,3r/2)$; see \eqref{e:zk}. This gives
\[
\bP^{y_0}\bigl(T_{A'}<\tau_{B(x_0,2r)}\bigr)\geq
\delta_0^{\,n_k+2}\,\varphi\bigl(\tfrac14\,8^{-d}\bigr).
\]
On $\{T_{A'}<\infty\}$ we have $X_{T_{A'}}\in A'$, because  $X$ is right-continuous and $A'$ is closed,
and hence $u(X_{T_{A'}})\geq\xi K_k$. By \eqref{e:rep2} with
$B=B(x_0,2r)$, the non-negativity of $u$, \eqref{boundofKElliptic} and
\eqref{e:a0},
\[
1>u(y_0)\geq\bE^{y_0}\bigl[u(X_{T_{A'}});\,T_{A'}<\tau_{B(x_0,2r)}\bigr]
\geq\xi K_k\,\delta_0^{\,n_k+2}\,\varphi\bigl(\tfrac14\,8^{-d}\bigr)
=\frac{2(1+\gamma_0)^k\delta_0^{\,n_k}}{a_0}\geq2 .
\]
This contradiction proves \eqref{e:6.6}. By \eqref{e:6.6} and the inner
regularity of Lebesgue measure, there is a compact set
$E\subset B_k\setminus A$ with
\begin{equation}\label{e:4.5}
|E|>|B_k|/2\qquad\text{and}\qquad
u(y)<\xi K_k\quad\text{for every }y\in E .
\end{equation}

\smallskip
We claim that
\begin{equation}\label{e:4.6}
\bE^{z_k}\bigl[u(X_{\tau_k});\,X_{\tau_k}\notin B(z_k,\rho_k)\bigr]
\leq\eta K_k .
\end{equation}
Suppose that \eqref{e:4.6} fails. The function
$u\,\mathds{1}_{B(z_k,\rho_k)^c}$ is bounded, non-negative and vanishes on
$B(z_k,\rho_k)$. Since $\rho_k/2\leq r_0$, Proposition~\ref{L:1.7} and
\eqref{e:rep2} give, for every $y\in B_k$,
\[
u(y)\geq\bE^{y}\bigl[u(X_{\tau_k});\,X_{\tau_k}\notin B(z_k,\rho_k)\bigr]
\geq\frac{1}{c_3}\,\bE^{z_k}\bigl[u(X_{\tau_k});\,
X_{\tau_k}\notin B(z_k,\rho_k)\bigr]>\frac{\eta}{c_3}\,K_k=\xi K_k .
\]
Hence $A=B_k$, which contradicts \eqref{e:6.6}. This proves \eqref{e:4.6}.

\smallskip
Let $M_k:=\sup_{B(z_k,\rho_k)}u$ and
$p:=\bP^{z_k}(T_E<\tau_k)$. By Corollary~\ref{T:4.10} for the ball
$B(z_k,\rho_k/2)$ and by \eqref{e:4.5},
\begin{equation}\label{e:pE}
p\geq\varphi\Bigl(\frac{|E|}{|B(z_k,\rho_k/2)|}\Bigr)
\geq\varphi\bigl(2^{-(d+1)}\bigr)=p_1 .
\end{equation}
By \eqref{e:rep2} with $B=B(z_k,\rho_k/2)$ and $S=T_E$,
\begin{align}\label{e:6.10}
u(z_k)={}&\bE^{z_k}\bigl[u(X_{T_E});\,T_E<\tau_k\bigr]
+\bE^{z_k}\bigl[u(X_{\tau_k});\,\tau_k<T_E,\
X_{\tau_k}\in B(z_k,\rho_k)\bigr]\nonumber\\
&+\bE^{z_k}\bigl[u(X_{\tau_k});\,\tau_k<T_E,\
X_{\tau_k}\notin B(z_k,\rho_k)\bigr].
\end{align}
On $\{T_E<\tau_k\}$ we have $X_{T_E}\in E$,  because $X$ is right-continuous and $E$ is
closed, and hence
$u(X_{T_E})<\xi K_k$ by \eqref{e:4.5}. By \eqref{e:6.10}, \eqref{e:4.6} and
$u(z_k)\geq K_k$,
\[
K_k\leq u(z_k)\leq\xi K_k\,p+M_k(1-p)+\eta K_k .
\]
Since $\xi p+\eta<1$, this implies $p<1$ and
\[
\frac{M_k}{K_k}\geq\frac{1-\eta-\xi p}{1-p}
=1+\frac{(1-\xi)p-\eta}{1-p}\geq1+\frac{(1-\xi)p_1-\eta}{1-p_1}
\geq1+\frac{p_1}{2(1-p_1)}=1+2\gamma_0 .
\]
Here we used that $p\mapsto((1-\xi)p-\eta)/(1-p)$ is non-decreasing,
\eqref{e:pE}, and $\xi\leq\eta=p_1/4$. Consequently
$M_k>K_k(1+\gamma_0)=K(1+\gamma_0)^k$. Hence there is a point
$z_{k+1}\in B(z_k,\rho_k)$ with $u(z_{k+1})\geq K(1+\gamma_0)^k$. This
completes the construction of the sequence in \eqref{e:6.5}, and the proof.
\end{proof}

\section{Parabolic H\"older regularity and parabolic Harnack inequality}
\label{S:7}

\subsection{Caloric functions}

Let $X=\{X_t,t\geq0;\bP^x,x\in\R^d\}$ be a Hunt process associated with
$\sL\in\sN_\psi(\Lambda_1,\Lambda_2,\Lambda_3)$. The corresponding space-time
process is $Z_t:=(V_t,X_t)$, where $V_t:=V_0-t$. The law of
$Z=\{Z_t,t\geq0\}$ started from $Z_0=(t_0,x)$ is denoted by
$\fP^{(t_0,x)}$, and the corresponding expectation by $\fE^{(t_0,x)}$. Under
$\fP^{(t_0,x)}$, the process $X$ has the law $\bP^x$.
 The process $Z$ is a Hunt process on $\R\times\R^d$. We use its strong
Markov property without further comment, and we denote its shift operators
again by $\theta_t$. For a Borel set $U\subset\R\times\R^d$ we set
\[
\tau_U:=\inf\{s>0:Z_s\notin U\}\qquad\text{and}\qquad
T_U:=\inf\{s>0:Z_s\in U\}.
\]
We take the infimum over $s>0$, and not over $s\geq0$, because we often start
$Z$ from a point on the upper face of an open cylinder. For example, under
$\fP^{(t_0,x)}$ with $x\in B(x_0,r)$,
\begin{equation}
\tau_{Q_r(t_0,x_0)}=\tau_{B(x_0,r)}\wedge r^2 .
\end{equation}

\begin{definition}\label{D:caloric}
A Borel function $u$ on $(0,\infty)\times\R^d$ is said to be
\emph{$\sL$-caloric} in an open set $D\subset(0,\infty)\times\R^d$ if, for
every relatively compact open set $U$ with $\overline U\subset D$ and every
$z\in U$,
\[
\fE^{z}\bigl[|u(Z_{\tau_U})|\bigr]<\infty\qquad\text{and}\qquad
u(z)=\fE^{z}\bigl[u(Z_{\tau_U})\bigr].
\]
\end{definition}

Since $X$ is conservative, constant functions are $\sL$-caloric. If $u$ is a
bounded function that is continuously differentiable in $t$ and twice
continuously differentiable in $x$, with bounded derivatives, and that satisfies
$\partial_tu=\sL u$ in $D$, then $u$ is $\sL$-caloric in $D$ by It\^o's
formula.

\begingroup
\begin{lemma}\label{L:optionalpara}
Let $u$ be a bounded Borel function on $(0,\infty)\times\R^d$ that is
$\sL$-caloric in an open set $D$. Let $a<s$ and let $G\subset\R^d$ be a
bounded open set such that $[a,s]\times\overline G\subset D$. Set
$U:=(a,s)\times G$. Then, for every $y\in G$ and every stopping time $S$,
\begin{equation}\label{e:optionalpara}
u(s,y)=\fE^{(s,y)}\bigl[u(Z_{S\wedge\tau_U})\bigr].
\end{equation}
\end{lemma}

\begin{proof}
Let $u$, $D$, $a$, $s$, $G$, $y$ and $S$ be as in the statement. Since $D$ is
open and $[a,s]\times\overline G$ is compact, there is $\eta>0$ with
$[a,s+\eta]\times\overline G\subset D$. Set $U':=(a,s+\eta)\times G$. Under
$\fP^{(s,y)}$ we have $V_v=s-v<s$ for $v>0$. Hence $Z_v\in U'$ if and only if
$Z_v\in U$ for $v>0$, and $\tau_{U'}=\tau_U$. On $\{S<\tau_U\}$ we have
$Z_S\in U'$. By the strong Markov property and Definition~\ref{D:caloric},
applied to $U'$,
\[
\fE^{(s,y)}\bigl[u(Z_{\tau_{U}})\,\big|\,\sF_S\bigr]
=\fE^{Z_S}\bigl[u(Z_{\tau_{U'}})\bigr]=u(Z_S)
\qquad\text{on }\{S<\tau_U\}.
\]
Hence $u(Z_{S\wedge\tau_U})=\fE^{(s,y)}[u(Z_{\tau_U})\,|\,
\sF_{S\wedge\tau_U}]$ almost surely. Taking expectations and using
Definition~\ref{D:caloric} once more, we obtain \eqref{e:optionalpara}.
\end{proof}

\endgroup

\subsection{Hitting probabilities for the space-time process}

For $x_0\in\R^d$, $r>0$ and $t_0\in\R$ we write
\[
\wt{\sQ}_r(t_0,x_0):=(t_0-r^2,t_0)\times\kQ(x_0,r)
\]
for the open parabolic box with upper center $(t_0,x_0)$.

\begin{proposition}\label{hittingprob1parabolic}
There exist constants $C_6>0$ and $\eps_1\in(0,1)$ that depend only on
$(d,\Lambda_1,\Lambda_2,\Lambda_3)$ such that the following holds. Let $X$ be
a Hunt process associated with $\sL\in\sN(\Lambda_1,\Lambda_2,\Lambda_3)$.
For every $r\in(0,\wt r_0]$, every $t_0\geq r^2$, every $x_0\in\R^d$ and
every Borel set $A\subset\wt{\sQ}_r(t_0,x_0)$ with
$|\wt{\sQ}_r(t_0,x_0)\setminus A|\leq\eps_1r^{d+2}$,
\[
\fP^{(t_0,x)}\bigl(T_A<\tau_{\wt{\sQ}_r(t_0,x_0)}\bigr)\geq C_6
\qquad\text{for every }x\in\overline{\kQ(x_0,r/2)}.
\]
Here $\wt r_0$ is the constant in \eqref{e:tilder0}.
\end{proposition}

\begingroup
\begin{proof}
Let $\sL\in\sN(\Lambda_1,\Lambda_2,\Lambda_3)$, and let $X$, $r$, $t_0$,
$x_0$ and $A$ be as in the statement. We apply the argument of the proof of
Proposition~\ref{hittingprob1} to the space-time process.

\smallskip
(i) (Reduction to the scale $\wt r_0$.) Set $\lambda:=r/\wt r_0$ and
$Y_t:=\lambda^{-1}X_{\lambda^2t}$. The space-time process of $Y$ started from
$(t_0/\lambda^2,x/\lambda)$ is the image of $Z$ under the map
$(s,y)\mapsto(s/\lambda^2,y/\lambda)$, run at the time scale $\lambda^2$.
This map sends $\wt{\sQ}_r(t_0,x_0)$ onto
$\wt{\sQ}_{\wt r_0}(t_0/\lambda^2,x_0/\lambda)$ and multiplies Lebesgue
measure by $\lambda^{-(d+2)}$. By Lemma~\ref{L:2.2}, it suffices to prove the
proposition for $r=\wt r_0$ and for every Hunt process $X$ associated with an
operator in $\sN(\Lambda_1,\Lambda_2+\Lambda_3,\Lambda_3)$. We assume this
from now on. We write $\sU:=\wt{\sQ}_{\wt r_0}(t_0,x_0)$ and
$\tau:=\tau_{\sU}$. Under $\fP^{(t_0,x)}$ with $x\in\kQ(x_0,\wt r_0)$ we have
$\tau=\tau_{\kQ(x_0,\wt r_0)}\wedge\wt r_0^{\,2}$.

\smallskip
(ii) (Occupation time.) Let $x\in\overline{\kQ(x_0,\wt r_0/2)}$. Then
$B(x,\wt r_0/4)\subset\kQ(x_0,\wt r_0)$. By Lemma~\ref{lem:1.4}(ii) and
Remark~\ref{R:tildeconst} with $\gamma=1$,
\begin{equation}\label{e:m1p}
\fE^{(t_0,x)}[\tau]\geq\bE^x\bigl[\tau_{B(x,\wt r_0/4)}\wedge
(\wt r_0/4)^2\bigr]\geq m_1:=\wt c_2(1)\,\frac{\wt r_0^{\,2}}{16}.
\end{equation}
Let $\wt C_4$ be the constant of Theorem~\ref{T:4.5} for the class
$\sN(\Lambda_1,\Lambda_2+\Lambda_3,\Lambda_3)$ and $\vartheta=1$. Define
$g(s,y):=\mathds{1}_{\sU\setminus A}(t_0-s,y)$ for $s\geq0$ and $y\in\R^d$.
Since $\tau\leq\wt r_0^{\,2}\leq1$ and $Z_s\in\sU$ for $0<s<\tau$,
Theorem~\ref{T:4.5} gives
\[
\fE^{(t_0,x)}\Bigl[\int_0^\tau\mathds{1}_{A^c}(Z_s)\,ds\Bigr]
\leq e\,\bE^x\Bigl[\int_0^\infty e^{-s}g(s,X_s)\,ds\Bigr]
\leq e\,\wt C_4\,|\sU\setminus A|^{1/(d+1)} .
\]
We choose $\eps_1\in(0,1)$ so small that
$e\,\wt C_4(\eps_1\wt r_0^{\,d+2})^{1/(d+1)}\leq m_1/2$.

\smallskip
(iii) (Conclusion.) Suppose that $|\sU\setminus A|\leq\eps_1\wt r_0^{\,d+2}$. On
$\{T_A\geq\tau\}$ we have $\int_0^\tau\mathds{1}_{A^c}(Z_s)\,ds=\tau$. Hence,
by \eqref{e:m1p},
\[
m_1\leq\fE^{(t_0,x)}[\tau]\leq\fE^{(t_0,x)}\bigl[\tau;T_A<\tau\bigr]
+\fE^{(t_0,x)}\Bigl[\int_0^\tau\mathds{1}_{A^c}(Z_s)\,ds\Bigr]
\leq\wt r_0^{\,2}\,\fP^{(t_0,x)}(T_A<\tau)+\frac{m_1}{2}.
\]
Therefore $\fP^{(t_0,x)}(T_A<\tau)\geq C_6:=m_1/(2\wt r_0^{\,2})$.
\end{proof}
\endgroup

\begin{figure}[htbp]
\centering
\begin{tikzpicture}[scale=0.58,>=stealth]
 \draw[->] (-0.3,0)--(8.2,0) node[right]{$x$};
\draw[->] (0,-0.3)--(0,11.4) node[above]{$t$};
\draw[dashed,thick] (1.2,0.5) rectangle (7.6,9.6);
\fill[orange!30] (2.3,1.4) rectangle (6.5,7.7);
\fill[green!35!black,opacity=0.35] (2.3,5.9) rectangle (6.5,10.6);
\draw[thick,orange!70!black] (2.3,1.4) rectangle (6.5,7.7);
\draw[thick,green!40!black] (2.3,5.9) rectangle (6.5,10.6);
\fill[red!35] (3.7,4.1) rectangle (5.1,5.0);
\draw[thick,red!70!black] (3.7,4.1) rectangle (5.1,5.0);
\foreach \y/\l in {0.5/{t_0-r^2},1.4/{t_1-4r_1^2},4.1/{t_1-r_1^2},5.0/{t_1},
5.9/{t_1+r_1^2},7.7/{t_1+3r_1^2},9.6/{t_0},10.6/{t_1+r_1^2+5r_1^2/\ell}}
{\draw (-0.1,\y)--(0.1,\y); \node[left,font=\scriptsize] at (-0.1,\y) {$\l$};
\draw[dotted] (0.1,\y)--(1.2,\y);}
\node[font=\scriptsize] at (4.4,2.7) {$\wt{\sQ}^1$};
\node[font=\scriptsize] at (4.4,8.7) {$\wt{\sQ}^2$};
\node[font=\scriptsize] at (5.5,4.55) {$\wt{\sQ}$};
\node[font=\scriptsize] at (6.9,0.9) {$\sU$};
\node[font=\small] at (4.2,-1.0) {(a) time-space view};

\begin{scope}[xshift=11.5cm,yshift=1.6cm]
\draw[dashed,thick] (0,0) rectangle (7,7);
\fill[orange!30] (1.4,1.2) rectangle (5.6,5.4);
\draw[thick,orange!70!black] (1.4,1.2) rectangle (5.6,5.4);
\fill[red!35] (2.8,2.6) rectangle (4.2,4.0);
\draw[thick,red!70!black] (2.8,2.6) rectangle (4.2,4.0);
\fill (3.5,3.3) circle (2pt) node[below,font=\scriptsize]{$x_1$};
\fill (3.5,3.5) circle (0pt);
\draw[<->] (2.8,2.3)--(4.2,2.3) node[midway,below,font=\scriptsize]{$r_1$};
\draw[<->] (1.4,0.9)--(5.6,0.9) node[midway,below,font=\scriptsize]{$3r_1$};
\draw[<->] (0,-0.4)--(7,-0.4) node[midway,below,font=\scriptsize]{$r$};
\node[font=\scriptsize] at (3.5,4.7) {$\kQ(x_1,3r_1)$};
\node[font=\scriptsize] at (1.1,6.4) {$\kQ(x_0,r)$};
\node[font=\small] at (3.5,-1.6) {(b) spatial cross-section};
\end{scope}
\end{tikzpicture}
\caption{The parabolic boxes $\wt{\sQ}$, $\wt{\sQ}^1$ and $\wt{\sQ}^2$ inside
$\sU=\wt{\sQ}_r(t_0,x_0)$ (not to scale). The sets $\wt{\sQ}^1$ and
$\wt{\sQ}^2$ overlap for $t_1+r_1^2\leq t<t_1+3r_1^2$.}
\label{fig:parabolicbox}
\end{figure}
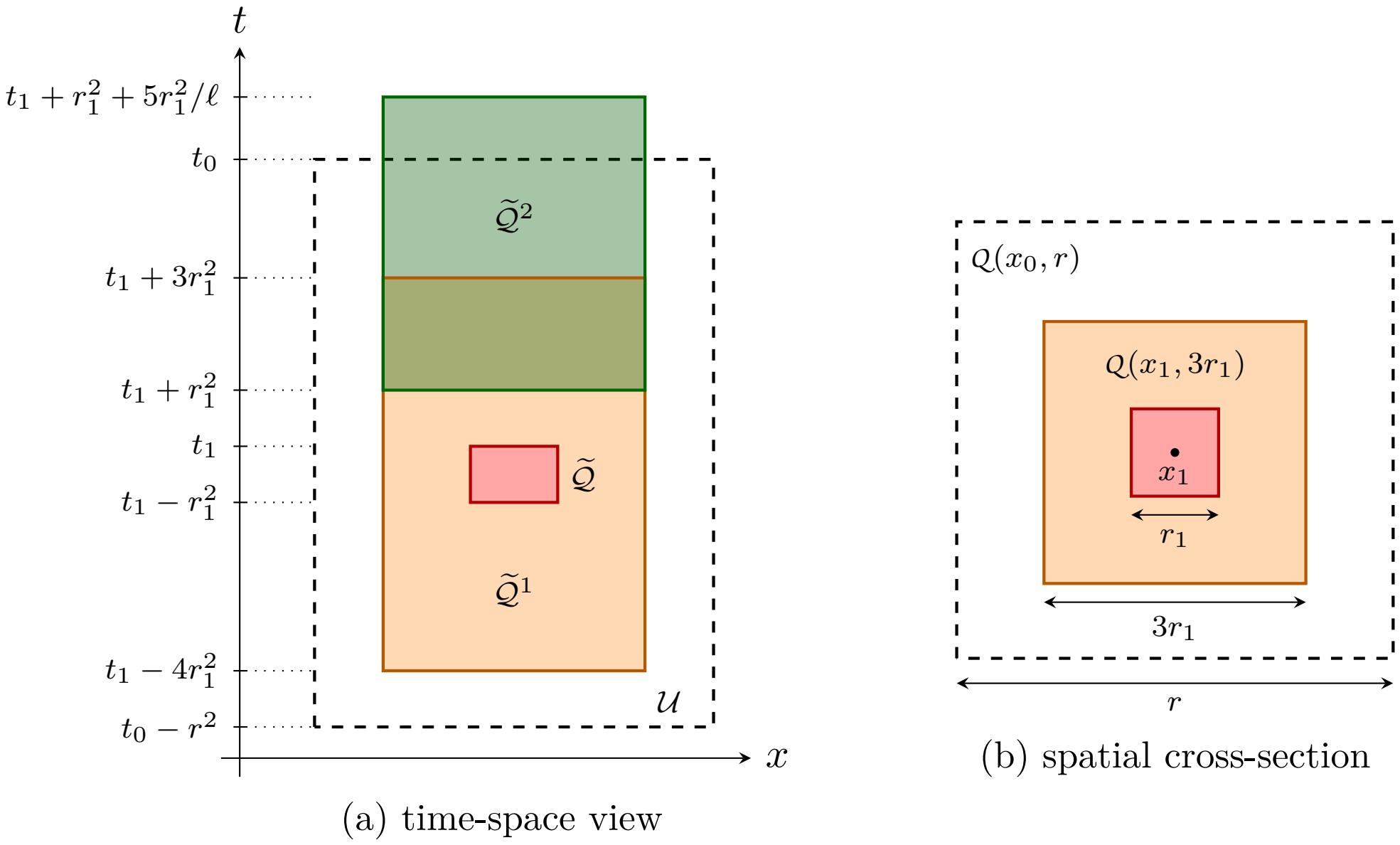

We need a parabolic analogue of Lemma~\ref{hittingprob3}. It is a version of
the ``crawling of ink spots'' lemma of \cite{cracking}, modified to suit our
setting. Let $r\in(0,1]$, $t_0\geq r^2$, $x_0\in\R^d$ and $\ell\in(0,1]$,
and write $\sU:=\wt{\sQ}_r(t_0,x_0)$. For an open parabolic box
\begin{equation}\label{wtQ}
\wt{\sQ}=\wt{\sQ}_{r_1}(t_1,x_1)=(t_1-r_1^2,t_1)\times\kQ(x_1,r_1)
\subset\sU ,
\end{equation}
we define
\begin{equation}\label{definitionQ1}
\wt{\sQ}^1:=\bigl((t_1-4r_1^2,\,t_1+3r_1^2)\times\kQ(x_1,3r_1)\bigr)\cap\sU
\end{equation}
and
\begin{equation}\label{definitionQ2}
\wt{\sQ}^2:=\Bigl\{(s,x):t_1+r_1^2\leq s\leq t_1+r_1^2+\frac{5r_1^2}{\ell},
\ x\in\kQ(x_1,3r_1)\cap\kQ(x_0,r)\Bigr\}.
\end{equation}
The set $\wt{\sQ}^1$ is obtained by enlarging $\wt{\sQ}$ by the factor $3$ in
each spatial direction, extending it in time to the interval
$(t_1-4r_1^2,t_1+3r_1^2)$, and intersecting the result with $\sU$.
The set $\wt{\sQ}^2$ has the same spatial cross-section as $\wt{\sQ}^1$. It
lies above $\wt{\sQ}$ in time and may extend beyond the upper face of $\sU$;
see Figure~\ref{fig:parabolicbox}.

\begin{lemma}\label{L:7.9}
Let $q\in(0,1)$, $\ell\in(0,1]$, $r\in(0,1]$, $t_0\geq r^2$ and
$x_0\in\R^d$, and write $\sU:=\wt{\sQ}_r(t_0,x_0)$. Let $A\subset\sU$ be a
Lebesgue measurable set with $|A|\leq q\,|\sU|$. Then there exists a countable
family $\sB$ of pairwise disjoint open boxes of the form \eqref{wtQ} such
that, with
\[
\sB^1:=\bigcup_{\wt{\sQ}\in\sB}\wt{\sQ}^1\qquad\text{and}\qquad
\sB^2:=\bigcup_{\wt{\sQ}\in\sB}\wt{\sQ}^2,
\]
the following holds:
\begin{enumerate}
\item[\rm (i)] $|A\cap\wt{\sQ}|\geq q\,|\wt{\sQ}|$ for every $\wt{\sQ}\in\sB$;
\item[\rm (ii)] $|A\setminus\sB^1|=0$;
\item[\rm (iii)] $|A|\leq q\,|\sB^1|\leq q(1+\ell)\,|\sB^2|$.
\end{enumerate}
\end{lemma}

\begin{proof}
Let $q$, $\ell$, $r$, $t_0$, $x_0$ and $A$ be as in the statement.

\smallskip
(Construction of $\sB$.) We use the parabolic dyadic decomposition of $\sU$.
The box $\sU$ is the only box of generation $0$. Each box of generation $n$
is divided into $2^{d+2}$ congruent open boxes of generation $n+1$, by
halving each spatial side and dividing the time interval into four equal
parts. A box of generation $n$ is of the form \eqref{wtQ} with
$r_1=2^{-n}r$. A dyadic box $\wt{\sQ}$ is \emph{selected} if
$|A\cap\wt{\sQ}|\geq q\,|\wt{\sQ}|$ and none of its dyadic ancestors is
selected. Let $\sB$ be the family of all selected boxes. It is countable, its
members are pairwise disjoint, and (i) holds.

\smallskip
(Proof of (ii).) By the Lebesgue differentiation theorem for the dyadic
filtration, for almost every $z\in A$ the dyadic boxes $\wt{\sQ}_n(z)$ of
generation $n$ that contain $z$ satisfy
$\lim_{n\to\infty}|A\cap\wt{\sQ}_n(z)|/|\wt{\sQ}_n(z)|=1$. Since $q<1$, for
such $z$ there is some $n$ with
$|A\cap\wt{\sQ}_n(z)|\geq q\,|\wt{\sQ}_n(z)|$. Then $\wt{\sQ}_n(z)$ or one of
its ancestors is selected, so that $z$ belongs to a box in $\sB$. Since
$\wt{\sQ}\subset\wt{\sQ}^1$ for every $\wt{\sQ}\in\sB$, this proves (ii).

\smallskip
(Proof of $|A|\leq q\,|\sB^1|$.) The set $\sB^1$ is open. For $n\geq0$ let
$\mathscr P_n$ be the family of dyadic boxes of generation $n$ that are
contained in $\sB^1$ and, if $n\geq1$, whose dyadic parent is not contained
in $\sB^1$. The boxes in $\bigcup_{n\geq0}\mathscr P_n$ are pairwise
disjoint and cover $\sB^1$ up to a Lebesgue null set. We claim that
\begin{equation}\label{7.19}
|A\cap\wt{\sQ}|\leq q\,|\wt{\sQ}|\qquad\text{for every }
\wt{\sQ}\in\bigcup_{n\geq0}\mathscr P_n .
\end{equation}
For $\wt{\sQ}=\sU$ this is the assumption on $A$. Let $n\geq1$ and
$\wt{\sQ}=\wt{\sQ}_{r_1}(t_1,x_1)\in\mathscr P_n$, and denote its parent by
$\wt{\sQ}'$. The time interval of $\wt{\sQ}'$ has length $4r_1^2$ and
contains $(t_1-r_1^2,t_1)$. Hence it is contained in
$(t_1-4r_1^2,t_1+3r_1^2)$. The spatial cube of $\wt{\sQ}'$ has side length
$2r_1$ and contains $\kQ(x_1,r_1)$. Hence it is contained in
$\kQ(x_1,3r_1)$. Thus $\wt{\sQ}'\subset\wt{\sQ}^1$ by
\eqref{definitionQ1}. Suppose that \eqref{7.19} fails for $\wt{\sQ}$. Then
$\wt{\sQ}$ or one of its ancestors is selected. If $\wt{\sQ}$ is selected,
then $\wt{\sQ}'\subset\wt{\sQ}^1\subset\sB^1$. If an ancestor of $\wt{\sQ}$ is
selected, then $\wt{\sQ}'$ is contained in this ancestor, and hence in
$\sB^1$. Both cases contradict the definition of $\mathscr P_n$. This proves
\eqref{7.19}. By (ii) and \eqref{7.19},
\[
|A|=|A\cap\sB^1|=\sum_{n\geq0}\sum_{\wt{\sQ}\in\mathscr P_n}|A\cap\wt{\sQ}|
\leq q\sum_{n\geq0}\sum_{\wt{\sQ}\in\mathscr P_n}|\wt{\sQ}|=q\,|\sB^1| .
\]

\smallskip
(Proof of $|\sB^1|\leq(1+\ell)|\sB^2|$.)  We use the following
elementary fact, which is in the spirit of \cite[Lemma~2.2]{cracking}. Let
$\{[a_j,b_j]\}_{j}$ be a countable family of bounded closed intervals. Then
\begin{equation}\label{e:intervals}
\Bigl|\bigcup_j\bigl[a_j-\ell(b_j-a_j),\,b_j\bigr]\Bigr|
\leq(1+\ell)\,\Bigl|\bigcup_j[a_j,b_j]\Bigr| .
\end{equation}
Indeed, the connected components of $\bigcup_j[a_j,b_j]$ are countably many
pairwise disjoint intervals. If $[a_j,b_j]$ is contained in a component with
endpoints $a\leq b$, then $a_j-\ell(b_j-a_j)\geq a-\ell(b-a)$. Hence the
union on the left-hand side of \eqref{e:intervals} is covered by the
intervals $[a-\ell(b-a),b]$, whose total length is at most $(1+\ell)$
times the total length of the components.

Fix $x\in\kQ(x_0,r)$. For a box $\wt{\sQ}\in\sB$ as in \eqref{wtQ} with
$x\in\kQ(x_1,3r_1)$, the section of $\wt{\sQ}^2$ at $x$ is the interval
$[a,b]$ with $a=t_1+r_1^2$ and $b=a+5r_1^2/\ell$. Since
$a-\ell(b-a)=t_1-4r_1^2$ and $t_1+3r_1^2\leq b$, the section of
$\wt{\sQ}^1$ at $x$ is contained in $[a-\ell(b-a),b]$. If
$x\notin\kQ(x_1,3r_1)$, both sections are empty. By \eqref{e:intervals},
the sections of $\sB^1$ and $\sB^2$ at $x$ satisfy
$|(\sB^1)_x|\leq(1+\ell)\,|(\sB^2)_x|$. Integrating over
$x\in\kQ(x_0,r)$ and using the Tonelli theorem, we obtain
$|\sB^1|\leq(1+\ell)\,|\sB^2|$.
\end{proof}

\begin{theorem}\label{hittingprob4para}
There exists a non-decreasing function $\phi_{\mathrm p}:(0,1]\to(0,1]$ that
depends only on $(d,\Lambda_1,\Lambda_2,\Lambda_3,\psi)$ such that the
following holds. Let $X$ be a Hunt process associated with
$\sL\in\sN_\psi(\Lambda_1,\Lambda_2,\Lambda_3)$. For every $r\in(0,\wt r_0]$,
every $t_0\geq r^2$, every $x_0\in\R^d$ and every Borel set
$A\subset\wt{\sQ}_r(t_0,x_0)$ with $|A|>0$,
\begin{equation}
\fP^{(t_0,y)}\bigl(T_A<\tau_{\wt{\sQ}_r(t_0,x_0)}\bigr)\geq
\phi_{\mathrm p}\bigl(|A|/r^{d+2}\bigr)
\qquad\text{for every }y\in\overline{\kQ(x_0,r/2)}.
\end{equation}
Here $\wt r_0$ is the constant in \eqref{e:tilder0}.
\end{theorem}

\begin{proof}
We follow the argument of Theorem~\ref{T:4.9} and the idea of the proof of
\cite[Theorem~1]{nykrylov}. For $\eps\in(0,1]$ define
\[
\phi_{\mathrm p}(\eps):=\inf\fP^{(t_0,y)}\bigl(T_A<
\tau_{\wt{\sQ}_r(t_0,x_0)}\bigr),
\]
where the infimum is taken over all Hunt processes $X$ associated with an
operator $\sL\in\sN_\psi(\Lambda_1,\Lambda_2,\Lambda_3)$, all
$r\in(0,\wt r_0]$, all $t_0\geq r^2$, all $x_0\in\R^d$, all
$y\in\overline{\kQ(x_0,r/2)}$ and all Borel sets
$A\subset\wt{\sQ}_r(t_0,x_0)$ with $|A|\geq\eps\,r^{d+2}$. The function
$\phi_{\mathrm p}$ is non-decreasing. By
Proposition~\ref{hittingprob1parabolic},
$\phi_{\mathrm p}(\eps)\geq C_6>0$ for $\eps\geq1-\eps_1$. Set
\[
q_0:=\inf\{\eps\in(0,1]:\phi_{\mathrm p}(\eps)>0\}<1 .
\]
We have to show that $q_0=0$. We argue by contradiction and suppose that
$q_0>0$.

\smallskip
(Choice of parameters.) Since $0<q_0<1$, we have
$q_0<\frac14\bigl(q_0+\sqrt{q_0^2+8q_0}\bigr)<1$. We fix $q$ strictly between
$q_0$ and $\frac14(q_0+\sqrt{q_0^2+8q_0})$. Then $q(2q-q_0)<q_0$. We fix
$\ell\in(0,1]$ with $\ell<q_0/(q(2q-q_0))-1$, and set
\[
\beta:=q(2q-q_0)(1+\ell)<q_0 .
\]
Thus $\phi_{\mathrm p}(\beta)=0$, while $\phi_{\mathrm p}(q)>0$ and
$\phi_{\mathrm p}((q+q_0)/2)>0$.  Let
\begin{equation}
\beta_1:=1-\Bigl(1-\frac{q-q_0}{4}\Bigr)^{1/d},\qquad
\kappa:=\Bigl(\frac{1-q}{1-(q+q_0)/2}\Bigr)^{1/(d+2)},\qquad
c_\ell:=\Bigl(\frac{\ell(q-q_0)}{2(5+\ell)}\Bigr)^{1/2}.
\end{equation}
These three numbers belong to $(0,1)$. With the functions
$\Phi_{\delta,\Theta}$ of \eqref{e:PhidT}, let
\begin{equation}
\rho:=\Phi_{\beta_1^2/81,\,1}\Bigl(\frac{\beta_1}{36}\Bigr)\wedge
\Phi_{1/16,\,1+5/\ell}\Bigl(\frac1{16}\Bigr)\wedge
\Phi_{(1-\kappa^2)c_\ell^2,\,1}\Bigl(\frac{\kappa c_\ell}{4}\Bigr)
\in(0,1].
\end{equation}
By the definition of $\phi_{\mathrm p}$, there exist a Hunt process $X$
associated with an operator in $\sN_\psi(\Lambda_1,\Lambda_2,\Lambda_3)$,
$r_*\in(0,\wt r_0]$, $t_*\geq r_*^2$, $x_*\in\R^d$,
$y_*\in\overline{\kQ(x_*,r_*/2)}$ and a Borel set
$A\subset\sU:=\wt{\sQ}_{r_*}(t_*,x_*)$ with $|A|\geq\beta\,|\sU|$ such that
\begin{equation}\label{eq:small-hit}
\fP^{(t_*,y_*)}\bigl(T_A<\tau_{\sU}\bigr)<
\rho\,\phi_{\mathrm p}(q)\,\phi_{\mathrm p}\Bigl(\frac{q+q_0}{2}\Bigr).
\end{equation}
We have $|A|<q\,|\sU|$, since otherwise the definition of $\phi_{\mathrm p}$
would give $\fP^{(t_*,y_*)}(T_A<\tau_{\sU})\geq\phi_{\mathrm p}(q)$, which
contradicts \eqref{eq:small-hit}.  By Lemma~\ref{L:7.9}, there is a
countable family $\sB$ of pairwise disjoint open boxes
$\wt{\sQ}\subset\sU$ of the form \eqref{wtQ} such that
$|A\cap\wt{\sQ}|\geq q\,|\wt{\sQ}|$ for every $\wt{\sQ}\in\sB$ and
\begin{equation}\label{e:AB2}
|A|\leq q(1+\ell)\,|\sB^2| .
\end{equation}
We shall prove that
\begin{equation}\label{eq:key-lower}
\fP^{(t_*,y_*)}\bigl(T_A<\tau_{\sU}\bigr)\geq
\rho\,\phi_{\mathrm p}(q)\,\phi_{\mathrm p}\Bigl(\frac{q+q_0}{2}\Bigr).
\end{equation}
This contradicts \eqref{eq:small-hit} and proves that $q_0=0$. We distinguish
two cases.

\smallskip
(Case (i): $|\sB^2\setminus\sU|<(q-q_0)\,|\sU|$.) By \eqref{e:AB2} and
$|A|\geq\beta\,|\sU|$,
\[
|\sB^2\cap\sU|=|\sB^2|-|\sB^2\setminus\sU|
>\Bigl(\frac{\beta}{q(1+\ell)}-(q-q_0)\Bigr)|\sU|=q\,|\sU| .
\]
Enumerate $\sB=\{\wt{\sQ}_k:k\geq1\}$. Since $q>\frac14(3q+q_0)$, there is
$N\geq1$ with
$\bigl|\bigcup_{k=1}^N\wt{\sQ}_k^2\cap\sU\bigr|\geq\frac14(3q+q_0)\,|\sU|$.
Set
\[
\Gamma:=\bigcup_{k=1}^N\wt{\sQ}_k^2\cap
\Bigl((t_*-r_*^2,t_*)\times\kQ\bigl(x_*,(1-\beta_1)r_*\bigr)\Bigr).
\]
By the definition of $\beta_1$,
$|\Gamma|\geq\bigl(\frac14(3q+q_0)-\frac14(q-q_0)\bigr)|\sU|
=\frac12(q+q_0)\,|\sU|$. By the definition of $\phi_{\mathrm p}$,
\begin{equation}\label{eq:hit-Gamma}
\fP^{(t_*,y_*)}\bigl(T_\Gamma<\tau_{\sU}\bigr)\geq
\phi_{\mathrm p}\Bigl(\frac{q+q_0}{2}\Bigr).
\end{equation}
We claim that
\begin{equation}\label{eq:A-from-Gamma}
\fP^{(t,z)}\bigl(T_A<\tau_{\sU}\bigr)\geq\rho\,\phi_{\mathrm p}(q)
\qquad\text{for every }(t,z)\in\overline\Gamma .
\end{equation}
\begingroup
Let $(t,z)\in\overline\Gamma$. Then $t\leq t_*$ and
$z\in\overline{\kQ(x_*,(1-\beta_1)r_*)}$. Since the sets $\wt{\sQ}_k^2$ are
closed, there is $k\leq N$ with $(t,z)\in\wt{\sQ}_k^2$. Write
$\wt{\sQ}_k=\wt{\sQ}_{r_1}(t_1,x_1)$ and $s:=t-t_1$. By
\eqref{definitionQ2},
\begin{equation}\label{e:st}
r_1^2\leq s\leq\Bigl(1+\frac5\ell\Bigr)r_1^2
\qquad\text{and}\qquad|z-x_1|_\infty\leq\frac{3r_1}{2}.
\end{equation}
Moreover $s<r_*^2$, because $t\leq t_*$ and $t_1>t_*-r_*^2$, and
$\kQ(z,\beta_1r_*)\subset\kQ(x_*,r_*)$. We show that
\begin{equation}\label{eq:theta-large}
\bP^z\bigl(\tau_{\kQ(x_*,r_*)}>s\ \text{ and }\ X_s\in B(x_1,r_1/4)\bigr)
\geq\rho .
\end{equation}
Suppose first that $r_1\geq\beta_1r_*/9$. Let $h:=\beta_1r_*/36\leq r_1/4$.
Then $B(z,h)\cup B(x_1,h)\subset\kQ(x_*,r_*)$ and
$s\in[(\beta_1^2/81)r_*^2,r_*^2]$. By \eqref{e:hit-time} with
$D=\kQ(x_*,r_*)$, $\delta=\beta_1^2/81$ and $\Theta=1$, the left-hand side of
\eqref{eq:theta-large} is at least
$\Phi_{\beta_1^2/81,1}(\beta_1/36)\geq\rho$.
Suppose next that $r_1<\beta_1r_*/9$. Let $h:=r_1/4$ and $D:=\kQ(z,4r_1)$.
Then $D\subset\kQ(z,\beta_1r_*)\subset\kQ(x_*,r_*)$, and
$B(z,h)\cup B(x_1,h)\subset D$ by \eqref{e:st}. By \eqref{e:st},
$s\in[\frac1{16}(4r_1)^2,(1+\frac5\ell)(4r_1)^2]$. By \eqref{e:hit-time}
for the cube $D$, with $\delta=1/16$ and $\Theta=1+5/\ell$,
\[
\bP^z\bigl(\tau_{\kQ(x_*,r_*)}>s\ \text{ and }\ X_s\in B(x_1,r_1/4)\bigr)
\geq\Phi_{1/16,\,1+5/\ell}(1/16)\geq\rho .
\]
This proves \eqref{eq:theta-large}. On the event in \eqref{eq:theta-large},
under $\fP^{(t,z)}$, the process $Z$ stays in $\sU$ during the time interval
$(0,s]$, and $Z_s=(t_1,X_s)$ with $X_s\in\overline{\kQ(x_1,r_1/2)}$. Since
$|A\cap\wt{\sQ}_k|\geq q\,|\wt{\sQ}_k|$, $r_1\leq\wt r_0$ and
$\wt{\sQ}_k\subset\sU$, the definition of $\phi_{\mathrm p}$ gives
$\fP^{(t_1,w)}(T_A<\tau_{\sU})\geq
\fP^{(t_1,w)}(T_{A\cap\wt{\sQ}_k}<\tau_{\wt{\sQ}_k})\geq\phi_{\mathrm p}(q)$
for every $w\in\overline{\kQ(x_1,r_1/2)}$. By the Markov property at time
$s$ and \eqref{eq:theta-large}, we obtain \eqref{eq:A-from-Gamma}.
\endgroup

 Since $Z$ is right-continuous, $Z_{T_\Gamma}\in\overline\Gamma$ on
$\{T_\Gamma<\infty\}$. On $\{T_\Gamma<\tau_{\sU}\}$ we have
$\tau_{\sU}=T_\Gamma+\tau_{\sU}\circ\theta_{T_\Gamma}$, because $Z_s\in\sU$
for $0<s\leq T_\Gamma$ when $T_\Gamma>0$. The point $Z_{T_\Gamma}$ may lie on
the upper face of $\sU$; this is why \eqref{eq:A-from-Gamma} is stated for
all of $\overline\Gamma$. By the strong Markov property,
\eqref{eq:A-from-Gamma} and \eqref{eq:hit-Gamma},
\[
\fP^{(t_*,y_*)}\bigl(T_A<\tau_{\sU}\bigr)\geq
\fE^{(t_*,y_*)}\Bigl[\fP^{Z_{T_\Gamma}}\bigl(T_A<\tau_{\sU}\bigr);\,
T_\Gamma<\tau_{\sU}\Bigr]\geq
\rho\,\phi_{\mathrm p}(q)\,\phi_{\mathrm p}\Bigl(\frac{q+q_0}{2}\Bigr).
\]
Thus \eqref{eq:key-lower} holds in Case (i).

\smallskip
(Case (ii): $|\sB^2\setminus\sU|\geq(q-q_0)\,|\sU|$.)
\begingroup
By \eqref{definitionQ2}, every point of $\sB^2\setminus\sU$ has its time
coordinate in $[t_*,\infty)$ and its space coordinate in $\kQ(x_*,r_*)$.
Suppose that $(1+5/\ell)r_1^2\leq\frac12(q-q_0)r_*^2$ for every box
$\wt{\sQ}_{r_1}(t_1,x_1)\in\sB$. Since $t_1\leq t_*$, this would give
$\sB^2\setminus\sU\subset[t_*,t_*+\frac12(q-q_0)r_*^2]\times\kQ(x_*,r_*)$,
and hence $|\sB^2\setminus\sU|\leq\frac12(q-q_0)\,|\sU|$. This is impossible.
Hence there is a box $\wt{\sQ}=\wt{\sQ}_{r_2}(t_2,x_2)\in\sB$ with
\begin{equation}\label{e:r2}
r_2>c_\ell\,r_* .
\end{equation}
Set $t_2':=t_2-(1-\kappa^2)r_2^2$ and
\[
\wt D:=\wt{\sQ}_{\kappa r_2}(t_2',x_2)
=\bigl(t_2-r_2^2,\,t_2-(1-\kappa^2)r_2^2\bigr)\times\kQ(x_2,\kappa r_2)
\subset\wt{\sQ}.
\]
Then $|\wt D|=\kappa^{d+2}\,|\wt{\sQ}|$. By the definition of $\kappa$,
\begin{equation}\label{setproportion}
|A\cap\wt D|\geq|A\cap\wt{\sQ}|-|\wt{\sQ}\setminus\wt D|
\geq\bigl(q-(1-\kappa^{d+2})\bigr)|\wt{\sQ}|=\frac{q+q_0}{2}\,|\wt D| .
\end{equation}
Let $s:=t_*-t_2'$ and $h:=\kappa c_\ell r_*/4$. By \eqref{e:r2},
$(1-\kappa^2)c_\ell^2r_*^2\leq s\leq r_*^2$ and $h\leq\kappa r_2/4$. Hence
$B(x_2,h)\subset\kQ(x_2,\kappa r_2/2)\subset\kQ(x_*,r_*)$. Since
$y_*\in\overline{\kQ(x_*,r_*/2)}$ and $h\leq r_*/4$, we also have
$B(y_*,h)\subset\kQ(x_*,r_*)$. By \eqref{e:hit-time} with $D=\kQ(x_*,r_*)$,
$\delta=(1-\kappa^2)c_\ell^2$ and $\Theta=1$,
\begin{equation}\label{eq:theta2-hit}
\bP^{y_*}\bigl(\tau_{\kQ(x_*,r_*)}>s\ \text{ and }\ X_s\in B(x_2,h)\bigr)
\geq\Phi_{(1-\kappa^2)c_\ell^2,\,1}\Bigl(\frac{\kappa c_\ell}{4}\Bigr)
\geq\rho .
\end{equation}
On this event, under $\fP^{(t_*,y_*)}$, the process $Z$ stays in $\sU$
during $(0,s]$, and $Z_s=(t_2',X_s)$ with
$X_s\in\overline{\kQ(x_2,\kappa r_2/2)}$. By \eqref{setproportion} and the
definition of $\phi_{\mathrm p}$, applied to the box $\wt D\subset\sU$,
$\fP^{(t_2',w)}(T_A<\tau_{\sU})\geq\phi_{\mathrm p}((q+q_0)/2)$ for every
$w\in\overline{\kQ(x_2,\kappa r_2/2)}$. By the Markov property at time $s$
and \eqref{eq:theta2-hit},
\[
\fP^{(t_*,y_*)}\bigl(T_A<\tau_{\sU}\bigr)\geq
\rho\,\phi_{\mathrm p}\Bigl(\frac{q+q_0}{2}\Bigr)\geq
\rho\,\phi_{\mathrm p}(q)\,\phi_{\mathrm p}\Bigl(\frac{q+q_0}{2}\Bigr).
\]
\endgroup
Thus \eqref{eq:key-lower} also holds in Case (ii). This completes the proof.
\end{proof}

\begin{corollary}\label{T:7.7}
There exists a non-decreasing function $\varphi_{\mathrm p}:(0,1]\to(0,1]$
that depends only on $(d,\Lambda_1,\Lambda_2,\Lambda_3,\psi)$ such that the
following holds. Let $X$ be a Hunt process associated with
$\sL\in\sN_\psi(\Lambda_1,\Lambda_2,\Lambda_3)$. For every
$r\in(0,\wt r_0]$, every $t_0\geq r^2$, every $x_0\in\R^d$ and every
Borel set $A\subset Q_r(t_0,x_0)$ with $|A|>0$,
\begin{equation}\label{e:hitcyl}
\fP^{(t_0,x)}\bigl(T_A<\tau_{Q_r(t_0,x_0)}\bigr)\geq
\varphi_{\mathrm p}\bigl(|A|/|Q_r(t_0,x_0)|\bigr)
\qquad\text{for every }x\in B(x_0,r/2).
\end{equation}
\end{corollary}

\begingroup
\begin{proof}
We follow the proof of Corollary~\ref{T:4.10}. Let
$\sL\in\sN_\psi(\Lambda_1,\Lambda_2,\Lambda_3)$, and let $X$, $r$, $t_0$,
$x_0$ and $A$ be as in the statement. Without loss of generality $x_0=0$.
Write $Q:=Q_r(t_0,0)$, so that $|Q|=\omega_dr^{d+2}$, and set
\[
\eta:=\frac{|A|}{|Q|}\in(0,1],\qquad\eps:=\frac{\eta}{8d},\qquad
k=k(\eta):=\bigl\lceil\sqrt d/\eps\bigr\rceil .
\]

\smallskip
(i) (A box that contains a large part of $A$.) Let
$Q':=(t_0-r^2,\,t_0-\eta r^2/4)\times B(0,(1-2\eps)r)$. Since
$1-(1-2\eps)^d\leq2d\eps=\eta/4$, we have $|Q\setminus Q'|\leq\eta\,|Q|/2$,
and hence $|A\cap Q'|\geq|A|/2$. Consider the closed boxes
\[
H=\bigl[t_0-(l+1)r^2/k^2,\,t_0-lr^2/k^2\bigr]\times R,\qquad
l\in\{0,1,\ldots,k^2-1\},
\]
where $R$ is a closed cube of side length $r/k$ with vertices in
$(r/k)\mathbb Z^d$. Let $\mathcal C$ be the family of those boxes that
intersect $Q'$. As in the proof of Corollary~\ref{T:4.10}, the cube $R$ of a
box in $\mathcal C$ is contained in $B(0,(1-\eps)r)$, and $\mathcal C$ has at
most $k^2(2k)^d$ elements. Hence there is a box $H\in\mathcal C$ with
$|H\cap A|\geq|A|/(2k^2(2k)^d)$. Let $y_0$ be the center of its cube and
$t_l:=t_0-lr^2/k^2$ its upper time, so that the interior of $H$ is
$\wt{\sQ}_{r/k}(t_l,y_0)$. Set $A':=A\cap\wt{\sQ}_{r/k}(t_l,y_0)$. Since
$|H|=(r/k)^{d+2}$,
\[
\frac{|A'|}{(r/k)^{d+2}}\geq\frac{\eta\,\omega_d}{2^{d+1}}=c_d\,\eta,
\]
with $c_d$ as in the proof of Corollary~\ref{T:4.10}. Since $H$ intersects
$Q'$, we have $t_l-r^2/k^2<t_0-\eta r^2/4$. Since $k^{-2}\leq\eta/8$, the
number $s:=t_0-t_l$ satisfies
\begin{equation}\label{e:stl}
\frac{\eta}{8}\,r^2\leq s\leq r^2 .
\end{equation}

\smallskip
(ii) (The probability of hitting $A'$.) Let $\phi_{\mathrm p}$ be the function of
Theorem~\ref{hittingprob4para}. Since $r/k\leq\wt r_0$ and
$t_l\geq(r/k)^2$,
\begin{equation}\label{hit1}
\fP^{(t_l,w)}\bigl(T_{A'}<\tau_{\wt{\sQ}_{r/k}(t_l,y_0)}\bigr)\geq
\phi_{\mathrm p}(c_d\,\eta)
\qquad\text{for every }w\in\overline{\kQ(y_0,r/(2k))}.
\end{equation}
Let $x\in B(0,r/2)$ and $h:=r/(4k)$. Then
$B(x,h)\cup B(y_0,h)\subset B(0,r)$. By \eqref{e:stl} and
\eqref{e:hit-time} with $D=B(0,r)$, $\delta=\eta/8$ and $\Theta=1$,
\begin{equation}\label{hit2}
\bP^x\bigl(\tau_{B(0,r)}>s\ \text{ and }\ X_s\in B(y_0,h)\bigr)\geq
\Phi_{\eta/8,\,1}\Bigl(\frac{1}{4k}\Bigr).
\end{equation}
On this event, under $\fP^{(t_0,x)}$, the process $Z$ stays in $Q$ during
$(0,s]$, and $Z_s=(t_l,X_s)$ with $X_s\in\overline{\kQ(y_0,r/(2k))}$.
Since $\wt{\sQ}_{r/k}(t_l,y_0)\subset Q$, the Markov property at time $s$,
\eqref{hit1} and \eqref{hit2} give
\[
\fP^{(t_0,x)}\bigl(T_A<\tau_Q\bigr)\geq
\phi_{\mathrm p}(c_d\,\eta)\,\Phi_{\eta/8,\,1}\Bigl(\frac{1}{4k(\eta)}\Bigr).
\]
Thus \eqref{e:hitcyl} holds with
\[
\varphi_{\mathrm p}(\eta):=\phi_{\mathrm p}(c_d\,\eta)\,
\Phi_{\eta/8,\,1}\bigl(1/(4k(\eta))\bigr).
\]
The function $\varphi_{\mathrm p}$ is positive. It is non-decreasing,
because $\phi_{\mathrm p}$ is non-decreasing, $\Phi_{\delta,1}(\eps)$ is
non-decreasing in $\delta$ and in $\eps$, and $k(\eta)$ is non-increasing.
\end{proof}
\endgroup

\subsection{Proof of the parabolic H\"older estimate}

\begin{proof}[Proof of Theorem~\ref{holderpara}]
Let $\sL\in\sN_\psi(\Lambda_1,\Lambda_2,\Lambda_3)$, $x_0\in\R^d$,
$r\in(0,\wt r_0]$ and $t_0\geq r^2$. Let $u$ be a bounded Borel function on
$(0,\infty)\times\R^d$ that is $\sL$-caloric in $D:=Q_r(t_0,x_0)$. As in the
proof of Theorem~\ref{T:Holder1}, we may assume that $\|u\|_\infty=1/2$. We divide
the proof into three steps.

\smallskip
(i) (Parameters.) Let $\varphi_{\mathrm p}$ be the function in
Corollary~\ref{T:7.7}. Set
\begin{equation}
p_0:=\varphi_{\mathrm p}\Bigl(\frac{1}{3\cdot2^{d+1}}\Bigr),\qquad
\lambda_0:=1-\frac{p_0}{4},\qquad
\rho:=\frac16\wedge\frac{\lambda_0}{2}\wedge
\Bigl(\frac{\lambda_0\,p_0}{192\Lambda_3}\Bigr)^{1/2}.
\end{equation}
Then $\lambda_0\in[3/4,1)$, and
\begin{equation}\label{parameter2}
\rho\leq\frac16,\qquad\frac{\rho^2}{\lambda_0}\leq\frac12,\qquad
32\Lambda_3\,\frac{\rho^2}{\lambda_0}+16\Lambda_3\,\rho^2\leq\frac{p_0}{4}.
\end{equation}
Fix $(t,x)\in(t_0-r^2/4,t_0)\times B(x_0,r/2)$. For $n\geq1$ let
\begin{equation}
r_n:=\rho^{\,n-1}\,\frac r2,\qquad Q_n:=Q_{r_n}(t,x),\qquad
M_n:=\sup_{Q_n}u,\qquad m_n:=\inf_{Q_n}u .
\end{equation}
The set $[t-r_1^2,t]\times\overline{B(x,r_1)}$ is contained in $D$.
We claim that
\begin{equation}\label{eq:osc-decay}
M_n-m_n\leq\lambda_0^{\,n-2}\qquad\text{for every }n\geq1 .
\end{equation}

\smallskip
(ii) (Induction.) Since $\|u\|_\infty=1/2$, \eqref{eq:osc-decay} holds for $n=1$
and $n=2$. Let $n\geq2$ and suppose that \eqref{eq:osc-decay} holds for
$1,\ldots,n$. Define
\[
D_n:=(t-3\rho^2r_n^2,\,t-\rho^2r_n^2)\times B(x,\rho r_n)
\qquad\text{and}\qquad
A_n:=\Bigl\{z\in D_n:u(z)\leq\frac{M_n+m_n}{2}\Bigr\}.
\]
We may assume that $|A_n|\geq|D_n|/2$; otherwise we replace $u$ by $-u$.
Let $A$ be a compact subset of $A_n$ with
\begin{equation}\label{eq:A-density-D}
|A|\geq\frac{|D_n|}{3}.
\end{equation}
Fix $z_1=(s_1,y_1)\in Q_{n+1}$. Since $r_{n+1}=\rho r_n$,
\begin{equation}\label{eq:z1-position}
t-\rho^2r_n^2<s_1<t\qquad\text{and}\qquad|y_1-x|<\rho r_n .
\end{equation}
Define the cylinder
$\wh Q:=Q_{2\rho r_n}(s_1,y_1)=(s_1-4\rho^2r_n^2,\,s_1)\times
B(y_1,2\rho r_n)$ and let $\wh\tau:=\tau_{\wh Q}$. We have
\begin{equation}
D_n\subset\wh Q\subset Q_n ;
\end{equation}
see Figure~\ref{fig:cylinderQn}. Indeed, by \eqref{eq:z1-position},
$B(x,\rho r_n)\subset B(y_1,2\rho r_n)$,
$s_1-4\rho^2r_n^2<t-3\rho^2r_n^2$ and $t-\rho^2r_n^2<s_1$. This gives the
first inclusion. Since $\rho\leq1/6$, we have
$B(y_1,2\rho r_n)\subset B(x,3\rho r_n)\subset B(x,r_n)$ and
$s_1-4\rho^2r_n^2>t-5\rho^2r_n^2>t-r_n^2$. This gives the second inclusion.

\begin{figure}[htbp]
\centering
\begin{tikzpicture}[scale=0.8,>=stealth]
\draw[->] (-0.4,0)--(11.6,0) node[right]{time};
\draw[->] (0,-0.2)--(0,6.9) node[above]{space};
\draw[thick] (1,0.6) rectangle (10.4,6.4);
\node at (1.6,5.9) {$Q_n$};
\draw[thick,dashed] (2.6,1.5) rectangle (9.6,5.5);
\node at (3.4,5.0) {$\wh Q$};
\fill[gray!30] (4.6,2.5) rectangle (8.8,4.5);
\draw[thick] (4.6,2.5) rectangle (8.8,4.5);
\node at (6.7,3.5) {$D_n$};
\fill[gray!12] (8.8,2.5) rectangle (10.4,4.5);
\draw[thick] (8.8,2.5) rectangle (10.4,4.5);
\node[font=\scriptsize] at (9.95,4.2) {$Q_{n+1}$};
\fill (9.6,3.5) circle (2pt);
\node[font=\scriptsize,right] at (10.5,3.5) {$z_1=(s_1,y_1)$};
\draw (9.6,3.5)--(10.5,3.5);
\foreach \x/\l in {1/{t-r_n^2},2.6/{s_1-4\rho^2r_n^2},4.6/{t-3\rho^2r_n^2},
8.8/{t-\rho^2r_n^2},10.4/{t}}
{\draw (\x,-0.1)--(\x,0.1); \draw[dotted] (\x,0.1)--(\x,0.6);}
\node[below,font=\scriptsize] at (1,-0.1) {$t-r_n^2$};
\node[below,font=\scriptsize] at (2.9,-0.55) {$s_1-4\rho^2r_n^2$};
\node[below,font=\scriptsize] at (4.9,-0.1) {$t-3\rho^2r_n^2$};
\node[below,font=\scriptsize] at (8.5,-0.1) {$t-\rho^2r_n^2$};
\node[below,font=\scriptsize] at (9.6,-0.55) {$s_1$};
\draw[dotted] (9.6,-0.5)--(9.6,1.5);
\node[below,font=\scriptsize] at (10.4,-0.1) {$t$};
\end{tikzpicture}
\caption{Relative positions of $D_n$, $\wh Q=Q_{2\rho r_n}(s_1,y_1)$,
$Q_{n+1}$ and $Q_n$ (not to scale). The space-time process moves towards
earlier times.}
\label{fig:cylinderQn}
\end{figure}
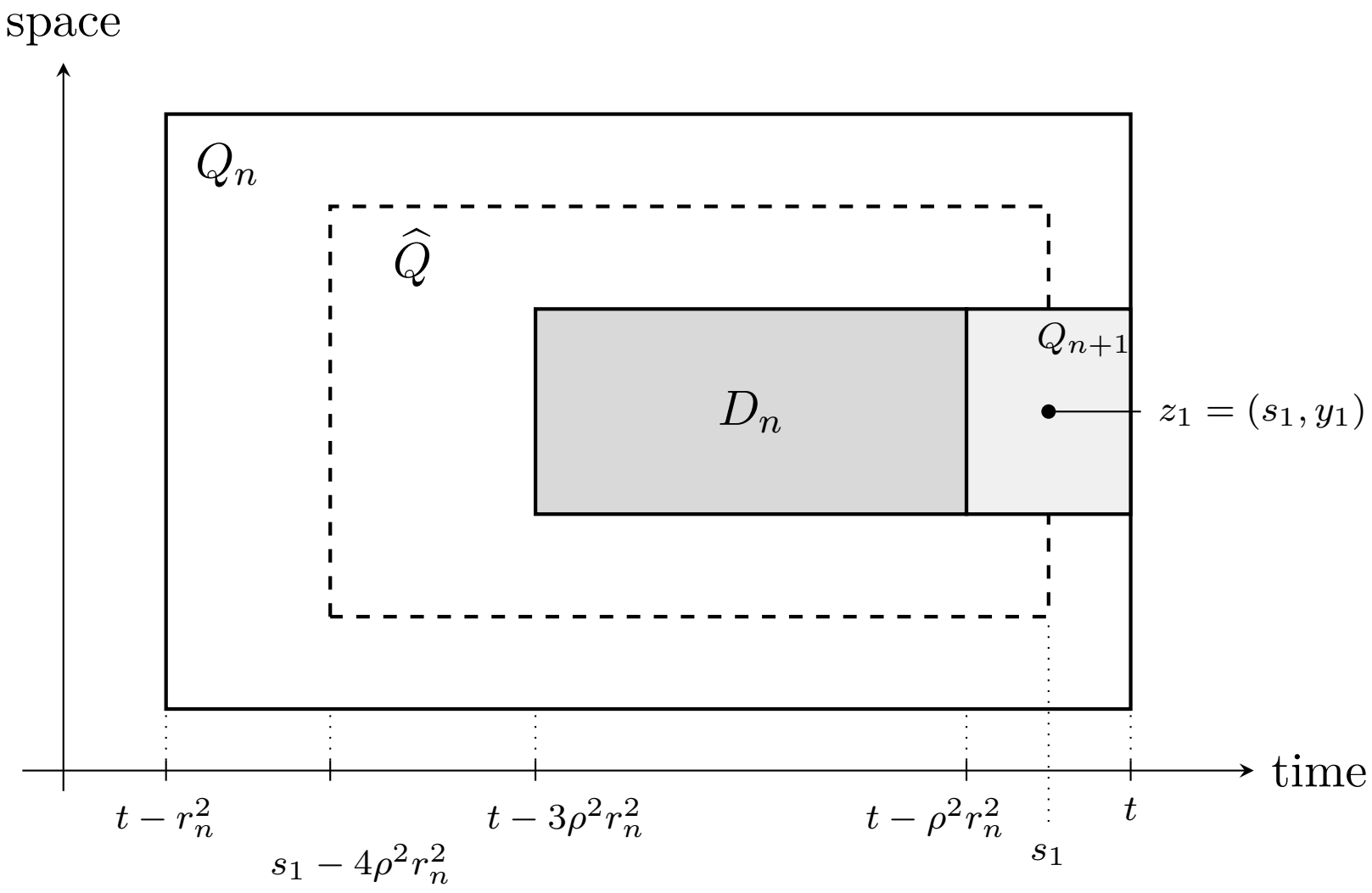

Since $|D_n|=2\rho^2r_n^2\,\omega_d(\rho r_n)^d$ and
$|\wh Q|=4\rho^2r_n^2\,\omega_d(2\rho r_n)^d$, we have
$|D_n|/|\wh Q|=2^{-(d+1)}$. By \eqref{eq:A-density-D} and
Corollary~\ref{T:7.7} for the cylinder $\wh Q$,
\begin{equation}\label{eq:hitting-z1}
\fP^{z_1}\bigl(T_A<\wh\tau\bigr)\geq
\varphi_{\mathrm p}\Bigl(\frac{1}{3\cdot2^{d+1}}\Bigr)=p_0 .
\end{equation}

Next, let $1\leq i\leq n-1$. Under $\fP^{z_1}$, the time coordinate of
$Z_{\wh\tau}$ belongs to $[s_1-4\rho^2r_n^2,s_1)$, which is contained in
$(t-r_{n-i+1}^2,t)$. Hence $Z_{\wh\tau}\notin Q_{n-i+1}$ implies that
$\tau_{B(y_1,2\rho r_n)}\leq4\rho^2r_n^2$ and that
$X_{\tau_{B(y_1,2\rho r_n)}}\notin B(x,r_{n-i+1})$. The sets
$B(y_1,2\rho r_n)$ and $B(x,r_{n-i+1})^c$ are at distance at least
\[
R_i:=r_{n-i+1}-3\rho r_n=(1-3\rho^i)\,r_{n-i+1}\in(0,1].
\]
By Corollary~\ref{C:levyexit} with $t=4\rho^2r_n^2$ and by \eqref{Levyjm},
\begin{equation}\label{tailterm}
\fP^{z_1}\bigl(Z_{\wh\tau}\notin Q_{n-i+1}\bigr)
\leq\frac{\Lambda_3}{R_i^2}\cdot4\rho^2r_n^2
=\frac{4\Lambda_3\,\rho^{2i}}{(1-3\rho^i)^2}\leq16\Lambda_3\,\rho^{2i}.
\end{equation}
In the last step we used $\rho\leq1/6$.

By Lemma~\ref{L:optionalpara} for the cylinder $\wh Q$ and the stopping time
$T_A$,
\begin{align}\label{oscipara}
u(z_1)-m_n
={}&\fE^{z_1}\bigl[u(Z_{T_A})-m_n;\,T_A<\wh\tau\bigr]
+\fE^{z_1}\bigl[u(Z_{\wh\tau})-m_n;\,T_A\geq\wh\tau,\
Z_{\wh\tau}\in Q_n\bigr]\nonumber\\
&+\sum_{i=1}^{n-2}\fE^{z_1}\bigl[u(Z_{\wh\tau})-m_n;\,T_A\geq\wh\tau,\
Z_{\wh\tau}\in Q_{n-i}\setminus Q_{n-i+1}\bigr]\nonumber\\
&+\fE^{z_1}\bigl[u(Z_{\wh\tau})-m_n;\,T_A\geq\wh\tau,\
Z_{\wh\tau}\notin Q_2\bigr].
\end{align}
On $\{T_A<\wh\tau\}$ we have $Z_{T_A}\in A$,  because $Z$ is right-continuous and $A$ is
closed, and hence
$u(Z_{T_A})-m_n\leq\frac12(M_n-m_n)$. On $\{Z_{\wh\tau}\in Q_j\}$ with
$j\leq n$ we have $u(Z_{\wh\tau})-m_n\leq M_j-m_j$. In all cases
$u(Z_{\wh\tau})-m_n\leq1$. By \eqref{oscipara}, the induction hypothesis,
\eqref{eq:hitting-z1}, \eqref{tailterm} and \eqref{parameter2},
\begin{align*}
u(z_1)-m_n
&\leq\Bigl(1-\frac{p_0}{2}\Bigr)\lambda_0^{\,n-2}
+16\Lambda_3\sum_{i=1}^{n-2}\lambda_0^{\,n-i-2}\rho^{2i}
+16\Lambda_3\,\rho^{2(n-1)}\\
&=\lambda_0^{\,n-2}\Bigl(1-\frac{p_0}{2}
+16\Lambda_3\sum_{i=1}^{n-2}\Bigl(\frac{\rho^2}{\lambda_0}\Bigr)^{i}
+16\Lambda_3\,\rho^2\Bigl(\frac{\rho^2}{\lambda_0}\Bigr)^{n-2}\Bigr)\\
&\leq\lambda_0^{\,n-2}\Bigl(1-\frac{p_0}{2}
+32\Lambda_3\,\frac{\rho^2}{\lambda_0}+16\Lambda_3\,\rho^2\Bigr)
\leq\lambda_0^{\,n-2}\Bigl(1-\frac{p_0}{4}\Bigr)=\lambda_0^{\,n-1}.
\end{align*}
Since $z_1\in Q_{n+1}$ is arbitrary and $m_{n+1}\geq m_n$, we obtain
$M_{n+1}-m_{n+1}\leq\lambda_0^{\,n-1}$. This proves \eqref{eq:osc-decay}.

\smallskip
(iii) (H\"older estimate.) \begingroup
Set $\beta:=\log\lambda_0/\log\rho\in(0,1)$. The estimate
\eqref{eq:osc-decay} holds for every upper center
$(t,x)\in(t_0-r^2/4,t_0)\times B(x_0,r/2)$.
Let $z_1=(t_1,x_1)$ and $z_2=(t_2,x_2)$ be two distinct points of
$(t_0-r^2/4,t_0)\times B(x_0,r/2)$ with $t_2\leq t_1$. Recall that
$d_p(z_1,z_2)=|t_1-t_2|^{1/2}+|x_1-x_2|$.
If $d_p(z_1,z_2)\geq r/2$, then
$|u(z_1)-u(z_2)|\leq1\leq(2d_p(z_1,z_2)/r)^\beta$.
Suppose that $d_p(z_1,z_2)<r/2$. Let $n\geq1$ be the integer with
$r_{n+1}\leq d_p(z_1,z_2)<r_n$. Then $|x_2-x_1|<r_n$ and $t_1-t_2<r_n^2$. We
choose $t\in(t_1,t_0)$ with $t-t_2<r_n^2$. Then both $z_1$ and $z_2$ belong
to $Q_{r_n}(t,x_1)$. By \eqref{eq:osc-decay} for the upper center $(t,x_1)$,
and since $\rho^n\leq2d_p(z_1,z_2)/r$,
\[
|u(z_1)-u(z_2)|\leq\lambda_0^{\,n-2}=\lambda_0^{-2}\bigl(\rho^{n}\bigr)^{\beta}
\leq\lambda_0^{-2}\Bigl(\frac{2d_p(z_1,z_2)}{r}\Bigr)^{\beta}.
\]
Since $\|u\|_\infty=1/2$, \eqref{e:pholder} holds with
$C:=2^{1+\beta}\lambda_0^{-2}$. The constants $\beta$ and $C$ depend only on
$(d,\Lambda_1,\Lambda_2,\Lambda_3,\psi)$.
\endgroup
\end{proof}

\subsection{Proof of the parabolic Harnack inequality}

The next proposition is the parabolic analogue of Proposition~\ref{L:1.7}.

\begin{proposition}\label{inequapara}
Suppose that $X$ is a Hunt process associated with
$\sL\in\sN_\psi(\Lambda_1,\Lambda_2,\Lambda_3)$ and that \eqref{e:1.5} holds.
Let $c_4:=c_0^3/\Phi_1(1/2)\geq1$, where $\Phi_1$ is the function in
\eqref{e:PhidT}. Then, for every $x_0\in\R^d$, every $r\in(0,1]$, every
$t_0\in\R$ and every bounded non-negative Borel function $h$ on
$\R\times\R^d$ that vanishes on $\R\times B(x_0,2r)$,
\[
\fE^{(t_0,x)}\bigl[h(Z_{\tau_r})\bigr]\leq
c_4\,\fE^{(t_0,y)}\bigl[h(Z_{\tau_r})\bigr]
\qquad\text{for all }x,y\in B(x_0,r/2),
\]
where $\tau_r:=\tau_{Q_r(t_0,x_0)}=\tau_{B(x_0,r)}\wedge r^2$.
\end{proposition}

\begingroup
\begin{proof}
Let \eqref{e:1.5} hold, and let $x_0$, $r$, $t_0$ and $h$ be as in the
statement. Write $B:=B(x_0,r)$ and $F:=B(x_0,2r)^c$. Let $w\in B$. Under
$\fP^{(t_0,w)}$, if $\tau_B>r^2$, then $Z_{\tau_r}=(t_0-r^2,X_{r^2})$ with
$X_{r^2}\in B$, so that $h(Z_{\tau_r})=0$. Hence, by
Corollary~\ref{C:levyexit} with $D=B$, $t=r^2$ and
$g(s,v):=h(t_0-s,v)$,
\begin{equation}\label{comparaibleineq1}
\fE^{(t_0,w)}\bigl[h(Z_{\tau_r})\bigr]
=\bE^w\bigl[h(t_0-\tau_B,X_{\tau_B});\,\tau_B\leq r^2,\ X_{\tau_B}\in F\bigr]
=\bE^w\Bigl[\int_0^{\tau_B\wedge r^2}\mathcal H(s,X_s)\,ds\Bigr],
\end{equation}
where $\mathcal H(s,v):=\int_Fh(t_0-s,v')\,J(v,dv')$. By \eqref{e:1.5} and
\eqref{e:2.2}, for every $s$ and every $v\in B$,
\begin{equation}\label{comparaibleineq2}
c_0^{-1}\,\mathcal H(s,x_0)\leq\mathcal H(s,v)\leq c_0^2\,\mathcal H(s,x_0).
\end{equation}
Let $x,y\in B(x_0,r/2)$. By \eqref{comparaibleineq1} and
\eqref{comparaibleineq2},
\[
\fE^{(t_0,x)}\bigl[h(Z_{\tau_r})\bigr]\leq
c_0^2\int_0^{r^2}\mathcal H(s,x_0)\,ds .
\]
On the other hand, $B(y,r/2)\subset B$. By \eqref{e:hit-time} with $z=y$,
$h=r/2$, $\delta=\Theta=1$ and $s=r^2$, we have
$\bP^y(\tau_B>r^2)\geq\Phi_1(1/2)$. By \eqref{comparaibleineq1},
\eqref{comparaibleineq2} and the Tonelli theorem,
\[
\fE^{(t_0,y)}\bigl[h(Z_{\tau_r})\bigr]\geq
c_0^{-1}\int_0^{r^2}\mathcal H(s,x_0)\,\bP^y(\tau_B>s)\,ds
\geq c_0^{-1}\,\Phi_1(1/2)\int_0^{r^2}\mathcal H(s,x_0)\,ds .
\]
The assertion follows from the last two displays.
\end{proof}
\endgroup

\begin{proof}[Proof of Theorem~\ref{THM2}]
Let $\sL\in\sN_\psi(\Lambda_1,\Lambda_2,\Lambda_3)$ satisfy \eqref{e:1.5},
and let $X$ be a Hunt process associated with $\sL$. We divide the proof
into four steps.

\smallskip
(i) (Reduction.) \begingroup
We shall prove the following assertion. There is a constant $K>0$ that
depends only on $(d,\Lambda_1,\Lambda_2,\Lambda_3,c_0,\psi)$ such that
\begin{equation}\label{e:PHI*}
\sup_{Q_-}u\leq2K\inf_{Q_+}u
\end{equation}
for every $x_0\in\R^d$, every $r\in(0,\wt r_0]$, every $t_0>r^2$ and every
bounded Borel function $u$ on $(0,\infty)\times\R^d$ with $\inf u>0$ that is
$\sL$-caloric in an open set $D$ containing
$[t_0-r^2,t_0)\times\overline{B(x_0,r)}$. Here $Q_-$ and $Q_+$ are defined as
in Theorem~\ref{THM2}.

This assertion implies the theorem with $C:=2K$. Indeed, let $r$, $t_0$ and
$u$ be as in Theorem~\ref{THM2}, and let $r'\in(0,r)$ and $\eps>0$. Then
$t_0>r'^2$, the function $u+\eps$ is $\sL$-caloric in $Q_r(t_0,x_0)$, and
this set contains $[t_0-r'^2,t_0)\times\overline{B(x_0,r')}$. Let $Q_-'$ and
$Q_+'$ be the sets $Q_-$ and $Q_+$ with $r'$ in place of $r$. By the
assertion, $u(z)+\eps\leq2K(u(z')+\eps)$ for all $z\in Q_-'$ and
$z'\in Q_+'$. Every point of $Q_-$ belongs to $Q_-'$, and every point of
$Q_+$ belongs to $Q_+'$, when $r'$ is sufficiently close to $r$. Letting
$r'\uparrow r$ and $\eps\downarrow0$, we obtain \eqref{PHI}.

From now on we fix $x_0$, $r$, $t_0$, $u$ and $D$ as in the assertion. By
Lemma~\ref{L:optionalpara}, the identity \eqref{e:optionalpara} holds for
every cylinder $U=(a,s)\times G$ with
$[a,s]\times\overline G\subset[t_0-r^2,t_0)\times\overline{B(x_0,r)}$.
\endgroup
Multiplying $u$ by a positive constant, we may assume that
\begin{equation}\label{eq7.48}
\inf_{Q_+}u=\frac12 .
\end{equation}
Hence there is a point $(t,x)\in Q_+$ with $u(t,x)<1$. We fix this point. We
have to show that $u\leq K$ on $Q_-$. We write
$\tau:=\tau_{(t_0-r^2,t)\times B(x_0,r)}$.

\smallskip
(ii) (Parameters.) \begingroup
Let $\varphi_{\mathrm p}$ be the function in Corollary~\ref{T:7.7}. Replacing
$\varphi_{\mathrm p}(s)$ by $\varphi_{\mathrm p}(s)\wedge s$, we may assume
that $\varphi_{\mathrm p}(s)\leq s$. Let $c_4\geq1$ be the constant in
Proposition~\ref{inequapara}. Set $p_2:=\varphi_{\mathrm p}(1/2)\in(0,1/2]$
and
\begin{equation}\label{eq7.54}
\eta_0:=\frac{p_2}{4},\qquad\xi_0:=\frac{\eta_0}{c_4},\qquad
\gamma_0:=\frac{p_2}{4(1-p_2)},
\end{equation}
\begin{equation}
\delta_0:=\Phi_{1/16,\,1}\Bigl(\frac1{16}\Bigr)\wedge
\Phi_{15/64,\,1}\Bigl(\frac18\Bigr)\wedge
\Phi_{1/4,\,1}\Bigl(\frac14\Bigr)\wedge\frac{1}{2+\gamma_0}.
\end{equation}
Then $0<\xi_0\leq\eta_0<1/4$ and $0<\delta_0<(1+\gamma_0/2)^{-1}$. Let
$\nu:=\log(1+\gamma_0/2)/\log(1/\delta_0)\in(0,1)$, and let $m$ be the
smallest non-negative integer with
\begin{equation}\label{eq7.55}
\frac{4}{4^{\nu}-1}\leq4^{m\nu}.
\end{equation}
For $k\geq1$ set
\begin{equation}\label{eq7.57}
\rho_k:=r\,4^{-(k+m)\nu}\qquad\text{and}\qquad
n_k:=\lfloor(k+m)\nu\rfloor,\qquad\text{so that}\quad
4^{-n_k-1}r<\rho_k\leq4^{-n_k}r .
\end{equation}
By \eqref{eq7.55},
\begin{equation}\label{e:sumrhop}
\sum_{k=1}^\infty\rho_k=\frac{r\,4^{-m\nu}}{4^\nu-1}\leq\frac r4
\qquad\text{and}\qquad
\sum_{k=1}^\infty\rho_k^2\leq\Bigl(\sum_{k=1}^\infty\rho_k\Bigr)^2
\leq\frac{r^2}{16}.
\end{equation}
As in \eqref{e:a0},
\begin{equation}\label{a0}
(1+\gamma_0)^k\,\delta_0^{\,n_k}\geq a_0:=(1+\gamma_0/2)^{-m}
\qquad\text{for every }k\geq1 .
\end{equation}
Finally, let
\begin{equation}\label{numberK}
K:=\frac{2(1+\gamma_0)}{a_0\,\xi_0\,\delta_0^{\,2}\,
\varphi_{\mathrm p}(1/4)}.
\end{equation}
\endgroup

\smallskip
(iii) (A chaining estimate.) \begingroup
We claim that, for every $s\in(t_0-r^2,\,t-r^2/8]$, every
$z\in B(x_0,3r/4)$ and every integer $j\geq1$,
\begin{equation}\label{eq7.49}
\bP^{x}\Bigl(\tau_{B(x_0,r)}>t-s\ \text{ and }\
X_{t-s}\in B\bigl(z,\tfrac12\,4^{-(j+1)}r\bigr)\Bigr)\geq\delta_0^{\,j+1}.
\end{equation}
To prove this, set $\varrho_i:=4^{-(i+1)}r$ and $v_i:=s+\varrho_i^2$ for
$1\leq i\leq j$, and let
\[
G_i:=\bigl\{\tau_{B(x_0,r)}>t-v_i\ \text{ and }\
X_{t-v_i}\in B(z,\varrho_i)\bigr\}.
\]
We have $r^2/16\leq t-v_1\leq r^2$ and
$B(x,r/16)\cup B(z,r/16)\subset B(x_0,r)$. By \eqref{e:hit-time} with
$D=B(x_0,r)$, $\delta=1/16$ and $\Theta=1$,
$\bP^x(G_1)\geq\Phi_{1/16,1}(1/16)\geq\delta_0$.
Let $1\leq i<j$ and $w\in B(z,\varrho_i)$. The ball $B(z,2\varrho_i)$ is
contained in $B(x_0,r)$ and contains $B(w,\varrho_{i+1})$. Moreover
$v_i-v_{i+1}=15\varrho_{i+1}^2=\frac{15}{64}(2\varrho_i)^2$. By
\eqref{e:hit-time} for the ball $B(z,2\varrho_i)$, with $\delta=15/64$,
$\Theta=1$ and $h=\varrho_{i+1}$,
\[
\bP^w\bigl(\tau_{B(z,2\varrho_i)}>v_i-v_{i+1}\ \text{ and }\
X_{v_i-v_{i+1}}\in B(z,\varrho_{i+1})\bigr)\geq
\Phi_{15/64,\,1}(1/8)\geq\delta_0 .
\]
By the Markov property at time $t-v_i$,
$\bP^x(G_{i+1})\geq\delta_0\,\bP^x(G_i)$. Hence
$\bP^x(G_j)\geq\delta_0^{\,j}$. Finally, let $w\in B(z,\varrho_j)$. Since
$v_j-s=\varrho_j^2=\frac14(2\varrho_j)^2$, \eqref{e:hit-time} for the ball
$B(z,2\varrho_j)$, with $\delta=1/4$, $\Theta=1$ and $h=\varrho_j/2$, gives
\[
\bP^w\bigl(\tau_{B(z,2\varrho_j)}>\varrho_j^2\ \text{ and }\
X_{\varrho_j^2}\in B(z,\varrho_j/2)\bigr)\geq\Phi_{1/4,\,1}(1/4)
\geq\delta_0 .
\]
By the Markov property at time $t-v_j$, we obtain \eqref{eq7.49}.
\endgroup

\smallskip
(iv) (A contradiction argument.) We show by contradiction that $u\leq K$
on $Q_-$. Suppose otherwise.
Then there is a point $(s_1,y_1)\in Q_-$ with $u(s_1,y_1)>K$. We claim that
there is a sequence of points $\{(s_k,y_k):k\geq1\}$ such that, for every
$k\geq1$,
\begin{equation}\label{lbdforparau}
(s_{k+1},y_{k+1})\in Q_{\rho_k}(s_k,y_k)\qquad\text{and}\qquad
u(s_k,y_k)\geq K(1+\gamma_0)^{k-1}.
\end{equation}
By \eqref{e:sumrhop} and the definitions of $Q_-$ and $Q_+$, every such
sequence satisfies, for every $k\geq1$,
\begin{equation}\label{e:skyk}
\begin{gathered}
y_k\in B(x_0,3r/4),\qquad t_0-\frac{13}{16}r^2<s_k<t-\frac{r^2}{8},\\
[s_k-\rho_k^2,s_k]\times\overline{B(y_k,\rho_k)}\subset
(t_0-r^2,t)\times B(x_0,r).
\end{gathered}
\end{equation}
Since $u$ is bounded, \eqref{lbdforparau} is impossible. This contradiction
proves that $u\leq K$ on $Q_-$, and \eqref{e:PHI*} follows from
\eqref{eq7.48}.

It remains to construct the sequence. We proceed by induction. Suppose that
$(s_1,y_1),\ldots,(s_k,y_k)$ have been constructed for some $k\geq1$. We
write
\[
K_k:=K(1+\gamma_0)^{k-1},\qquad B_k:=B(y_k,\rho_k/4),\qquad
Q^k:=Q_{\rho_k/2}(s_k,y_k).
\]

\smallskip
\begingroup
By \eqref{eq7.57}, $\frac12\,4^{-(n_k+2)}r<\rho_k/4$. By \eqref{e:skyk} and
\eqref{eq7.49} with $s=s_k$, $z=y_k$ and $j=n_k+1$, the event
\[
G:=\bigl\{\tau_{B(x_0,r)}>t-s_k\ \text{ and }\ X_{t-s_k}\in B_k\bigr\}
\qquad\text{satisfies}\qquad
\fP^{(t,x)}(G)\geq\delta_0^{\,n_k+2}.
\]
On $G$ we have $t-s_k<\tau$ and $Z_{t-s_k}=(s_k,X_{t-s_k})$. By
\eqref{numberK} and \eqref{a0},
\begin{equation}\label{tildeUk}
\xi_0K_k\,\delta_0^{\,n_k+2}\,\varphi_{\mathrm p}(1/4)
=\frac{2(1+\gamma_0)^k\,\delta_0^{\,n_k}}{a_0}\geq2 .
\end{equation}
We first show that
\begin{equation}\label{e:tildeyk}
\inf_{w\in B_k}u(s_k,w)<\xi_0K_k .
\end{equation}
Otherwise, $u(s_k,\cdot)\geq\xi_0K_k$ on $B_k$. By
\eqref{e:optionalpara} for the cylinder $(t_0-r^2,t)\times B(x_0,r)$ and the
deterministic time $t-s_k$, and by \eqref{tildeUk}  and
$\varphi_{\mathrm p}(1/4)\leq1$,
\[
1>u(t,x)\geq\fE^{(t,x)}\bigl[u(Z_{t-s_k});G\bigr]\geq
\xi_0K_k\,\delta_0^{\,n_k+2}\geq2 ,
\]
which is impossible.
\endgroup

\smallskip
We claim that
\begin{equation}\label{eq7.60}
\fE^{(s_k,y_k)}\bigl[u(Z_{\tau_{Q^k}});\,
X_{\tau_{Q^k}}\notin B(y_k,\rho_k)\bigr]\leq\eta_0K_k .
\end{equation}
Suppose that \eqref{eq7.60} fails. The function
$h(s,y):=u(s,y)\,\mathds{1}_{B(y_k,\rho_k)^c}(y)$, extended by zero to
$s\leq0$, is bounded, non-negative and vanishes on
$\R\times B(y_k,\rho_k)$. By \eqref{e:optionalpara} for the cylinder $Q^k$
and by Proposition~\ref{inequapara} with radius $\rho_k/2$, for every
$w\in B_k$,
\[
u(s_k,w)\geq\fE^{(s_k,w)}\bigl[h(Z_{\tau_{Q^k}})\bigr]\geq
\frac{1}{c_4}\,\fE^{(s_k,y_k)}\bigl[h(Z_{\tau_{Q^k}})\bigr]
>\frac{\eta_0}{c_4}\,K_k=\xi_0K_k .
\]
This contradicts \eqref{e:tildeyk}. Hence \eqref{eq7.60} holds.

\smallskip
Let $A_k:=\{z\in Q^k:u(z)\geq\xi_0K_k\}$. We
claim that
\begin{equation}\label{eq7.61}
|A_k|<\frac{|Q^k|}{2}.
\end{equation}
Suppose that \eqref{eq7.61} fails. Let $\wt A$ be a compact subset of $A_k$
with $|\wt A|>|Q^k|/4$.  By Corollary~\ref{T:7.7} for the cylinder
$Q^k$, whose radius is $\rho_k/2\leq\wt r_0$,
\[
\fP^{(s_k,w)}\bigl(T_{\wt A}<\tau_{Q^k}\bigr)\geq\varphi_{\mathrm p}(1/4)
\qquad\text{for every }w\in B_k .
\]
Since $Q^k\subset(t_0-r^2,t)\times B(x_0,r)$, the Markov property at time
$t-s_k$ gives
$\fP^{(t,x)}(T_{\wt A}<\tau)\geq\delta_0^{\,n_k+2}\,
\varphi_{\mathrm p}(1/4)$. On $\{T_{\wt A}<\tau\}$ we have
$Z_{T_{\wt A}}\in\wt A$,  because $Z$ is right-continuous and $\wt A$ is closed, and
hence $u(Z_{T_{\wt A}})\geq\xi_0K_k$. By
\eqref{e:optionalpara} and \eqref{tildeUk},
\[
1>u(t,x)\geq\fE^{(t,x)}\bigl[u(Z_{T_{\wt A}});\,T_{\wt A}<\tau\bigr]
\geq\xi_0K_k\,\delta_0^{\,n_k+2}\,\varphi_{\mathrm p}(1/4)\geq2 .
\]
This contradiction proves \eqref{eq7.61}. By \eqref{eq7.61} and the inner
regularity of Lebesgue measure, there is a compact set
$E_k\subset Q^k\setminus A_k$ with
\begin{equation}\label{eq7.63}
|E_k|\geq\frac{|Q^k|}{2}\qquad\text{and}\qquad
u(z)<\xi_0K_k\quad\text{for every }z\in E_k .
\end{equation}

\smallskip
Let
$p:=\fP^{(s_k,y_k)}\bigl(T_{E_k}<\tau_{Q^k}\bigr)$ and
$M_k:=\sup_{Q_{\rho_k}(s_k,y_k)}u$. By Corollary~\ref{T:7.7} and
\eqref{eq7.63},
\begin{equation}\label{eq7.64}
p\geq\varphi_{\mathrm p}(1/2)=p_2 .
\end{equation}
By \eqref{e:optionalpara} for the cylinder $Q^k$ and the stopping time
$T_{E_k}$,
\begin{align}\label{martingalepartition}
u(s_k,y_k)={}&\fE^{(s_k,y_k)}\bigl[u(Z_{T_{E_k}});\,T_{E_k}<\tau_{Q^k}\bigr]
\nonumber\\
&+\fE^{(s_k,y_k)}\bigl[u(Z_{\tau_{Q^k}});\,\tau_{Q^k}\leq T_{E_k},\
X_{\tau_{Q^k}}\in B(y_k,\rho_k)\bigr]\nonumber\\
&+\fE^{(s_k,y_k)}\bigl[u(Z_{\tau_{Q^k}});\,\tau_{Q^k}\leq T_{E_k},\
X_{\tau_{Q^k}}\notin B(y_k,\rho_k)\bigr].
\end{align}
On $\{T_{E_k}<\tau_{Q^k}\}$ we have $Z_{T_{E_k}}\in E_k$,  because $Z$ is right-continuous and $E_k$ is
closed. If
$X_{\tau_{Q^k}}\in B(y_k,\rho_k)$, then
$Z_{\tau_{Q^k}}\in Q_{\rho_k}(s_k,y_k)$. By \eqref{martingalepartition},
\eqref{eq7.63}, \eqref{eq7.60} and \eqref{lbdforparau},
\[
K_k\leq u(s_k,y_k)\leq\xi_0K_k\,p+M_k(1-p)+\eta_0K_k .
\]
As in the proof of Theorem~\ref{THM1}, this implies $p<1$ and, by
\eqref{eq7.64} and \eqref{eq7.54},
\[
\frac{M_k}{K_k}\geq1+\frac{(1-\xi_0)p-\eta_0}{1-p}\geq
1+\frac{(1-\xi_0)p_2-\eta_0}{1-p_2}\geq1+2\gamma_0 .
\]
Consequently $M_k>K(1+\gamma_0)^k$. Hence there is a point
$(s_{k+1},y_{k+1})\in Q_{\rho_k}(s_k,y_k)$ with
$u(s_{k+1},y_{k+1})\geq K(1+\gamma_0)^k$. This completes the construction of
the sequence in \eqref{lbdforparau}, and the proof.
\end{proof}

\raggedbottom

\end{document}